\documentclass[11pt]{article}
\usepackage[utf8]{inputenc}
\usepackage{geometry}
\usepackage{amsthm,amssymb,amsmath,mathtools}
\usepackage{comment}
\usepackage[spaces,hyphens]{url}

\usepackage{hyperref}
\usepackage{blindtext}
\usepackage{titlesec}
\usepackage{bbm}
\hypersetup{
  colorlinks   = true, %Colours links instead of ugly boxes
  urlcolor     = blue, %Colour for external hyperlinks
  linkcolor    = black, %Colour of internal links
  citecolor   = red %Colour of citations
}
\usepackage{pdfpages}
\usepackage[all]{hypcap}
\usepackage[font=small]{caption}
\usepackage[rightcaption]{sidecap}
\theoremstyle{plain}
\newtheorem{theorem}{Theorem}[section]
\newtheorem{lemma}[theorem]{Lemma}
\newtheorem{corollary}[theorem]{Corollary}
\newtheorem{proposition}[theorem]{Proposition}
\theoremstyle{definition}
\newtheorem{remark}[theorem]{Remark}

\theoremstyle{definition}

\numberwithin{equation}{section}

\title{Quantitative stability of physical solutions to the supercooled Stefan problem with blow-ups}
\author{Thomas Blore\thanks{Mathematical Institute, University of Oxford. \textit{Email:} thomas.blore@maths.ox.ac.uk } \, and Ben Hambly\thanks{Mathematical Institute, University of Oxford. \textit{Email:} ben.hambly@maths.ox.ac.uk }}

\begin{document}
\maketitle
\begin{abstract}
We study the stability of physical solutions to the
one-dimensional, one-phase supercooled Stefan problem in the presence of blow-ups through its McKean-Vlasov representation. Under an assumption on the shape of the solution density at the times of blow-up discontinuities, we establish 
Lipschitz-like stability properties of the free boundary as a function of the initial data. 
We apply these estimates to obtain the convergence rates for an interacting particle approximation and a time-discretisation scheme, extending previous quantitative bounds to allow for blow-ups.
\end{abstract}
\section{Introduction}

In this work, we study the following McKean-Vlasov equation:
\begin{align}
    X_t &=X_{0-}+B_t-\Lambda_t,\nonumber\\
    \tau &=\inf\{t\geq0\,:\,X_t\leq 0\},\label{mv}\\
    \Lambda_t &=\alpha\mathbb{P}(\tau\leq t),\nonumber\\
    \Delta\Lambda_t&=\inf\{x>0\,:\,\alpha \mathbb{P}(X_{t-}\in [0, x],\tau\geq t)<x\}.\nonumber
\end{align}
The process $B$ is a standard Brownian motion on $\mathbb{R}$ which is independent of the random variable $X_{0-}$, and $\alpha$ is a positive constant. A solution to this McKean-Vlasov equation is a deterministic non-decreasing c\'adl\'ag function $\Lambda:[0,\infty)\rightarrow [0,\alpha]$ for which \eqref{mv} is solved for any Brownian motion independent of $X_{0-}$. The final condition in \eqref{mv} is called the physical jump condition. This condition ensures that when a jump discontinuity occurs, it takes the smallest possible value \cite[Proposition 1.2]{2}.

The equation \eqref{mv} arises as a mean-field limit of models for systemic risk in banking \cite{2} and is closely related to the mean-field limit for integrate-and-fire models for neurons \cite{DIRT1, delarue2015particle}. In the integrate-and-fire models, $X_t$ represents the membrane potential of a mean-field neuron. The membrane potential reaching zero corresponds to the neuron reaching a firing threshold; at that point, it fires and is reset to a resting potential. The feedback term describes the effect that firing events have on the other neurons. A jump discontinuity represents a synchronisation of a macroscopic proportion of the neurons. In systemic risk models, $\Lambda_t/\alpha$ represents the proportion of banks in default and $\alpha$ represents the impact of interbank lending when a default occurs. A jump discontinuity in $\Lambda_t$ corresponds to a systemic event where a considerable fraction of banks default instantaneously \cite{NS19}. The physical jump condition corresponds to the natural mechanism for resolving a jump discontinuity in these applications.

The equation \eqref{mv} also provides a probabilistic reformulation of the one-dimensional, one-phase supercooled Stefan problem \cite{3}. This is a model for the freezing of a supercooled liquid, formulated as a free boundary problem for a function $V(t,x)$ and a free boundary $\Lambda_t$ which satisfy:
\begin{align}
\partial_tV(t,x)&=\frac{1}2 \partial_{xx}V(t,x),\quad  x>\Lambda_t,\nonumber\\
\Lambda'_t&=\frac{1}{2}\partial_xV(t,\Lambda_t),\nonumber\\
V(t,\Lambda_t)&=0,\label{pde}\\
V(0,x)&=g(x).\nonumber
\end{align}
The function $-V(t,x)$ represents the normalised temperature at time $t$ and position $x$ in the liquid phase, and $\Lambda_t$ represents the time $t$ position of the interface between the solid and liquid phases. The second condition in \eqref{pde} is the Stefan condition, which specifies that the speed of the free boundary is equal to the flux through the boundary. The initial data $g$ is taken to be non-negative, ensuring that the liquid is initially below its freezing temperature; hence the problem is referred to as ``supercooled".

When setting $\alpha=\int_0^\infty g(x)\textrm{d}x$ and $X_{0-}\sim g/\alpha $, the function $V(t,x)$ corresponds to the time $t$ density of the process $X_t$ via
$$V(t,x)\textrm{d}x:=\alpha\mathbb{P}(X_t+\Lambda_t\in \textrm{d}x,\tau>t).$$ Under suitable conditions on the initial data $g$, solutions to the McKean-Vlasov equation \eqref{mv} are unique and $(V,\Lambda)$ forms a classical solution to the PDE \eqref{pde}, except at a finite set of ``blow-up" times at which the derivative of $\Lambda$ ceases to exist \cite{3, laplace,munoz2026freeboundaryregularitywellposedness,2}. At such a blow-up time, the classical Stefan condition no longer specifies the behaviour of the free boundary and, in general, weak formulations of \eqref{pde} are ill-posed. The solution to equation \eqref{mv} therefore specifies a global solution to the supercooled Stefan problem in the presence of such blow-ups.

The aforementioned applications have generated considerable interest in the properties of solutions to \eqref{mv}. Existing work has investigated the existence and regularity of solutions \cite{2,3}, criteria for the existence of jump discontinuities \cite{2}, uniqueness in the presence of blow-ups \cite{5, mustapha2023wellposednesssupercooledstefanproblem, 3, laplace} and different concepts of solutions \cite{minimal,baker}. 

In practice, few closed-form solutions to the equation \eqref{mv} are known, and to understand the behaviour of solutions, numerical methods must be applied. Classical numerical methods require smoothness assumptions and are not applicable in the presence of blow-ups \cite{https://doi.org/10.1002/cnm.691,MITCHELL20091609}. Recently, however, approximation schemes have been introduced which converge even in the presence of blow-ups \cite{crs,blore2025particlesystemssupercooledstefan,crmz,dou2026resolvingblowuptimedilatednumerical}. These include particle approximations and time-discretisation methods which are both closely related to perturbations of \eqref{mv}. To quantify the rate of convergence, it is desirable to establish estimates on the behaviour of the free boundary when \eqref{mv} is perturbed. Stability of the free boundary has previously been investigated \cite{baker,bakerperturb,Ricci_Weiqing_1991}, however no quantitative estimates have been established when blow-ups may occur. 

Our objective in this work is to determine suitable conditions 
under which quantitative stability estimates for the free boundary can be established when equation \eqref{mv} is perturbed. The principal difficulty in obtaining such estimates is the potential for discontinuities in the free boundary. In general, a small perturbation to the initial density can have a large effect on the size of a blow-up discontinuity, and on the time at which this blow-up occurs. We will therefore introduce conditions on the behaviour of the solution density near a blow-up time to control the effect of perturbation on the sizes of blow-up discontinuities. Furthermore, as stability estimates on the free boundary cannot hold in the uniform distance when blow-up discontinuities occur, we also introduce appropriate distance-like functions which may be controlled.

\subsection{Main results}
In our main result, we establish pointwise Lipschitz-like properties of the mapping from the initial data to the corresponding free boundary, using functions similar to the $L^1$, Uniform and L\'evy-Prokhorov distances.

Let $\mathcal{M}^C_+(\mathbb{R}^+)$ denote the set of finite measures on $\mathbb{R}^+$ with Lebesgue density bounded above by $C$ and endowed with the L\'evy-Prokhorov metric $d_L$. Let $G$ be the measure with Lebesgue density $g$ and $G'$ be the measure with Lebesgue density $g'$, for a positive measurable function $g'$. We use $J$ to denote the set of points at which $\Lambda$ is not continuously differentiable and write $d(s,J)$ for the distance of a point $s$ to the set $J$. We finally write $D_{L,T}(x,y)$ to denote a distance-like function acting on the space of c\'adlag functions from $\mathbb{R^+}$ to $\mathbb{R}$ and defined similarly to the L\'evy-Prokhorov distance,
$$D_{L,T}(x,y):=\inf\left\{\delta>0:x_{(t-\delta)_+}-\delta\leq y_t\leq x_{t+\delta}+\delta ,\,0\leq t\leq T\right\}.$$
\begin{theorem}\label{maintheorem}
    Suppose that $G\in \mathcal{M}^C_+(\mathbb{R}^+)$ with $\limsup_{x\downarrow 0}g(x)<1$. Suppose further that at any time $T^*$ where $\Delta \Lambda_{T^*}>0$ and any $0<y<\Delta \Lambda_{T^*}$ with $\int_{\Lambda_{T^*-}}^{y+\Lambda_{T^*-}} V(T^*-,x)\textrm{d}x=y$,
    $$\partial_xV(T^*-,y+\Lambda_{T^*-})>0.$$ 
    Then, for all $T\geq 0$ and $\delta>0$, there exist constants $\tilde C_T$ and $C_{\delta,T}$ such that for any $G'\in \mathcal{M}^C_+(\mathbb{R}^+)$ and any solution $\Lambda^{g'}$ to the McKean-Vlasov equation \eqref{mv} with initial data $g'$, we have Lipschitz continuity in $L^1$,
    \[ \int_0^T|\Lambda_s-\Lambda^{g'}_s|\textrm{d}s\leq \tilde C_Td_L(G,G'),\] 
 and Lipschitz control in sup-norm away from the discontinuities,
 \[ \sup_{\{s\leq T\, :\, d(s,J)>\delta\}}|\Lambda_s-\Lambda_s^{g'}|\leq C_{\delta,T} d_L(G,G'). \]
 If, in addition, $\tilde V(T^*,0)<1$ at any blow-up time $T^*$ of $\Lambda'$,
 there exists a constant $C_T$ such that for any $G'\in \mathcal{M}_+^C(\mathbb{R}^+)$, and any solution $\Lambda^{g'}$ to \eqref{mv} with initial data $g'$,
 we also have Lipschitz control for the distance-like function $D_{L,T}$,
$$D_{L,T}(\Lambda,\Lambda^{g'})\leq \tilde C_Td_L(G,G').$$
\end{theorem}
The constraint that $\limsup_{x\downarrow 0}g(x)<1$, given later as condition \hyperlink{C1}{(C1)}, is used to ensure that there is no initial accumulation of blow-up times near time zero. 

The first constraint on the solution density at the jump times of $\Lambda$, given later as condition \hyperlink{C2}{(C2)}, avoids the potential for small perturbations to cause large changes in the size of jump discontinuities. Setting $U(T^*-,x)=\int_{\Lambda_{T^*-}}^x V(T^*-,y)\textrm{d}y-(x-\Lambda_{T^*-})$, this condition is equivalent to the non-existence of a point $x\in (\Lambda_{T^*-},\Lambda_{T^*})$ satisfying $$0=U(T^*-,x^*)=\partial_xU(T^*-,x^*)=\partial_{xx}U(T^*-,x^*)=\partial_{xxx}U(T^*-,x^*).$$ This means that $U(T^*-,.)$ cannot become too flat at any zero less than $\Lambda_{T^*}$. The physical jump condition corresponds to zeros of $U(T^*-,.)$ through $\Lambda_{T^*}=\inf\{x>\Lambda_{T^*-}:U(T^*-,x)<0\}$. The condition on $U$ thus enforces that the size of the discontinuity specified by this condition is not too sensitive to perturbations of $U(T^*-,.)$. We believe this condition to be a technical requirement of the proof, rather than a fundamental property required for Lipschitz stability. We also believe that such an occurrence is non-generic since $U$ solves the heat equation in between blow-up times.

The final constraint upon the solution density at the time of a blow-up discontinuity, given later as condition \hyperlink{C3}{(C3)}, is a local version of the weak feedback condition studied in \cite{5}, in which the authors are able to use simple arguments to determine controls on the behaviour of the free boundary. 
%Comment upon the jumps.

Applying the stability estimates that we develop, we also determine the convergence rates of two approximation schemes, in the presence of blow-ups. In Theorem \ref{mainlobster}, for the particle approximation $\Lambda^N$ investigated in \cite{blore2025particlesystemssupercooledstefan}, under the conditions of Theorem \ref{maintheorem}, we determine the existence of a constant $C_T$ such that for any $x>0$
$$\mathbb{P}\left(\sqrt{N}\int_0^T|\Lambda^N_s-\Lambda_s|\textrm{d}s\geq x\right)\leq 4\exp\left(-C_T\frac{x^2}{1+x/\sqrt{N}}\right),$$
for sufficiently large $N$. We also study a time-stepping approximation $\Lambda^h$ investigated in \cite{crs}. In Theorem \ref{numeric}, we show that there exists a constant $C_T$ such that
$$\int_0^T|\Lambda^h_s-\Lambda_s|\textrm{d}s\leq C_T(1+|\log(h)|)\sqrt{h}, \quad \forall h>0.$$
While we include only these two applications, the stability estimates can be applied in any setting where the McKean-Vlasov equation \eqref{mv} is perturbed by a controlled amount, for example by kinetic undercooling \cite{baker,10.1214/22-ECP482}.

\subsection{Strategy of the proof, technical contributions and outline}
To control the effect of perturbations on the corresponding free boundary, we study an operator $\Gamma:\tilde D^\alpha\rightarrow \tilde D^\alpha$.  The set $\tilde D^\alpha$ is the space of c\'adl\'ag functions from $[0,\infty)$ to $[-1,\alpha+1]$. $\Gamma$ is defined via 
\begin{align}
    &X_t(f)=X_{0-}+B_t-f_t,\nonumber\\
    &\tau(f)=\inf\{t\geq 0:X_t(f)\leq 0\},\label{gammadefn}\\
    &\Gamma(f)_t:= \alpha \mathbb{P}(\tau(f)\leq t).\nonumber
\end{align}
The random variables $X_{0-}$ and $B$ are exactly those in equation \eqref{mv}. 
Any solution to the McKean-Vlasov equation \eqref{mv} must be a fixed point of the operator $\Gamma$. Further, this operator is monotone and possesses a unique minimal fixed point, when viewed as an operator on the subspace of non-decreasing functions. This is also the minimal solution to the McKean-Vlasov equation \eqref{mv} \cite{minimal}. When uniqueness of solutions to the McKean-Vlasov equation \eqref{mv} holds, the minimal non-decreasing fixed point of $\Gamma$ therefore corresponds to the solution to the McKean-Vlasov equation \eqref{mv}. Due to this correspondence, perturbations of the equation \eqref{mv} correspond to perturbations of the operator $\Gamma$.

To bound the effect that perturbing $\Gamma$ has on the minimal fixed point, we loosely follow the strategy of \cite{Dembo_2019}, in which a discrete approximation to this problem is studied.  
The starting point is a monotonicity property, which is an adaptation of \cite[Proposition 2.1]{Dembo_2019} to our current setting.
\begin{proposition}
\label{monotonicity}
    Take $\varepsilon>0$ and $f$ a c\'adl\'ag function, with $f_{0-}=0$. Suppose that $\inf_{t\leq T}(f_t-\Gamma(f)_t)\geq \varepsilon$. Then, for any solution to the McKean-Vlasov equation \eqref{mv}, $$\Lambda_t\leq f_t \textrm{ for all }t\leq T.$$
    Suppose instead that $$\inf_{0\leq s\leq T}\inf_{x\leq \Delta f_s}\left(\Gamma(f_{.}\mathbbm{1}_{\{\cdot<s\}}+f_{s^-}\mathbbm{1}_{\{\cdot\geq s\}}+x\mathbbm{1}_{\{\cdot\geq s\}})_s-(f_{s-}+x)\right)\geq \varepsilon.$$ Then, for any solution to the McKean-Vlasov equation \eqref{mv}, $$\Lambda_t\geq f_t\textrm{ for all }t\leq T.$$
\end{proposition}
This result is proven in Appendix \ref{monotonicityproofsec}.

To prove Theorem \ref{maintheorem}, we will construct sets of c\'adl\'ag functions $(F^{\varepsilon})_{\varepsilon>0}$ and $(F^{-\varepsilon})_{\varepsilon>0}$ which satisfy the following properties on an interval $[a,b]$:
%Probably change how this is given. 
\begin{itemize}
    \item[\hypertarget{1}{(1)}]  For all $a\leq t\leq b$ and $\varepsilon>0$, $F^{-\varepsilon}_t\leq \Lambda_t \leq F^\varepsilon_t$.
    \item[\hypertarget{2}{(2)}] There exists a constant $C_{a,b}$ such that for all sufficiently small $\varepsilon>0$, \\$\int_a^b|F_s^\varepsilon-\Lambda_s|
    \textrm{d}s\leq C_{a,b}\varepsilon,$ $ \int_a^b|\Lambda_s- F_s^{-\varepsilon}|\textrm{d}s\leq C_{a,b}\varepsilon.$
    \item[\hypertarget{3}{(3)}] For all $\delta>0$, there exists a constant $C_{\delta,a,b}$ such that for all sufficiently small $\varepsilon>0$, \\$\sup_{\{a\leq s\leq b\,: \, d(s,J)>\delta\}}|F_s^\varepsilon- \Lambda_s|\leq C_{\delta,a,b} \varepsilon$ and $\sup_{\{a\leq s\leq b\,: \, d(s,J)>\delta\}}|\Lambda_s-F_s^{-\varepsilon}|\leq C_{\delta,a,b} \varepsilon.$
    \item[\hypertarget{4}{(4)}] For all sufficiently small $\varepsilon>0$, $\inf_{a\leq t\leq b}(F^\varepsilon_t-\Gamma(F^\varepsilon)_t)\geq \varepsilon$.
    \item[\hypertarget{5}{(5)}] For all sufficiently small $\varepsilon>0$, $$\inf_{a\leq t\leq b}\inf_{x\leq \Delta F^{-\varepsilon}_t}(\Gamma(F^{-\varepsilon}_{\cdot }\mathbbm{1}_{\{\cdot <t\}}+F^{-\varepsilon}_{t^-}\mathbbm{1}_{\{\cdot\geq t\}}+x\mathbbm{1}_{\{\cdot\geq t\}})_t -F^{-\varepsilon}_{t-}-x)\geq \varepsilon.$$
\end{itemize}

The motivation for the construction of such functions is as follows. Suppose that there exist sets of functions which satisfy the hypotheses \hyperlink{1}{(1)}-\hyperlink{5}{(5)} on the interval $[0,T]$. Consider $G'\in \mathcal{M}^C_+(\mathbb{R}^+)$ with Lebesgue density $g'$ and with $d_{L}(G,G')\leq \varepsilon/2(C+1)$. The conditions \hyperlink{4}{(4)} and \hyperlink{5}{(5)} ensure that $\Gamma$ acts as a contraction when applied to the functions $F^{\pm\epsilon}$. This implies that the functions $F^{2\varepsilon}$ and $F^{-2\varepsilon}$ satisfy the first and second hypotheses of Proposition \ref{monotonicity} respectively, when the initial data used in defining $\Gamma$ is taken to be $g'$ rather than $g$. By Proposition \ref{monotonicity}, any solution $\Lambda^{g'}$ is such that $F^{-2\varepsilon}_t\leq \Lambda^{g'}_t\leq F^{2\varepsilon}_t$ for $t\leq T$. The bounds \hyperlink{1}{(1)}, \hyperlink{2}{(2)} and \hyperlink{3}{(3)} further imply bounds on the distance between $\Lambda^{g'}$ and $\Lambda$. Therefore, if such sets of functions can be constructed, the distance between $\Lambda$ and $\Lambda^{g'}$ over the interval $[0,T]$ can be bounded. Under the additional final constraint of Theorem \ref{maintheorem} the construction of the functions $F^{\pm\varepsilon}$ will also yield bounds on $D_{L,T}(\Lambda,F^{\pm\varepsilon})$, which will transfer to bounds on $D_{L,T}(\Lambda,\Lambda^{g'})$.
%Maybw put a,b in here?

%Possibly change some of this.
Our main technical contribution is the construction of functions $F^{\pm\epsilon}$ that satisfy the hypotheses \hyperlink{1}{(1)}-\hyperlink{5}{(5)}. This presents a significant challenge since the operator $\Gamma$ does not act as a contraction under the uniform topology when applied to perturbations of the free boundary over time intervals including a blow-up discontinuity. Furthermore, for given functions $F^{\pm\epsilon}$ that satisfy the hypotheses \hyperlink{1}{(1)}-\hyperlink{3}{(3)}, we cannot expect to control $\Gamma(F^{\pm\epsilon })_t-F^{\pm\epsilon}_t$ through estimates on $|\Lambda_t-F^{\pm\epsilon}_t|$ since the value of $\Gamma(F^{\pm\epsilon})_t$ is dependent on the entire path of $F^{\pm\epsilon}$ up to time $t$, while $F^{\pm\epsilon}$ need not be close to $\Lambda$ at times close to a blow-up discontinuity. The majority of this work is dedicated to this construction. We assume throughout that $g$ is bounded by a constant $C$, and add additional hypotheses on $g$ in each section, in order to relate the assumptions of Theorem \ref{maintheorem}, to properties of the corresponding free boundary.

In Section \ref{regularafter}, we study the effect of perturbations of the initial data on the free boundary, when the initial data corresponds to post blow-up data $V(T^*,.)$. For such initial data, we obtain estimates on the perturbed free boundary, which apply over a small time interval in which no blow-up discontinuity of the unperturbed free boundary occurs. This is done by appropriately coupling solutions to \eqref{mv} with differing initial data and then applying It\^o's formula to relate the moments of the processes to the differences between the corresponding free boundaries.

Next, in Section \ref{regularbefore}, we study the operator $\Gamma$ when applied to functions $\Lambda_{t\pm\varepsilon}$. We determine that the operator acts as a contraction when applied to functions of this form. This is done by investigating the limit of $\varepsilon^{-1}(\Gamma(\Lambda_{\cdot\pm\varepsilon})_{t}-\Lambda_{t\pm\varepsilon})$. From the results of this section, we observe that there is a constant $h>0$ such that functions $F_t^{\pm\varepsilon}=\Lambda_{t\pm\varepsilon\mathbbm{1}_{\{t\geq (T^*-h)\}}}$ satisfy the hypotheses \hyperlink{1}{(1)}-\hyperlink{5}{(5)} on an interval $[T^*-h,T^*\mp\varepsilon]$.

\begin{figure}[h]

%\centering
\includegraphics[width=1\textwidth]{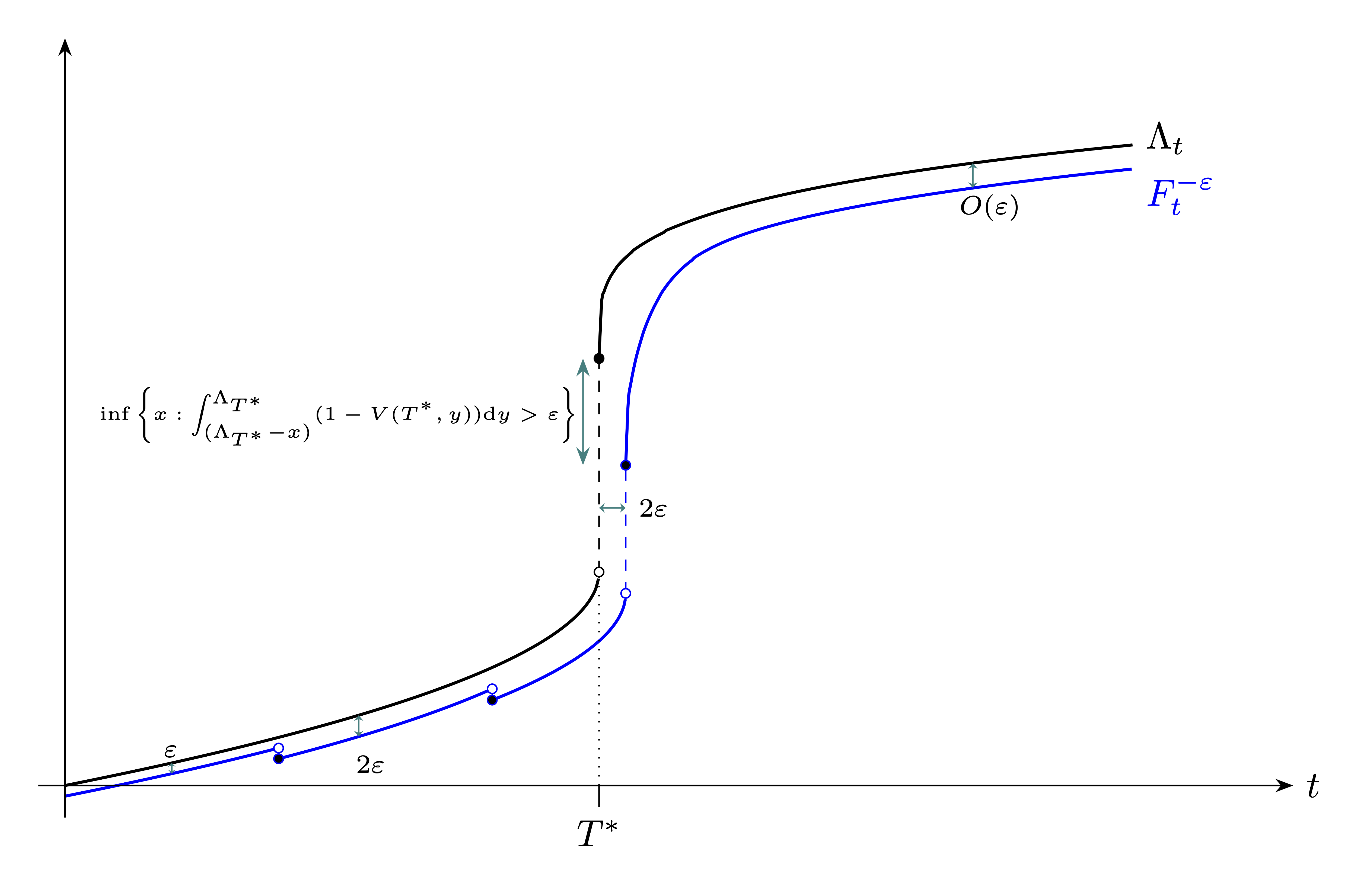}
\caption{Comparison of the constructed function $F^{-\varepsilon}$ to $\Lambda$. When $\Lambda$ remains smooth, $F^{-\varepsilon}$ is given by decreasing $\Lambda$ by increments of size $\varepsilon$. Near the blow-up time $T^*$, $F^{-\varepsilon}_t$ is approximately given by shifting $\Lambda$ backwards in time by $\varepsilon$. At the time $T^*+\varepsilon$, i.e. the jump time of $\Lambda_{\cdot -\varepsilon}$, $F^{-\varepsilon}$ jumps to a height strictly less than $\Lambda_{T^*}$. This ensures that the condition \protect\hyperlink{5}{(5)} holds along the jump. After this jump, $F^{-\varepsilon}$ then evolves via the solution to the McKean-Vlasov equation \eqref{mv} with initial density approximately $V((T^*-\varepsilon)-,x+F_{T^*+\varepsilon}^{-\varepsilon})$. This is a small perturbation of $ V(T^*-,x+\Lambda_{T^*})$, and the perturbed free boundary rapidly returns to within order $O(\varepsilon)$ of $\Lambda$.}
\label{fig1}
\end{figure}

In Section \ref{newsection}, we then construct functions which satisfy the hypotheses \hyperlink{1}{(1)}-\hyperlink{5}{(5)} on an arbitrarily large time interval $[0,T]$. With this established, we prove the result of Theorem \ref{maintheorem}. The construction is done by applying the results of Section \ref{regularbefore} to give bounds before blow-up, and then the results of Section \ref{regularafter} to give bounds after a blow-up.
%first setting $F^{\pm\varepsilon}_t=\Lambda_t\pm\varepsilon f_t$ at times where the free boundary $\Lambda$ is smooth, where $f_t$ is a non-decreasing step function. At times near a blow-up, the functions are taken to be given by $F^{\pm\varepsilon}_t=\Lambda_{t\pm\varepsilon}\pm\varepsilon f_t$. These are controlled by the results of Section \ref{regularbefore}. Finally, after a blow-up, the functions $F^{\pm\varepsilon}$ are given by the evolution of the free boundary in \eqref{mv}, when the post-blow-up data is perturbed. This corresponds to the data investigated in Section \ref{regularafter}. 
An example of the construction is given in Figure \ref{fig1}. 

Finally, in Section \ref{numericsec}, we determine the convergence rates of the numerical schemes. We show that these schemes are given by perturbations of \eqref{mv}, then apply our perturbation bounds to determine the convergence rates.

The appendices contain the proofs of a number of results which are deferred from the main text.

\subsection{Notation}

We use the following notation for densities associated with $X_t$, a solution to the McKean-Vlasov equation \eqref{mv}:
\begin{align*}
    \tilde V(t,x)\textrm{d}x&:=\alpha\mathbb{P}(X_t\in \textrm{d}x,\tau>t),\\
    \tilde V(t-,x)\textrm{d}x&:=\alpha\mathbb{P}(X_{t-}\in \textrm{d}x,\tau\geq t),\\
    V(t,x)\textrm{d}x&:=\alpha\mathbb{P}(X_t+\Lambda_t\in \textrm{d}x,\tau>t).
\end{align*}

We use $\mathcal{C}^\infty_b$ to denote the set of bounded, smooth functions from $\mathbb{R^+}$ to $\mathbb{R}.$ We also use $\mathcal C^\infty(A)$ to denote the set of smooth functions from $A$ to $\mathbb{R}$ and use $\mathcal{C}(A)$ to denote the set of continuous functions from a set $A$ to $\mathbb{R}$.

If $g$ and $ g'$ are integrable, measurable functions, we instead write $d_L(g,g')$ to denote the L\'evy-Prokhorov metric between the measures with Lebesgue density $g$ and $g'$:
$$d_L(g,g')=\inf\left\{\delta>0:\int_0^{(t-\delta)_+}g(x)\textrm{d}x-\delta\leq \int_0^tg'(x)\textrm{d}x\leq \int_0^{t+\delta}g(x)\textrm{d}x+\delta \,,\,\forall t\geq 0\right\}.$$
If $x$ and $y$ are c\'adl\'ag functions on $\mathbb{R}^+$, we write $D_{L,T}(x,y)$ to denote a distance-like function 
$$D_{L,T}(x,y):=\inf\left\{\delta>0:x_{(t-\delta)_+}-\delta\leq y_t\leq x_{t+\delta}+\delta ,\,t\leq T\right\}.$$
When $T=\infty$, and $x$ and $y$ are non-negative, non-decreasing functions, $d_{L,\infty}(x,y)$ is the L\'evy-Prokhorov distance between the measures with CDFs $x$ and $y$.

We use $W^{\alpha,\beta}$ to denote the Sobolev space of parameters $\alpha,\beta$ and with domain $\mathbb{R}^+$.

Throughout, $f'_t$ is used to denote the derivative of a differentiable function $f$, at the time $t$. For a c\'adl\'ag function $f$ we also write $(f)^c$ to denote the continuous part $(f)^c_t=f_t-\sum_{s\leq t}\Delta f_s.$ Further, for a given $t$, we write $f_{\cdot \wedge . t-}$ to denote the function $f_{s\wedge t-}=f_{s}\mathbbm{1}_{\{s<t\}}+f_{t-}\mathbbm{1}_{\{s\geq t\}}.$

Throughout, when writing a generic constant we will write $C(a)$ or $C_{a,b}$ to make explicit the dependence of the constant on parameters $a$ and $b$.
%For a c\'adl\'ag function $f$ we write $f_{\cdot \wedge t-}$ to denote the function $f_{(s\wedge t)-}=f_{s}\mathbbm{1}_{\{s<t\}}+f_{t-}\mathbbm{1}_{\{s\geq t\}}.$

Finally, we use $J$ to denote the set of blow-up times of $\Lambda'$, where we include zero if $\Lambda'$ is not finite at zero,
$$J:=\left\{t> 0\,:\,\limsup_{s\uparrow  t}\Lambda'_s=\infty\right\}\cup\left\{t\geq 0\,:\,\limsup_{s\downarrow  t}\Lambda'_s=\infty\right\}.$$
We write $d(s,J)$ for the distance of a point $s$ to this set $J$.
\section{Stability under perturbations of the initial data when the free boundary is continuous}
\label{regularafter}
In this section, we  analyse the effect of perturbations to the initial data when the unperturbed free boundary is continuous. This is done by relating the difference between the perturbed free boundary and the unperturbed free boundary to the moments of the corresponding solutions to the McKean-Vlasov equation \eqref{mv} when coupled through the initial condition and Brownian motion. As the unperturbed free boundary is continuous, this avoids the difficulties associated with jump discontinuities, simplifying the analysis within this section.
\subsection{Stability immediately after blow-up}
\label{regularaftersub}
We first consider initial data which satisfy the following regularity conditions:
\begin{itemize}
    \item[\hypertarget{A1}{(A1)}] $g\in \mathcal{C}^\infty_b\cap W^{2,\infty}$ and is analytic on $[0,\infty)$.
    \item[\hypertarget{A2}{(A2)}] There exists $d\in\mathbb{N}_0$ such that $\liminf_{x\downarrow 0}\frac{1-g(x)}{x^d}=C_d>0.$
\end{itemize}
Under such conditions, by \cite[Corollary 1.8]{munoz2026freeboundaryregularitywellposedness} there is a unique global solution to the McKean-Vlasov equation \eqref{mv}.

The primary motivation for the conditions \hyperlink{A1}{(A1)} and \hyperlink{A2}{(A2)} is that they correspond to taking $g=V(T^*,x+\Lambda_{T^*})$ for any $T^*> 0$ at which the free boundary $\Lambda$ jumps. Any bounds which apply to perturbations of such data can then be applied after a blow-up discontinuity.

To show this correspondence, we first note that  $V(T^*-,x)$ is analytic on $x\geq \Lambda_{T^*}$ and has bounded derivatives over $x\geq \Lambda_{T^*}$. This follows from \cite[Theorem 1.6]{munoz2026freeboundaryregularitywellposedness} together with interior estimates for solutions to the heat equation since $\Lambda_{T^*}>\Lambda_{T^*-}$. Thus, $g=V(T^*,x+\Lambda_{T^*})$ satisfies condition \hyperlink{A1}{(A1)}. Further, by the arguments of \cite[Theorem 3.3]{5}, $\limsup_{x\downarrow 0} V(T^*,x+\Lambda_{T^*})\leq 1$. If $V(T^*,\Lambda_{T^*})<1$, the condition \hyperlink{A2}{(A2)} is satisfied with $d=0$. By \cite[Theorem 1.4]{munoz2026freeboundaryregularitywellposedness}, no blow-up can occur immediately after the time $T^*$. Therefore, if $V(T^*,\Lambda_{T^*})=1$, the first non-zero derivative at $\Lambda_{T^*}$ must be negative. This means that $\lim_{x\downarrow 0}\frac{1-V(T^*,x+\Lambda_{T^*})}{x^d}$ is strictly positive for the integer $d$ which corresponds to the first non-zero derivative. Therefore, $V(T^*,x+\Lambda_{T^*})$ also satisfies the condition \hyperlink{A2}{(A2)}. Due to the physical jump condition, the integer $d$ must be even, though this is not needed for the results of this section to hold.

 We write $\Lambda^{+\varepsilon}$ to denote the solution of the McKean-Vlasov equation \eqref{mv} with initial data $g(x+\varepsilon)\mathbbm{1}_{\{x\geq -\varepsilon\}}$ and  $\Lambda^{-\varepsilon}$ the solution to the McKean-Vlasov equation \eqref{mv} with initial data $g(x-\varepsilon)$. By application of \cite[Corollary 3.8]{munoz2026freeboundaryregularitywellposedness}, the solution to the McKean-Vlasov equation \eqref{mv} with such initial data is unique.
 
\begin{proposition}\label{propadop}
    Suppose that $g(x)$ satisfies conditions \hyperlink{A1}{(A1)} and \hyperlink{A2}{(A2)}. There exist $S>0$ and $C_S>0$ such that for all sufficiently small $\varepsilon>0$,
$$\int_0^S|\Lambda_s-\Lambda_s^{\pm\varepsilon}|ds\leq C_S\varepsilon.$$
Further, for all $\delta\in(0,S)$, there exists $\tilde C_{\delta,S}$ such that for all sufficiently small $\varepsilon>0$,
$$\sup_{\delta\leq s\leq S}|\Lambda_s-\Lambda_s^{\pm\varepsilon}|\leq \tilde C_{\delta,S}\varepsilon.$$
\end{proposition} 

The results of Proposition \ref{propadop} imply that the functions $\Lambda^{\pm\varepsilon}\pm\varepsilon$ satisfy the hypotheses \hyperlink{2}{(2)} and \hyperlink{3}{(3)} for $a=0$ and $b=S$. Furthermore, by definition $\Lambda^{\pm\varepsilon}_t=\Gamma(\Lambda^{\pm\varepsilon}\pm\varepsilon)_t$, so that the hypotheses \hyperlink{4}{(4)} and \hyperlink{5}{(5)} are also fulfilled. Finally, it is clear that $\Lambda^{-\varepsilon}_t-\varepsilon\leq \Lambda_t\leq \Lambda_t^{\varepsilon}+\varepsilon $. Therefore, Proposition \ref{propadop} implies that the functions $\Lambda^{\pm\varepsilon}$ satisfy the hypotheses required by the functions $F^{\pm\varepsilon}$, at least on a small time interval. 

The rest of this section is dedicated to the proof of Proposition \ref{propadop}. The intermediate lemmas are proved largely by lengthy calculations. Their proofs are given in Appendix \ref{appendixpostblowup}. Throughout the rest of this Section, we shall assume that $g$ satisfies conditions \hyperlink{A1}{(A1)} and \hyperlink{A2}{(A2)}. To reduce notation, we will also assume that $g$ is a probability density, i.e. $\alpha=1$. The arguments can be repeated analogously for any finite positive $\alpha$.

We begin the proof with two results that establish the regularity of the functions $\Lambda^{\pm\varepsilon }_t$.
\begin{lemma}
\label{smooth}
    There exists $S>0$ such that $\Lambda_t^{\varepsilon}$ and $\Lambda_t^{-\varepsilon}$ are continuously differentiable on $(0,S]$ for all sufficiently small $\varepsilon>0$. Furthermore, $\Lambda^{-\varepsilon}$ is continuous at time zero for all $\varepsilon>0$.
\end{lemma}
\begin{lemma}
\label{bdsmooth}
    For $S>0$ as given in Lemma \ref{smooth} and any $0<\delta<S$, there exists a non-negative constant $C_{\delta}$ such that $0\leq (\Lambda^{\pm\varepsilon})'_t\leq C_{\delta}$ for all $\delta \leq t\leq S$ and all sufficiently small $\varepsilon>0.$
\end{lemma}
\begin{remark}
\label{remarkonbds}
The results of the two preceding lemmas hold only under the assumption that there exists $x^*,S>0$ such that $\sup_{x\leq x^*}g(x)\leq 1$ and $\Lambda^{\varepsilon}_S\leq x^*/2$ for all sufficiently small $\varepsilon$. The constants $C_\delta$ then depend only on $x^*$ and $S$. The condition on $\Lambda^\varepsilon$ holds when $\Lambda$ is continuous at zero and $\Lambda^{\varepsilon}$ converges uniformly to $\Lambda$ in some neighbourhood of zero. The conditions \hyperlink{A1}{(A1)} and \hyperlink{A2}{(A2)} ensure that this is satisfied.
\end{remark}
 %The proofs are given in Appendix \ref{appendixpostblowup}.
Using these regularity results, we shall show that the conclusion of Proposition \ref{propadop} holds for $\Lambda_t^{-\varepsilon}$. The conclusion for $\Lambda_t^{\varepsilon}$ follows through a simple modification and will be sketched. 

We couple solutions to the McKean-Vlasov equation \eqref{mv} with shifted initial data through their Brownian motions and initial conditions. Let $X_{0-}$ be a random variable distributed via the density $g(x)$ and $B$ an independent standard Brownian motion. We define
\begin{align*}
    X_t&:=X_{0-}+B_t-\Lambda_t,\\
    X_t^{-\varepsilon}&:=X_{0-}+\varepsilon+B_t-\Lambda_t^{-\varepsilon},\\
    \tau&:=\inf\{t\geq0: X_t\leq 0\},\\
    \tau^{-\varepsilon}&:=\inf\{t\geq 0:X_t^{-\varepsilon}\leq 0\}.
\end{align*}
 Applying It\^o's formula and the optional stopping theorem, we observe the following:
\begin{lemma}\label{usesIto}
Fix $S$ as given in Lemma \ref{smooth}. For all sufficiently small $\varepsilon>0$ and all $t\leq S$,
\begin{equation} \varepsilon\Lambda_t =-\frac{(\Lambda_t-\Lambda_t^{-\varepsilon})^2}{2}+(\Lambda_t-\Lambda_t^{-\varepsilon})\mathbb{E}(X_t^{-\varepsilon}|\tau\leq t,\tau^{-\varepsilon}>t),\label{quadraticbound} \end{equation}
and
\begin{align}
&\mathbb{E}((X_t^{-\varepsilon})^2\mathbbm{1}_{\{\tau\leq t,\tau^{-\varepsilon}>t\}})=\varepsilon^2\Lambda_t+\frac{(\Lambda_t-\Lambda_t^{-\varepsilon})^3}{3}+\varepsilon\Lambda_t^2-2\varepsilon\Lambda_t\Lambda_t^{-\varepsilon}+\int_0^t(\Lambda_s-\Lambda_s^{-\varepsilon})ds.\label{l1bound}
\end{align}
\end{lemma}
%The proof is given in Appendix \ref{appendixpostblowup}.
The first moment allows us to control the difference in the free boundaries at a fixed time, while the second moment allows us to control the difference integrated over time. Rearranging these expressions, we obtain the following corollary:
\begin{corollary}\label{usesitocor}
    Let $S$ be as given in Lemma \ref{smooth}. There exists a constant $C_S$ and a family of constants  $\epsilon_{S,\tilde C}>0$ such that if $0<\varepsilon<\epsilon_{S,\tilde C}$, $t\leq S$ and  
    $\mathbb{E}(X_t^{-\varepsilon}|\tau\leq t,\tau^{-\varepsilon}>t)\geq \tilde C$, $$\Lambda_t-\Lambda_t^{-\varepsilon}\leq \left(\frac{2\varepsilon}{\tilde C}\right),$$
    and 
    $$\int_0^t(\Lambda_s-\Lambda^{-\varepsilon}_s)ds\leq C_S \varepsilon\left(1+\tilde C^{-1}\right).$$
\end{corollary}
%The proof is given in Appendix A.

To conclude the result of Proposition \ref{propadop} for the case of $\Lambda^{-\varepsilon}$, it is therefore sufficient to establish the following result:
\begin{lemma}
\label{lemlem}
      Let $S$ be as given in Lemma \ref{smooth} and fix $t\leq S$. For $\delta>0$, there exists a constant $\tilde C_{\delta,S}$ such that for all sufficiently small $\varepsilon>0$ and all $t\in [\delta,S]$, 
      %at least one of the following statements holds:
      %\begin{enumerate}
           $$\mathbb{E}(X_t^{-\varepsilon}|\tau\leq t,\tau^{-\varepsilon}>t)\geq \tilde C_{\delta,S}.$$
%          \item $\Lambda_t-\Lambda_t^{-\varepsilon} \leq 5\varepsilon$.
      %\end{enumerate}
\end{lemma}
This result follows from elementary calculations and the bounds on $(\Lambda^{-\varepsilon})'_t$ for $\delta\leq t\leq S$. The conclusion of Proposition \ref{propadop} for the case of $\Lambda^{-\varepsilon}$ follows.
%The proof of this result is largely elementary and is given in Appendix \ref{appendixpostblowup}.

\begin{proof}[Proof of Proposition \ref{propadop} for $\Lambda^{-\varepsilon}$.]
Fix $t\leq S$ as given in Lemma \ref{smooth}. Fix $0<\delta\leq S$. By Lemma \ref{lemlem}, for sufficiently small $\varepsilon>0$, and all $t\in[\delta,S]$, the condition of Corollary \ref{usesitocor} holds with constant $\tilde C=\tilde C_{\delta,S}$. The result of Corollary \ref{usesitocor} then implies the results of Proposition \ref{propadop} for $\Lambda^{-\varepsilon}$. The constants in the conclusion of the current proposition are not the same as those in Corollary \ref{usesitocor} and Lemma \ref{lemlem}.
\end{proof}

To prove that the conclusion of Proposition \ref{propadop} holds for $\Lambda^\varepsilon$, we may proceed almost identically to the case of $\Lambda^{-\varepsilon}$, hence we only sketch the proof.
%There is a single qualitative difference in performing the method of proof as for $\Lambda^{-\varepsilon}$, due to the existence of a jump in $\Lambda^{\varepsilon}$ at time zero, to some $\Lambda^{\varepsilon}_0> 0$. This leads to the replacement of the equalities in the application of It\^o's formula, v %This jump is such that $\int_{-\varepsilon}^{\Lambda^{\varepsilon}_0}g(x+\varepsilon)dx=\Lambda_0^{\varepsilon}$. From the condition \hyperlink{A2}{(A2)}, it therefore holds that $\Lambda_0^{\varepsilon}=O\left( ((d+1)\varepsilon/C_d\right)^{1/(d+1)})_{\varepsilon\downarrow 0}$. With this control on the jump term, computations may proceed in the same manner as the $\Lambda^{-\varepsilon}$ case.
First, in the same manner as for $\Lambda^{-\varepsilon}$, we define 
 \begin{align*}
     X_t^\varepsilon&:=-\varepsilon+X_{0-}+B_t-\Lambda_t^{\varepsilon},\\
     \tau^\varepsilon&:=\inf\{t\geq 0:X_t^\varepsilon\leq 0\}.
 \end{align*}
 We again apply It\^o's formula and the optional stopping theorem to determine formulae for the first two moments.
\begin{lemma}
\label{bdbdbdbd}
Fix $t\leq S$ for $S$ as specified in Lemma \ref{smooth}.
  \begin{align}\mathbb{E}(X_t|\tau>t,\tau^{\varepsilon}\leq t)(\Lambda_t^\varepsilon-\Lambda_t)\leq (\Lambda^{\varepsilon}_t-\Lambda_t)^2/2+\varepsilon\Lambda_t^{\varepsilon}.\label{bdbdbdeq}\end{align}
Furthermore,
    \begin{align}
&\mathbb{E}((X_t)^2\mathbbm{1}_{\{\tau^{\varepsilon}\leq t,\tau^{}>t\}})+4\varepsilon\Lambda_t^{\varepsilon}+2(\Lambda_t-\Lambda_t^{\varepsilon})^2\label{l1bound2}\\
&\qquad \qquad\geq \varepsilon^2\Lambda_t+\frac{(\Lambda_t^{\varepsilon}-\Lambda_t^{})^3}{3}+\varepsilon\Lambda_t^2-2\varepsilon\Lambda_t\Lambda_t^{\varepsilon}+\int_0^t(\Lambda_s^\varepsilon-\Lambda_s)\textrm{d}s.\nonumber
\end{align}
\end{lemma}
It follows that to establish the bounds given in Proposition \ref{propadop}, it is sufficient to lower bound $\mathbb{E}(X_t|\tau>t,\tau^{\varepsilon}\leq t)$ for $t\geq \delta$ and all sufficiently small $\varepsilon>0$. Such a bound can be established through analogous arguments to the proof of Lemma \ref{lemlem}, using the upper bound on $(\Lambda_t^\varepsilon)'$ rather than on $( \Lambda_t^{-\varepsilon})'$. The conclusion of Proposition \ref{propadop} then follows.

\subsection{Stability across continuous blow-ups}
\label{ctsblowup}
In Proposition \ref{propadop}, $S>0$ is chosen such that blow-up in $\Lambda'$ does not occur on $(0,S]$. The main tools are the formulae obtained by application of It\^o's formula in Lemmas \ref{usesIto} and \ref{bdbdbdbd}. The computations using It\^o's formula can also be performed for time intervals on which $\Lambda$ remains continuous thereby allowing the results of the previous section to be extended. We now fix $S>0$ and impose the following additional condition:
\begin{itemize}
    \item[\hypertarget{A3}{(A3)}] $\Lambda$ is continuous on $[0,S]$ and continuously differentiable at $S$.
\end{itemize}
The main aim of this section is to show the following result:
\begin{proposition}
    \label{propadopcontversion} Suppose that $g$ satisfies conditions \hyperlink{A1}{(A1)}, \hyperlink{A2}{(A2)} and \hyperlink{A3}{(A3)}. Then, there exists $C_S>0$ such that for all sufficiently small $\varepsilon>0$, 
$$\int_0^S|\Lambda_s-\Lambda_s^{\pm\varepsilon}|\textrm{d}s\leq C_S\varepsilon.$$
  Further, for all $\delta<diam((J\cap[0,S])\cup \{0,S\})/2$ there exists $\tilde C_{\delta,S}$ such that for all sufficiently small $\varepsilon>0,$
  $$\sup_{\{s\leq S\,:\,d(s,(J \cap[0,S])\cup \{0\})\geq  \delta\}}|\Lambda_s-\Lambda_s^{\pm\varepsilon}|\leq \tilde C_{\delta,S}\varepsilon.$$
\end{proposition}
This result follows largely by small modifications to the proof of Proposition \ref{propadop}. As in Section \ref{regularaftersub}, the intermediate lemmas are proven through lengthy calculations and the proofs are given in Appendix \ref{appendixctsblowop}. Further, we assume that $\alpha=1$ in order to reduce notation. The proof can be carried out for any positive $\alpha$ using the same arguments.

To prove Proposition \ref{propadopcontversion}, we will first determine regularity results of the type of Lemmas \ref{smooth} and \ref{bdsmooth}, for times in $[0,S]$ which are bounded away from blow-up times. We define functions $V^{\pm\varepsilon}$ via:
\begin{align*}
    \tilde V^{\pm\varepsilon}(t,x)\textrm{d}x&:=\mathbb{P}(X_t^{\pm\varepsilon}\in \textrm{d}x,\tau^{\pm\varepsilon}>t),\\
    V^{\pm\varepsilon}(t,x)&:=\tilde V^{\pm\varepsilon}(t,x-\Lambda_t^{\pm\varepsilon}).
\end{align*}
Since $\Lambda^\varepsilon_s\geq \Lambda_s$ at all times, it is immediate that 
\begin{align}\tilde V^{\varepsilon}(t,x)\leq \sup_{\{y\leq x+ \varepsilon+\sup_{s\leq S}|\Lambda_s^\varepsilon-\Lambda_s|\}}\tilde V(t,y).\label{upperbd1}\end{align}
We can also compute
\begin{align}
    &\tilde V^{-\varepsilon}(t,x)\nonumber\\
    &=  \tilde V(t,x-\Lambda_t+\Lambda_{t}^{-\varepsilon}-\varepsilon)+\partial_y\mathbb{P}(X_t\leq y,\tau^{-\varepsilon}>t\geq \tau)|_{y=x-\Lambda_t+\Lambda_t^{-\varepsilon}-\varepsilon}\nonumber,\\
    &\leq  \tilde V(t,x-\Lambda_t+\Lambda_t^{-\epsilon}-\epsilon)\nonumber\\ &\qquad +\int_0^t\partial_y\mathbb{P}\left(B_{t-s}\leq y,\inf_{l\leq t-s}(B_l-\Lambda_{l+s}+\Lambda_s)\geq -\varepsilon-\sup_{s\leq S}|\Lambda_s-\Lambda_s^{-\varepsilon}|\right)\Big|_{y=x-\Lambda_s+\Lambda_t^{-\varepsilon}-\varepsilon}\textrm{d}\Lambda_s.\nonumber
\end{align}
The inequality follows by conditioning on $\tau$, applying the strong Markov property, and increasing the value of $\Lambda_s-\Lambda_s^{-\epsilon}$ to decrease the probability of killing. To upper bound this, we ignore the downward movement of $-\Lambda_{t+s}+\Lambda_s$ given in the killing term in the integrand. The killed Brownian density can then be explicitly computed; hence, we obtain the following bound for $x>0$,
\begin{align}
    \tilde V^{-\varepsilon}(t,x)&\leq  \sup_{\{y\leq x+ \sup_{s\leq S}|\Lambda_s^{-\varepsilon}-\Lambda_s|\}}\tilde V(t,y)\nonumber\\
    &\qquad+\int_0^t\left(\frac{(2(t-s)^{-1/2}(\varepsilon+\sup_{s\leq S}|\Lambda_s-\Lambda_s^{-\varepsilon}|))\wedge 1}{\sqrt{t-s}}\right)\textrm{d}\Lambda_s.\label{upperbd2}
\end{align}

By \cite[Theorem 1.2]{bakerperturb}, $\Lambda^{\varepsilon}$ and $\Lambda^{-\varepsilon}$ both converge uniformly to $\Lambda$ on $[0,S]$. Further, by \cite[Theorem 1.6]{munoz2026freeboundaryregularitywellposedness}, for any $\delta>0$, there exists $x_\delta$ such that \\$\sup_{\{t\leq S\,:\,d(t,(J\cap [0,S]\cup \{0\})>\delta\}}\sup_{x\leq x_\delta} \tilde V(t,x)<1/2$. As noted in Remark \ref{remarkonbds}, the key bounds for the proofs of Lemmas \ref{smooth} and \ref{bdsmooth} are an upper bound on the solution density near zero and uniform control on $|\Lambda^{\varepsilon}_t-\Lambda_t|$. The bounds \eqref{upperbd1} and \eqref{upperbd2} are therefore sufficient to replace the bounds given by the conditions \hyperlink{A1}{(A1)} and \hyperlink{A2}{(A2)}, at least at times which are bounded away from the set $J$. Arguing analogously to the proofs of Lemmas \ref{smooth} and \ref{bdsmooth}, we may determine corresponding smoothness properties in the current setting.
\begin{lemma}
\label{smooth2}
    Suppose that $\delta>0$ is such that $\delta<diam((J\cap[0,S])\cup \{0,S\})/2$ and that $t\leq S$ is such that $d(t,(J\cap [0,S])\cup\{0\})\geq \delta$. Then, 
     $\Lambda_t^{\varepsilon}$ and $\Lambda_t^{-\varepsilon}$ are continuously differentiable at $t$.
\end{lemma}
\begin{lemma}
\label{bdsmooth2}
    For all $\delta<diam((J\cap[0,S])\cup \{0,S\})/2$, there exists $C_{\delta}$ such that 
    $$0\leq ( \Lambda^{\pm\varepsilon})'_t\leq C_{\delta},$$ 
    for all $t\leq S$ with $d(t,(J\cap [0,S])\cup \{0\})\geq \delta$ and all sufficiently small $\varepsilon>0$.
\end{lemma}

With regularity established, we first prove the result of Proposition \ref{propadopcontversion} for $\Lambda^{\varepsilon}$. %Since blow-ups can occur in $\dot\Lambda$, this could lead to jump discontinuities in $\Lambda^{\pm\varepsilon}$, at times near such a blow-up. 
We define a process $A_t^\varepsilon$ which captures the behaviour of $X^\varepsilon$ when jumps occur.
$$A_t^\varepsilon:=\sum_{s\leq t}\left(\mathbb{E}(X_{s-}^\varepsilon\mathbbm{1}_{\{\tau^\varepsilon=s\}})-\frac{(\Delta\Lambda_s^{\varepsilon})^2}{2}\right).$$
The physical jump condition specifies that $\mathbb{P}(X_{s-}^{\varepsilon}\leq x,\tau^{\varepsilon}\geq s)\geq x$ for $0\leq x\leq \Delta \Lambda_s^\varepsilon$, with equality at $x=\Delta \Lambda_s^\varepsilon$. Therefore, $A^\varepsilon$ decreases at each jump time of $\Lambda^\varepsilon$.

We apply It\^o's formula and the optional stopping theorem to obtain a generalisation of Lemma \ref{bdbdbdbd}.
%s of Lemma \ref{usesIto} and .
\begin{lemma}\label{usesItoplus}
    For all $t\leq S$,
    \begin{align}
    &\mathbb{E}(X_t|\tau>t,\tau^{\varepsilon}\leq t)(\Lambda^\varepsilon_t-\Lambda_t)=\varepsilon\Lambda_t^\varepsilon+\frac{(\Lambda_t^\varepsilon-\Lambda_t)^2}{2}+A_t^\varepsilon.
\end{align}
Furthermore,
    \begin{align}
    &\mathbb{E}((X_t)^2\mathbbm{1}_{\{\tau^\varepsilon\leq t,\tau>t\}})\nonumber\\
    &=\varepsilon^2\Lambda_t^\varepsilon-2\varepsilon\Lambda_t\Lambda_t^\varepsilon+\varepsilon(\Lambda_t^\varepsilon)^2+\frac{(\Lambda_t^\varepsilon-\Lambda_t)^3}{3}+\int_0^t(\Lambda_l^\varepsilon-\Lambda_l)dl-2\int_0^tA_l^\varepsilon \textrm{d}\Lambda_l\label{usesItoplussecondeq}\\
    &\quad +\sum_{s\leq t}\mathbb{E}\left(((X_{s-}^\varepsilon)^2+2X^\varepsilon_{s-}(\varepsilon+\Lambda_{s-}^\varepsilon-\Lambda_s)-(\Delta \Lambda_s^\varepsilon)^2/3-\Delta \Lambda_s^\varepsilon(\varepsilon+\Lambda_{s-}^\varepsilon-\Lambda_s))\mathbbm{1}_{\{\tau^\varepsilon=s\}}\right).\nonumber
\end{align}
\end{lemma}
The final term on the right-hand side of the equation \eqref{usesItoplussecondeq} can be bounded using $A^\varepsilon_t$. For $s>0$, we rewrite this as 
\begin{align*}
&\mathbb{E}(((X_{s-}^\varepsilon)^2+2X^\varepsilon_{s-}(\varepsilon+\Lambda_{s-}^\varepsilon-\Lambda_s)-(\Delta \Lambda_s^\varepsilon)^2/3-\Delta \Lambda_s^\varepsilon(\varepsilon+\Lambda_{s-}^\varepsilon-\Lambda_s))\mathbbm{1}_{\{\tau^\varepsilon=s\}})\\
&\qquad=\int_0^{\Delta \Lambda^{\varepsilon}_s}(x+\varepsilon+\Lambda_{s-}^{\varepsilon}-\Lambda_s)^2(\mathbb{P}(X_{s-}^{\varepsilon}\in \textrm{d}x,\tau^{\varepsilon}\geq s)-\textrm{d}x),\\
&\qquad=2\int_0^{\Delta \Lambda_s^\varepsilon}(x-\mathbb{P}(X_{s-}^{\varepsilon}\leq x,\tau^{\varepsilon}\geq s))(x+\varepsilon+\Lambda_{s-}^\varepsilon-\Lambda_s)\textrm{d}x.\end{align*}
By the physical jump condition, the integrand is negative. Since $0\leq \Lambda_s\leq \Lambda_s^\varepsilon\leq 1$ at all times, for $\varepsilon<1$ this can be further bounded below by 
$$-4\int_0^{\Delta \Lambda_s^\varepsilon}(\mathbb{P}(X_{s-}^{\varepsilon}\leq x,\tau^{\varepsilon}\geq s)-x)\textrm{d}x.$$
This is exactly equal to $4\left(\mathbb{E}(X_{s-}^\varepsilon\mathbbm{1}_{\{\tau^\varepsilon=s\}})-\frac{(\Delta\Lambda_s^{\varepsilon})^2}{2}\right)$. For $s=0$, there is an additional term of the form $\int_0^\epsilon((x-\epsilon)^2+2(x-\varepsilon)\varepsilon) g(x)\textrm{d}x$, which is greater than $-2C\epsilon^2$. Therefore, the sum
\begin{align*}&\sum_{s\leq t}\mathbb{E}(((X_{s-}^\varepsilon)^2+2X^\varepsilon_{s-}(\varepsilon+\Lambda_{s-}^\varepsilon-\Lambda_s)-(\Delta \Lambda_s^\varepsilon)^2/3-\Delta \Lambda_s^\varepsilon(\varepsilon+\Lambda_{s-}^\varepsilon-\Lambda_s))\mathbbm{1}_{\{\tau^\varepsilon=s\}})\\
&\qquad\geq 4A_t^\varepsilon-2C\varepsilon^2\geq -4\varepsilon\Lambda_t^{\varepsilon}-2(\Lambda_t^\varepsilon-\Lambda_t)^2-2C\varepsilon^2.\end{align*}
An identical result to Corollary \ref{usesitocor} can then be proven by rearranging the formulae given in Lemma \ref{usesItoplus}, applying the upper bound $A_t^\varepsilon\leq 0$ and then the lower bound on the sum term.
\begin{lemma}\label{lemmaboundctsplus}
    There exists a constant $C_S$ and a family of constants $\epsilon_{S,\tilde C}>0$ such that if $t\leq S$, $0<\varepsilon<\epsilon_{S,\tilde C}$, and $\mathbb{E}(X_t|\tau^\varepsilon\leq t,\tau\geq t)\geq \tilde C$, 
    $$\max\left(\Lambda_t^\varepsilon-\Lambda_t,\int_0^t(\Lambda_s^\varepsilon-\Lambda_s)\textrm{d}s\right)\leq C_S\varepsilon\left(1+\tilde C^{-1}\right).$$
\end{lemma}
The result of Proposition \ref{propadopcontversion} for $\Lambda^{\varepsilon}$ follows.
\begin{proof}[Proof of Proposition \ref{propadopcontversion} for $\Lambda^{\varepsilon}$.]
Fix any $\delta<diam((J\cap[0,S])\cup \{0\})/2$. The arguments of Lemma \ref{lemlem} can be repeated by replacing the bounds of Lemma \ref{bdsmooth} with those of Lemma \ref{bdsmooth2}. The condition required for the result of Lemma \ref{lemmaboundctsplus} thus holds with a uniform constant $\tilde C(\delta)$ over all $t\leq S$ with $d(t,(J\cap[0,S])\cup\{0\})\geq \delta$. Therefore, by the result of Lemma \ref{lemmaboundctsplus}, there exists a constant $D(\tilde C(\delta),S)$ such that $(\Lambda_t^\varepsilon-\Lambda_t)\leq D(\tilde C(\delta)) \varepsilon$ and $\int_0^t(\Lambda^\varepsilon_s-\Lambda_s)\textrm{d}s\leq D(\tilde C(\delta),S) \varepsilon$ for all sufficiently small $\varepsilon$, uniformly over all $t\leq S$ with $d(t,(J\cap [0,S])\cup\{0\})\geq  \delta$. By the assumption that $\Lambda$ is continuously differentiable at $S$, $\delta>0$ can be chosen so that $d(S,(J \cap[0,S])\cup{\{0\}})\geq \delta.$ The bound on the $L^1$ distance therefore extends up to the time $S$.
\end{proof}

To prove the result for $\Lambda^{-\varepsilon}$, we instead determine that there are no jump discontinuities of $\Lambda^{-\varepsilon}$ in $[0,S]$.
\begin{lemma}
\label{muchshorternow}
    $\Lambda^{-\varepsilon}$ is continuous on $[0,S]$.
\end{lemma}
Since both $\Lambda$ and $\Lambda^{-\varepsilon}$ are continuous on the interval, Ito's formula can be applied exactly as in Lemma \ref{usesIto}, and an identical expression holds. The proof then proceeds almost identically to that of Proposition \ref{propadop}, replacing the results of Lemmas \ref{smooth} and \ref{bdsmooth} in the arguments with those of Lemmas \ref{smooth2} and \ref{bdsmooth2}, as was done in proof of Proposition \ref{propadopcontversion} for $\Lambda^\varepsilon$.

\section{Local contractivity near blow-up discontinuities}
\label{regularbefore}
\subsection{Local contractivity up to a jump time}
\label{regularbeforesub}
In this section, we show that up to a jump time, the operator $\Gamma$ acts as a contraction when applied to $\Lambda$ perturbed in time. This result is a consequence of the explicit singular behaviour of $\Lambda$ near a blow-up time, which is substituted into $(\Gamma(\Lambda_{\cdot \pm\varepsilon\mathbbm{1}_{\{\cdot\geq t\}}})_s-\Lambda_{s\pm\varepsilon})/{\varepsilon}$. The contractive behaviour yields a strict bound between the perturbed free boundary $\Lambda_{\cdot \pm\varepsilon}$ and its behaviour under the operator $\Gamma$. This is the key property used to construct functions satisfying the hypotheses \hyperlink{1}{(1)}-\hyperlink{5}{(5)} on an interval with a blow-up discontinuity.

We assume the following condition:
\begin{itemize}
    \item[\hypertarget{B1}{(B1)}] There exists $T>0$ such that only one blow-up in $\Lambda'$ occurs on $[0,T]$. The blow-up time is given by $T^*<T$. At this time $\Delta \Lambda_{T^*}>0$.
\end{itemize}
\begin{remark}
By \cite[Theorem 1.3]{munoz2026freeboundaryregularitywellposedness} and \cite[Theorem 1.1]{3}, this condition implies that
    $$\Lambda\in \mathcal{C}^\infty((0,T]\backslash \{T^*\}) \textrm{ and }V\in \mathcal{C}^\infty(\{(t,x)\in \mathbb{R^+}\times \mathbb{R}^+:x\geq \Lambda_{t^+},\, t\in (0,T]\})$$
    forms a classical solution to the supercooled Stefan problem on $t\in (0,T^*)$ and \\$t\in (T^*,T]$.
    \end{remark}
%In subsequent sections, we will improve upon these conditions, due to the smoothing effects of the heat equation for the first two conditions and by iterating between blow ups for the third condition.

We define sequences of processes which control $\Gamma$ when applied to time-shifted versions of $\Lambda$:
$$L^{t,\varepsilon}_s:=\frac{\Lambda_{s+\varepsilon\mathbbm{1}_{\{s\geq t\}}}-\Gamma\left(\Lambda_{\cdot+\varepsilon \mathbbm{1}_{\{\cdot\geq t\}}}\right)_s}{\varepsilon}, \qquad
t<T^*, s\geq 0,$$
$$\tilde L_s^{t,\varepsilon}:=\frac{\Gamma(\Lambda_{\cdot-\varepsilon \mathbbm{1}_{\{\cdot\geq t\}}})_s-\Lambda_{s-\varepsilon\mathbbm{1}_{\{s\geq t\}}}}{\varepsilon},\qquad t<T^*, s\geq 0.$$

The main result of this section is a uniform lower bound on $L_s^{t,\varepsilon}$ and $\tilde L_s^{t,\varepsilon}$. By the definition of these functions, this is equivalent to $\Gamma$ acting as a contraction when applied to functions of the form $\Lambda_{s\pm\varepsilon\mathbbm{1}_{\{s\geq t\}}}$.
\begin{proposition}
\label{blowupcor3}
    There exists $\tilde C>0$ and $0\leq S<T^*$ such that for all $S\leq t<T^*$, for all $\varepsilon>0$ sufficiently small,
    $$\min\left(\inf_{t\leq s< T^*-\varepsilon}L^{t,\varepsilon}_s,\inf_{t\leq s< T^*+\varepsilon}\tilde L^{t,\varepsilon}_s\right)\geq \tilde C.$$
    %If no jump occurs at the time $T^*$, then for all $t<T^*$ sufficiently close to $T^*$, there exists $\delta_t$ such that for all $\varepsilon>0$ sufficiently small
    %    $$\min\left(\inf_{t\leq s\leq T^*+\delta_t}L^{t,\varepsilon}_s,\inf_{t\leq s\leq T^*+\delta_t}\tilde L^{t,\varepsilon}_s\right)>0.$$
\end{proposition}

This result implies that functions $\Lambda_{\cdot \pm\varepsilon/\tilde  C }$ satisfy the hypotheses imposed on $F^{\pm\varepsilon}_{\cdot}$ when $a=t$ and $b<T^*\mp\varepsilon$. Indeed, the lower bound on $L^{t,\varepsilon}$ and $\tilde L^{t,\varepsilon}$ imply the properties \hyperlink{4}{(4)} and \hyperlink{5}{(5)}, while the first three properties follow immediately by definition of $\Lambda_{\cdot \pm\varepsilon}$.

The rest of this section is dedicated to the proof of Proposition \ref{blowupcor3}. We give the proof for $L^{t,\varepsilon}$ in full. The proof for $\tilde L^{t,\varepsilon}$ follows from minor modifications and will be sketched. We will first show that $L_{(t\vee s)\wedge( T^*-\varepsilon)-}^{t,\varepsilon}$ converges uniformly to a function $L^t_s$. To prove the result, it is then sufficient to lower bound the function $L^t$. We do this by showing that $L^t_s$ can be lower bounded using $L^t_{T^*}$, then showing that $L^{t}_{T^*}$ grows to infinity as $t$ increases to $T^*$. This is proven in Lemma \ref{blowupl} and in fact relies on the behaviour of the free boundary near a time of blow-up time discontinuity, rather than the blow-up being an obstacle to the analysis.

We begin by recalling a standard property of classical solutions to the supercooled Stefan problem with integrable initial data.
\begin{lemma}
\label{convu}
    For any $0<t<T^*$, any $l\in \mathbb{N}$ and $p\in \mathbb{N}\cup \{\infty\}$,
    $\tilde V(t,.)\in W^{l,p}$. 
    Furthermore, for $0<t<T^*$,
    $$\frac{\tilde V(t,x+\Lambda_{t+\varepsilon}-\Lambda_t)-\tilde V(t+\varepsilon,x)}{\varepsilon}\rightarrow -\frac{1}{2}\partial_{xx}\tilde V(t,x) \textrm{ in }L^\infty(\mathbb{R}^+)\cap L^1(\mathbb{R}^+),$$
    $$\frac{-\tilde V(t,x)+\tilde V(t-\varepsilon,x+\Lambda_{t}-\Lambda_{t-\varepsilon})}{\varepsilon}\rightarrow -\frac{1}{2}\partial_{xx}\tilde V(t,x) \textrm{ in }L^\infty(\mathbb{R^+})\cap L^1(\mathbb{R}^+).$$
\end{lemma}
This result holds on intervals away from the free boundary through standard bounds on the solutions to the heat equation. It extends up to the boundary since the Stefan problem \eqref{pde} is solved classically. 

Using this result, we first determine that $L_s^{t,\varepsilon}$ converges.
\begin{lemma}
\label{lem1}
    For $0<t<T^*$, $L_{(t\vee s)\wedge( T^*-\varepsilon)-}^{t,\varepsilon}$ converges in $\mathcal{C}([t,T^*])$ to a process $L_s^t$. For $t<s<T^*$, $L_s^t=\int_0^\infty u(s,x)\textrm{d}x$, where $u$ is the solution to the following PDE:
\begin{align}
    \partial_s u&=\frac{1}{2} \partial_{xx}u+\Lambda'_s\partial_xu,\nonumber\\
    u(s,0)&=0\label{pdeforu},\\
    u(t,x)&=-\frac{1}{2}\partial_{xx}\tilde V(t,x).\nonumber
\end{align}

The solution to this PDE is smooth on $(t,T^*)\times (0,\infty).$
$L_s^t$ may also be written as \begin{align*}L_s^t&=\Lambda'_t-\int_0^\infty \mathbb{P}\left(\inf_{l\leq s-t}(x+B_l-(\Lambda_{l+t}-\Lambda_t))\leq 0\right)\frac{-\partial_{xx}\tilde V(t,x)}{2}\textrm{d}x\\&=\frac{1}{2}\mathbb{E}\left(\partial_x\tilde V\left(t,\sup_{l\leq s-t}(B_l+\Lambda_{l+t}-\Lambda_t)\right)\right ).\end{align*}
\end{lemma}
\begin{proof}
Fix $t<T^*$. We write $\tau^{\varepsilon}_x=\inf\{l:x+B_l-\Lambda_{(l+t+\varepsilon) \wedge T^*-}+\Lambda_{t+\varepsilon}=0\}$.  
For $t\leq s\leq T^*$,
\begin{align*}\Lambda_{ (s+\varepsilon) \wedge T^*-}-\Lambda_t&=\int_0^\infty(\tilde V(t,x)-\tilde V(((s+\varepsilon)\wedge T^*)-,x))\textrm{d}x,\\&=\int_0^\infty(\tilde V(t,x)-\tilde V(t+\varepsilon,x)\mathbb{P}(\tau^\varepsilon_x>(s-t)\wedge (T^*-t-\varepsilon))\textrm{d}x.\end{align*}
We also have that $$\Gamma(\Lambda_{\cdot+\varepsilon\mathbbm{1}_{\cdot\geq t}})_{s\wedge (T^*-\varepsilon)-}-\Lambda_t=\int_0^\infty(\tilde  V(t,x)-\tilde V(t,x+\Lambda_{t+\varepsilon}-\Lambda_t)\mathbb{P}(\tau^\varepsilon_x>(s-t)\wedge (T^*-t-\varepsilon))\textrm{d}x.$$ 
Subtracting these from one another yields that 
$$L_{s\wedge (T^*-\varepsilon)-}^{t,\varepsilon}=\int_0^\infty\mathbb{P}\left(\tau_x^\varepsilon >(s-t)\wedge (T^*-t-\varepsilon) \right)u^\varepsilon(t,x)\textrm{d}x,$$ where the density $u^{\varepsilon}(t,x)$ is defined via $$u^\varepsilon(t,x):=\frac{\tilde V(t,x+\Lambda_{t+\varepsilon}-\Lambda_t)-\tilde V(t+\varepsilon,x)}{\varepsilon}.$$

To prove the lemma, we will check that $L_s^{t,\varepsilon}$ is uniformly equicontinuous, hence has a subsequential limit in $\mathcal{C}([t,T^*]).$ We then identify every subsequential limit as being equal to
\begin{align*}L_s^{t}=\int_0^\infty \mathbb{P}\left(\inf_{l\leq ( s-t )\wedge( T^*-t)}(x+B_l-\Lambda_{(l+t)-}+\Lambda_t)> 0\right) u(t,x)\textrm{d}x,\end{align*}
where $u(t,x)=-\frac{1}{2}\partial_{xx}\tilde V(t,x).$
Since $-\partial_{xx}\tilde V(t,.)$ integrates to $2\Lambda'_t$, this is identical to 
$$\Lambda'_t-\int_0^\infty \mathbb{P}\left(\inf_{l\leq s-t}(x+B_l-(\Lambda_{l+t}-\Lambda_t))\leq 0\right)\frac{-\partial_{xx}\tilde V(t,x)}{2}\textrm{d}x.$$
Once this is established, it is simple to check that this is equivalent to the other forms of $L_s^t$ stated in this lemma by noting that 
$$u(s,x)=\int_0^\infty\mathbb{P}\left(y+B_{s-t}-\Lambda_{s}+\Lambda_t\in \textrm{d}x, \inf_{l\leq s-t}(y+B_l-\Lambda_{(l+t)-}+\Lambda_t)>0\right)u(t,y)dy$$
is a weak solution to the PDE \eqref{pdeforu}. Since $\Lambda'\in \mathcal{C}^\infty([t,T^*))$ and $\tilde V(t,.)\in\mathcal{C}^\infty$, the function $u(s,x)$ defined in this manner is smooth for $s>t$ and corresponds to the unique classical solution to the PDE \eqref{pdeforu} on $(t,T^*)$.

To show uniform equicontinuity, we note that for $t\leq l\leq s< T^*-\varepsilon$,
\begin{align*}
    &\left|L_s^{t,\varepsilon}-L_{l}^{t,\varepsilon}\right|\\&\leq \int_0^\infty \mathbb{P}\left(s>\tau^\varepsilon_x>l\right) |u^\varepsilon(t,x)|\textrm{d}x,\\
    &\leq ||u^\varepsilon(t,.)||_{\infty}\int_0^\infty \mathbb{P}(s>\tau_x^\varepsilon>l)\textrm{d}x,\\
&=||u^\varepsilon(t,.)||_{\infty}\int_0^\infty\mathbb{P}\left(\sup_{r\leq s}(B_r+\Lambda_{r+\varepsilon+t}-\Lambda_{\varepsilon+t})>x>\sup_{r\leq l}(B_r+\Lambda_{r+\varepsilon+t}-\Lambda_{\varepsilon+t})\right)\textrm{d}x,\\
    &\leq ||u^\varepsilon(t,.)||_{\infty} \left(\mathbb{E}\left(\sup_{h\leq T^*}\sup_{a\leq |s-l|}|B_h-B_{h+a}|\right)+\sup_{h\leq T^*}\sup_{a<|s-l|}(\Lambda_{(h+a)\wedge T^*-}-\Lambda_h)\right).
\end{align*}
By the result of Lemma \ref{convu}, the term $||u^\varepsilon(t,.)||_{\infty}$ is uniformly bounded. The final bound depends only on $|s-l|$ and converges to zero as $|s-l|$ goes to zero, since $\Lambda_{\cdot\wedge T^*-}$ is continuous on $[0,T^*]$. We therefore conclude that $L_{(t\vee s)\wedge (T^*-\varepsilon)-}^\varepsilon$ is uniformly equicontinuous; hence we need only check that any subsequential limit has the stated form. 

For a fixed $t< s<T^*$,
$$L_s^{t,\varepsilon}=\int_0^\infty\mathbb{P}\left(\tau_x^\varepsilon >(s-t) \right)u^\varepsilon(t,x)\textrm{d}x.$$ It is clear that $\mathbb{P}\left(\tau_x^\varepsilon >(s-t) \right)$ is uniformly bounded and converges pointwise to \\$\mathbb{P}\left(\inf_{l\leq s-t}(x+B_l-(\Lambda_{l+t}-\Lambda_t))> 0\right)$. By Lemma \ref{convu}, it also holds that $u^\varepsilon(t,x)$ converges in $L^1(\mathbb{R}^+)$ to $u(t,x)=\frac{-\partial_{xx}\tilde V(t,x)}{2}$. Therefore, $L_s^{t,\varepsilon}$ converges to $$L_s^{t}=\int_0^\infty\mathbb{P}\left(\inf_{l\leq s-t}(x+B_l-\Lambda_{l+t}+\Lambda_t)> 0\right) u(t,x)\textrm{d}x.$$ 
By continuity, this result holds for all $s \in [t,T^*]$.
\end{proof}

\begin{corollary}\label{c1}
     For any $t<T^*$, $L_s^t$ is bounded uniformly in $s$.
\end{corollary}
\begin{proof}
This follows from the final formulation of $L$ in Lemma \ref{lem1} and because $\tilde V\in W^{2,1}$, by Lemma \ref{convu}.
\end{proof}

\begin{corollary}
\label{lisbounded}
    For $t<T^*$, $L_{s\wedge (T^*-\varepsilon)-}^{t,\varepsilon}$ is bounded uniformly over $s$ and $\varepsilon>0$. 
\end{corollary}
\begin{proof}
    This follows from the bound on $L_s^t$, since the convergence of $L_{s\wedge (T^*-\varepsilon)-}^{t,\varepsilon}$ is uniform on $[t,\infty)$ and since $L_s^{t,\varepsilon}=0$ for $s<t$. 
\end{proof}
\begin{lemma}\label{l3}
    For $t<s<T^*$, $L^t_s=\Lambda'_s-\int_{t}^s\partial_y\mathbb{P}\left(\sup_{h\leq s-l}\left(\frac{B_h+\Lambda_{h+l}-\Lambda_l}{\Lambda'_l}\right)\leq y\right)\Big|_{y=0}\textrm{d}\Lambda_l$.
\end{lemma}
This follows from rewriting  \begin{align*}
        L^{t,\varepsilon}_s=\frac{(\Lambda_{s+\varepsilon}-\Lambda_s)}{\varepsilon}-\frac{\left(\Gamma\left(\Lambda_{\cdot+\varepsilon \mathbbm{{1}_{\{\cdot\geq t\}}}}\right)_s-\Lambda_s\right)}{\varepsilon}
    \end{align*}
and determining the convergence of the first and second terms on the right-hand side. The proof is given in Appendix \ref{regularbeforeappen}.
%Move this to appendix
\begin{lemma}\label{l4}
 For fixed $s<T^*$, $L_s^t$ is increasing in $t$ for all $t<s$.
 \end{lemma}

 \begin{proof}
     From Lemma \ref{l3} $$L_s^t-L_s^{\tilde t}=\int_{\tilde t}^{t}\partial_y\mathbb{P}\left(\sup_{h\leq s-l}\left(\frac{B_h+\Lambda_{h+l-}-\Lambda_l}{\Lambda'_l}\right)\leq y\right)\Big|_{y=0}\textrm{d}\Lambda_l.$$
      This is clearly positive. 
 \end{proof}

 \begin{lemma}\label{l5}
     For fixed $\tilde t<t<T^*$, $L_s^t-L_s^{\tilde t}$ is decreasing in $s$.
 \end{lemma}
 \begin{proof}
    Again, by Lemma \ref{l3}, $$L_s^t-L_s^{\tilde t}=\int_{\tilde t}^{t}\partial_y\mathbb{P}\left(\sup_{h\leq s-l}\left(\frac{B_h+\Lambda_{h+l-}-\Lambda_l}{\Lambda'_l}\right)\leq y\right)\Big|_{y=0}\textrm{d}\Lambda_l.$$
 \end{proof}

 \begin{corollary}\label{c2}
For any $\tilde t<t<T^*$, $$\inf_{t\leq s<T^*}L_s^t\geq L_{T^*}^t+\inf_{t\leq s <T^*}L_s^{\tilde t}-L_{T^*}^{\tilde t}.$$
 \end{corollary}
 \begin{proof}
 By Lemma \ref{l5},
     $$\inf_{ t \leq s <T^* }L_s^t\geq \inf_{ t \leq s <T^* }(L_s^t-L_{s}^{\tilde t})+ \inf_{ t \leq s <T^* }L_s^{\tilde t}=L_{T^*}^t-L_{T^*}^{\tilde t}+\inf_{ t \leq s <T^* }L_s^{\tilde t}.$$
     The bound follows.
 \end{proof}

 We define a hitting time $\tau_x^s:=\inf\{l:x+B_l+\Lambda_{s}-\Lambda_{s-l}=0\}.$
\begin{lemma}
\label{important}
    The process $L^t$ may be rewritten as $$L_s^t=\Lambda'_s-\int_0^\infty\mathbb{E}((2(\Lambda'_{s-\tau_x^s})^2)\mathbbm{1}_{\{\tau_x^s\leq s- t\}})\textrm{d}x.$$ Therefore, for $\tilde t\leq t<s<T^*$, $$L_s^t-L_s^{\tilde t}=\int_0^\infty\mathbb{E}\left(2(\Lambda'_{s-\tau_x^s})^2\mathbbm{1}_{\{s-t<\tau_x^s\leq s-\tilde t\}}\right)\textrm{d}x.$$
\end{lemma}
  This result follows from the Feynman-Kac formula \cite[Theorem 4.2]{yongzhou}, after mollifying the PDE form of $L^t$ from Lemma \ref{lem1} so that the solution is smooth on the entire interval. The proof is given in Appendix \ref{regularbeforeappen}. 
  
  Using this result, and applying the results of \cite{Herrero1996SingularityFI}, in which the behaviour of the free boundary near a jump discontinuity is studied, we determine that $L^t_{T^*}$ grows to infinity as $t$ increases to $T^*$. 
\begin{proposition}
\label{blowupl}
    $\lim_{t\uparrow T^*}L_{T^*}^t=\infty$.
\end{proposition}
\begin{proof}
    Fix $\tilde t$. Recall from  Lemma \ref{important} that for $\tilde t\leq t<s$, 
    $$L_s^t-L_s^{\tilde t}=\int_0^\infty\mathbb{E}(2(\Lambda'_{s-\tau_x^s})^2\mathbbm{1}_{\{s-t<\tau_x^s\leq s-\tilde t\}})\textrm{d}x.$$ When sending $s\uparrow T^*$, the dominated convergence theorem can be applied since \\$\sup_{\tilde t\leq l\leq t}\Lambda'_{l}$ is bounded. We therefore obtain:
    $$L_{T^*}^t-L_{T^*}^{\tilde t}=\int_0^\infty \mathbb{E}(2(\Lambda'_{T^*-\tau_x^{T^*-}})^2\mathbbm{1}_{T^*-t\leq \tau_x^{T^*-}\leq T^*-\tilde t})\textrm{d}x,$$ where 
   $\tau_x^{T^*-}$ denotes the stopping time $\inf\{l:x+B_l+\Lambda_{T^*-}-\Lambda_{T^*-l}=0\}.$ By the monotone convergence theorem, $$\lim_{t\uparrow T^*}L_{T^*}^{t}-L_{T^*}^{\tilde t}=\int_0^\infty \mathbb{E}(2(\Lambda'_{T^*-\tau_x^{T^*-}})^2\mathbbm{1}_{\tau_x^{T^*-}\leq T^*-\tilde t})\textrm{d}x.$$ 
   We claim that this is infinite.
   
   First, from the arguments in the proof of \cite[Lemma 5.4]{munoz2026freeboundaryregularitywellposedness}, we deduce that $\Lambda'_{T^*-s}\geq \frac{1}{2}(\Lambda_{T^*-}-\Lambda_{T^*-s})^{-1}$ for all $T^*-s$ sufficiently close to $T^*$. Second, by a simple extension of \cite[Theorem 2]{Herrero1996SingularityFI}, at a time $T^*$ at which a blow-up discontinuity occurs, $$(\Lambda_{T^*-}-\Lambda_{T^*-s})= \sqrt{s\log|\log(s)|}(1+o(1)_{s\downarrow 0}).$$
   The result of \cite[Theorem 2]{Herrero1996SingularityFI} is stated for solutions to the supercooled Stefan problem on a bounded interval $[0,1]$ and with $\partial_xV(t,1)=0$. However, the analysis can be extended analogously to any compact interval $[0,K]$ and other boundary conditions at the right-hand boundary. We may take $K>\Lambda_{T^*}$ and enforce that $V(t,K)$ takes the value given by the solution to the McKean-Vlasov equation \eqref{mv}. Repeating the analysis of \cite{Herrero1996SingularityFI}, this changes the form of a function $f$ introduced in \cite[Section 3]{Herrero1996SingularityFI}, but preserves the relevant bounds on this function. Therefore, the results of \cite{Herrero1996SingularityFI} extend to the present setting. 

   For sufficiently large $\tilde t$ it is then possible to bound below $\lim_{t\uparrow T^*}L_{T^*}^{t}-L_{T^*}^{\tilde t}$ by 
   \begin{align*}
       &\frac{1}{2(T^*-\tilde t)\log|\log(T^*-\tilde t)|}\int_0^\infty \mathbb{P}({\tau_x^{T^*-}\leq T^*-\tilde t})\textrm{d}x\\&=\frac{1}{2(T^*-\tilde t)\log|\log(T^*-\tilde t)|} \mathbb{E}\left(\sup_{s\leq T^*-\tilde t}(B_s-\Lambda_{T^*-}+\Lambda_{(T^*-s)-})\right).\end{align*}
   For sufficiently large $\tilde t$, this is further bounded below by $$\frac{1}{C(T^*-\tilde t)\log|\log|T^*-\tilde t||} \mathbb{E}\left(\left(B_{T^*-\tilde t}-\sqrt{2(T^*-\tilde t)\log|\log|T^*-\tilde t||}\right)_+\right).$$ This can be exactly computed, and further bounded below using the standard asymptotic behaviour of the error function. We finally obtain the lower bound of $$\frac{1}{12\log|\log(T^*-\tilde t)||\log(T^*-\tilde t)|\sqrt{T^*-\tilde t}}.$$ This grows to infinity as $\tilde t$ increases to $T^*$. Since $\lim_{t\uparrow T^*}L_{T^*}^{t}-L_{T^*}^{\tilde t}$ is decreasing in $\tilde t$ by Lemma \ref{l4}, we deduce that $\lim_{t\uparrow T^*}L_{T^*}^{t}-L_{T^*}^{\tilde t}$ must be infinite. Since $L_{T^*}^{\tilde t}$ is bounded for fixed $\tilde t$, we obtain the result of the current proposition. 

   %When a jump does not occur, it instead holds by  \cite[Theorem 2]{Herrero1996SingularityFI} that 
   %$(\Lambda_{T^*}-\Lambda_{T^*-s})= (T^*-s)^{1/k}(1+o(1)_{T^*-s})$ for some integer $k\geq 3$. Computations bounding $L_{T^*}^t$ above may be done to determine that the difference goes to zero. repeated almost identically as to the jump case, replacing the asymptotic behaviour of $\Lambda_{T^*}-\Lambda_{T^*-s}$ and obtaining the same conclusion.
\end{proof}

\begin{corollary}
\label{blowupcor}
    $$\lim_{t\uparrow T^*}\inf_{t\leq s\leq T^*} L_s^{t}=\infty.$$
\end{corollary}

\begin{proof}
    This follows immediately from Proposition \ref{blowupl}, Corollary \ref{c2} and since $L^{\tilde t}_{s}$ is bounded, by Corollary \ref{c1}.
\end{proof}

As a corollary, we determine the result of Proposition \ref{blowupcor3} for $L^{t,\varepsilon}$.
\begin{corollary}
   For all $t<T^*$ which are sufficiently close to $T^*$, and for all $\varepsilon>0$ sufficiently small,
    $$\inf_{t\leq s<T^*-\varepsilon}L^{t,\varepsilon}_s>1.$$
\end{corollary}
\begin{proof}
    The statement follows from the uniform convergence of Lemma \ref{lem1}, combined with Corollary \ref{blowupcor}.
\end{proof}

To prove the result of Proposition \ref{blowupcor3} for $\tilde L^{t,\varepsilon}$, it is sufficient to determine that $\tilde L^{t,\varepsilon}_{(t \vee s)\wedge (T^*+\varepsilon)-}$ converges uniformly to $L_s^t$. This convergence follows through analogous arguments to Lemma \ref{lem1}. We rewrite $\tilde L_s^{t,\varepsilon}$ using an integral against $-\tilde V(t,x-\Lambda_t+\Lambda_{t-\varepsilon})+\tilde V(t-\varepsilon,x)$ in the same manner as $L_s^{t,\varepsilon}$ was rewritten using an integral against $\tilde V(t,x+\Lambda_{t+\varepsilon}-\Lambda_{t})-\tilde V(t+\varepsilon,x)$. An additional term, which can be bounded by $\frac{1}{\varepsilon}\int_0^{\Lambda_{t+\varepsilon}-\Lambda_t}\tilde V(t-\varepsilon,x)\textrm{d}x$ appears when doing this rewriting. This converges to zero as $\varepsilon\rightarrow 0$, so has no effect on the limit. By Lemma \ref{convu}, $\frac{-\tilde V(t,x)+\tilde V(t-\varepsilon,x+\Lambda_t-\Lambda_{t-\varepsilon})}{\varepsilon}$ also converges uniformly to $-\frac{1}{2}\partial_{xx}\tilde V(t,x)$. Repeating the arguments of Lemma \ref{lem1}, we may establish that $\tilde L^{t,\varepsilon}_{(t \vee s)\wedge (T^*+\varepsilon)-}$ converges uniformly to $L^t_s$. 
 
\begin{corollary}
    For all $t<T^*$ sufficiently close to $T^*$, and for all $\varepsilon>0$ sufficiently small,
    $$\inf_{t\leq s< T^*+\varepsilon}\tilde L^{t,\varepsilon}_s>1.$$
\end{corollary}
\begin{proof}
    This follows by uniform convergence of $\tilde L^{t,\varepsilon}_{(t \vee s)\wedge (T^*+\varepsilon)-}$ to $L_s^{t}$ combined with the result of Corollary \ref{blowupcor}.
\end{proof}

%Probably don't need this but can keep
%\begin{remark}
%    When a blow-up occurs but $\Lambda$ remains continuous the above analysis may be repeated. However no lower bound on $L$ will occur. In this case, the results of \cite[Theorem 2]{Herrero1996SingularityFI} determine that $\Lambda_{T^*-}-\Lambda_{T^*-s}$ is of order $O(s^{1/k})$ for some integer $k\geq 3$. This is much larger than $s^{1/2}$, hence the free boundary moves much faster than a Brownian motion. The workings of Proposition \ref{blowupl} then only obtain that $\lim_{\tilde t\uparrow T^*}\lim_{t\uparrow T^*}(L_{T^*}^t-L_{T^*}^{\tilde t})\geq0.$ Due to the representation of $L_{T^*}^t$ as \\$\frac{1}{2}\mathbb{E}(\partial_xV(t,\sup_{s\leq T^*-t}(B_s+\Lambda_{s+t}-\Lambda_t)))$, since the movement of the free boundary dominates that of the Brownian motion and since a $\tilde V(T^*,x)\approx 1-Cx^{k-2}$ for small $x$ by \cite[Theorem 1]{Herrero1996SingularityFI}, we expect that $\lim_{t\uparrow T^*}L_{T^*}^t=0$, so that $L^t_{T^*}$ is actually negative for $t<T^*$. 
%\end{remark}

\subsection{Extension across a jump}

The conclusion of Proposition \ref{blowupcor3} implies that the functions $\Lambda_{\cdot\pm\varepsilon\mathbbm{1}_{\{.\geq t\}}}$ satisfy the hypotheses required by $F^{\pm\varepsilon}$ for $a=t$ and $b<T^*\mp\varepsilon$. By introducing a stronger condition on the behaviour of the solution density at the time $T^*$, we will extend the bounds given in Section \ref{regularbeforesub} over the jump discontinuity. Functions $F^{-\varepsilon}$ may be constructed with $b=T^*+\varepsilon$.

\begin{figure}[ht]
%\centering
\includegraphics[width=1\textwidth,height=8cm]{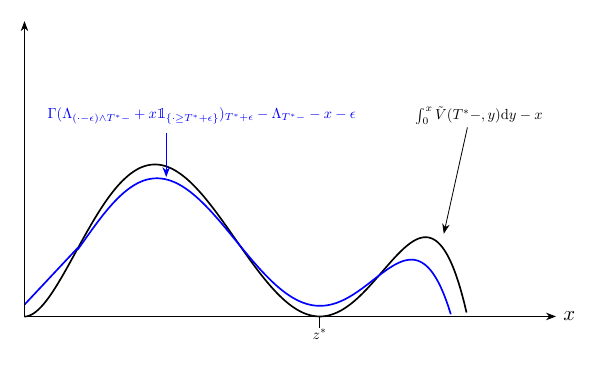}
\includegraphics[width=1\textwidth]{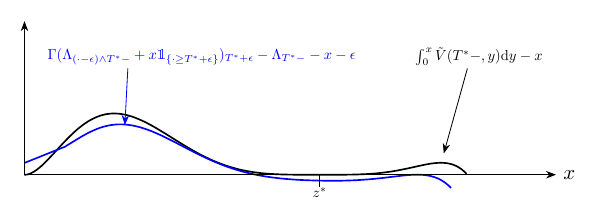}
\caption{ The behaviour of the $\Gamma$ operator when applied to the function $\Lambda_{(\cdot-\varepsilon)\wedge T^*-}+x\mathbbm{1}_{\{\cdot\geq T^*+\varepsilon\}}$. The value $z^*$ is strictly less than $\Delta \Lambda_{T^*}$, and is such that $\int_0^{z^*}\tilde V(T^*-,y)\textrm{d}y=z^*$. In the first figure, since $\partial_x\tilde V(T^*-,z^*)>0$, additional mass is absorbed so that a lower bound may be determined along the entire jump. In the second figure we instead have $\partial_x\tilde V(T^*,z^*)=0$. The additional mass which is absorbed due to the further evolution in time via the heat equation is not enough for our techniques to continue a lower bound past $z^*$.
}
\label{fig2}
\end{figure}

To strengthen the bound given in Proposition \ref{blowupcor3}, we use the following condition on $\tilde V(T^*-,.)$:
\begin{itemize}
    \item[\hypertarget {B2}{(B2)}] For every $0<y<\Delta \Lambda_{T^*}$ such that $\int_0^y\tilde V(T^*-,x)\textrm{d}x=y$, $\partial_x\tilde V(T^*-,y)>0.$
\end{itemize}
This condition is used to ensure that $\Gamma\left(\Lambda_{(\cdot -\varepsilon\mathbbm{1}_{\{\cdot \geq t\}})-}+x\mathbbm{1}_{\{\cdot \geq T^*+\varepsilon\}}\right)_{T^*+\varepsilon}-(x-\Lambda_{T^*-})$ remains bounded below by $\varepsilon$ for $x\lesssim \Delta \Lambda_{T^*}$. This condition is motivated by the following heuristic argument. First, consider a fixed $\varepsilon>0$ and let $t$ increase to $T^*$. Since the system evolves forward in time by the heat equation, 
\begin{align*}&\Gamma\left(\Lambda_{(\cdot -\varepsilon\mathbbm{1}_{\{\cdot \geq T^*\}})-}+x\mathbbm{1}_{\{\cdot \geq T^*+\varepsilon\}}\right)_{T^*+\varepsilon}-(x-\Lambda_{T^*-})\\ &\qquad \approx \left(\int_0^{x}\tilde V(T^*-,y)\textrm{d}y-x\right)+\frac{\varepsilon}{2}\partial_x\tilde V(T^*,x),
\end{align*}
for any $x>0$. 
The condition \hyperlink{B2}{(B2)} therefore ensures that there is a positive constant $\tilde C$ such that this approximation is bounded below by $\tilde C\varepsilon$ for $x\lesssim \Delta \Lambda_{T^*}$. Taking $t$ sufficiently close to $T^*$ and reducing the value of the constant $\tilde C$, we expect this lower bound to be preserved across the entire interval. This is illustrated in Figure \ref{fig2}.

We define a process $\zeta^{t,\varepsilon}$ via \begin{align*}\zeta_{s}^{t,\varepsilon}&:=\tilde L_s^{t,\varepsilon}\mathbbm{1}_{\{s<T^*+\varepsilon\}}\\
&\qquad +\frac{\Gamma(\Lambda_{(\cdot-\varepsilon\mathbbm{1}_{\{\cdot\geq t\}})\wedge T^*-}+(s-T^*-\varepsilon)\mathbbm{1}_{\{\cdot\geq T^*+\varepsilon\}})_{T^*+\varepsilon}-\Lambda_{T^*-}}{\varepsilon}\mathbbm{1}_{\{s\geq T^*+\varepsilon\}}\\
&\qquad -\frac{1}{\varepsilon}({s-T^*-\varepsilon}) \mathbbm{1}_{\{s\geq T^*+\varepsilon\}}.\end{align*}

For some $c_{T^*}$, we define a function $I:[0,c_{T^*})\rightarrow \mathbb{R}^+$ which specifies the set of times over which we can control $\zeta_s^{t,\varepsilon}$:
 $$I(z):=\inf\left\{y:\int_{\Delta \Lambda_{T^*}-y}^{\Delta \Lambda_{T^*}} (1-\tilde V(T^*-,x))\textrm{d}x\geq  z\right\}.$$
 The value of $c_{T^*}$ is then the largest value for which this inverse exists on the interval. 
The definition of the process $\zeta^{t,\varepsilon}$ is such that if $\zeta^{t,\varepsilon}$ is lower bounded by $\varepsilon$ up to the time $T^*-t+\Delta \Lambda_{T^*}-I(K\varepsilon)$, then $\Gamma\left(\Lambda_{(\cdot -\varepsilon\mathbbm{1}_{\{\cdot \geq t\}})-}+x\mathbbm{1}_{\{\cdot \geq T^*+\varepsilon\}}\right)_{T^*+\varepsilon}-(x-\Lambda_{T^*-})$ is lower bounded by $\varepsilon$ for $x\leq \Delta \Lambda_{T^*}-I(K\varepsilon)$. We will show that the lower bound on $\zeta^{t,\varepsilon}$ holds.
\begin{proposition}
\label{lowerprop}
    Suppose that conditions \hyperlink{B1}{(B1)} and \hyperlink{B2}{(B2)} hold. Then, for all $t<T^*$ sufficiently close to $T^*$, there exist positive constants $\tilde C_t$ and $\tilde K_t$ such that for all sufficiently small $\varepsilon>0$,
    $$\inf_{t\leq s\leq T^*+\varepsilon+\Delta \Lambda_{T^*}-I(\tilde K_t\varepsilon)}\zeta_s^{t,\varepsilon}\geq  \tilde C_t,$$
    and for $x\leq \varepsilon^{-1/2}$, 
    $$\zeta_{T^*+\varepsilon+\Delta \Lambda_{T^*}-I(x\varepsilon)}^{t,\varepsilon}\geq  (x-\tilde K_t).$$
\end{proposition}
\begin{proof}
    In order to prove the result, we analyse a process $\bar \zeta_s^{t,\varepsilon}$ defined via
 \begin{align*}\bar \zeta_{s}^{t,\varepsilon}&:=\tilde L_s^{t,\varepsilon}\mathbbm{1}_{\{s<T^*+\varepsilon\}}\\
&\qquad +\frac{\Gamma(\Lambda_{(\cdot-\varepsilon\mathbbm{1}_{\{\cdot\geq t\}})\wedge T^*-}+(s-T^*-\varepsilon)\mathbbm{1}_{\{\cdot\geq T^*+\varepsilon\}})_{T^*+\varepsilon}-\Lambda_{T^*-}}{\varepsilon}\mathbbm{1}_{\{s\geq T^*+\varepsilon\}}\\
&\qquad -\frac{1}{\varepsilon}\int_0^{s-T^*-\varepsilon}\tilde V(T^*-,x)\textrm{d}x \mathbbm{1}_{\{s\geq T^*+\varepsilon\}}.\end{align*}

Unlike $\zeta^{t, \varepsilon}$, which grows to infinity as $\varepsilon\downarrow 0$ at any time $s$ such that $\int_0^{s-T^*}\tilde V(T^*-,x)\textrm{d}x-(s-T^*)>0$, the process $\bar \zeta^{t,\varepsilon}$ possesses a uniform limit as $\varepsilon\downarrow 0$. Furthermore, $\bar \zeta_s^{t,\varepsilon}$ remains identical to $\tilde L_s^{t,\varepsilon}$ up to time $T^*+\varepsilon$. Analogously to the proof of Lemma \ref{lem1}, we define \begin{align*}\tau^\varepsilon_x&:=\inf\{ l:x+(B_{l\wedge (T^*+\epsilon-t)}-\Lambda_{(t+l-\varepsilon)\wedge T^*-}+\Lambda_{t-\varepsilon})=0\},\\
\tilde \tau^\varepsilon_x&:=\inf\{l\geq T^*+\varepsilon-t:x+B_{T^*-t+\varepsilon}-\Lambda_{T^*-}+\Lambda_{t-\varepsilon}-(l-T^*-\varepsilon)=0\},\end{align*}
and rewrite
$$\bar \zeta_s^{t,\varepsilon}=\int_0^\infty \mathbb{P}\left(\tau^\varepsilon_x \wedge \tilde \tau_x^\varepsilon>(s-t+\varepsilon)\right)\tilde u^\varepsilon(t,x)\textrm{d}x+C^\varepsilon(t,s),$$
where $\tilde u^\varepsilon$ is defined via
$$\tilde u^\varepsilon(t,x):=\frac{\tilde V(t-\varepsilon,x+\Lambda_{t}-\Lambda_{t-\varepsilon})-\tilde V(t,x)}{\varepsilon},$$
and $|C^\varepsilon(t,s)|\leq \int_0^{\Lambda_t-\Lambda_{t-\varepsilon}}\tilde V(t-\varepsilon,x)\textrm{d}x$, which converges to zero as $\varepsilon\downarrow 0$. 

Through analogous computations to those within the proof of Lemma \ref{lem1}, for any $0<t\leq K$, $(\bar \zeta_s^{t,\varepsilon})_{s\in [t,K]}$ converges uniformly to a continuous process
\begin{align*}
    \bar \zeta_s^t=&L_s^t\mathbbm{1}_{\{s\leq T^*\}}\\
    &+\mathbbm{1}_{\{s>T^*\}}\times \\&\int_0^\infty \mathbb{P}\left(x+\inf_{l<T^*-t}(B_l-\Lambda_{l+s}+\Lambda_{l})>0,x+B_{T^*-t}-\Lambda_{T^*-}+\Lambda_t\geq (s-T^*)\right)\\
    &\hspace{10cm}\times \frac{-\partial_{xx}\tilde V(t,x)}{2}\textrm{d}x.
\end{align*}
The additional event $x+B_{T^*-t}-\Lambda_{T^*-}+\Lambda_t\geq (s-T^*)$ appears in the probability since we must consider particles which are not killed by the time $T^*$, as in Lemma \ref{lem1}, and which are also not killed by an increase in the boundary height by $s-T^*$ at the time $T^*$.

We claim that for $s>T^*$, \begin{align}\liminf_{t\uparrow T^*}\bar \zeta_s^t\geq \frac{1}{2}\partial_x\tilde V(T^*-,s-T^*).\label{lowerbound}\end{align} This follows by rewriting $\bar \zeta_s^t$ as 
$$\bar \zeta_{s}^t=\frac{1}{2}\mathbb{E}\left(\partial_x\tilde V\left(t,\sup_{l< T^*-t}(B_l+\Lambda_{l+t}-\Lambda_t)\vee (s-T^*+B_{T^*-t}+\Lambda_{T^*-}-\Lambda_{t})\right)\right),$$
in the same manner as $L_s^t$ was rewritten in Lemma \ref{lem1}. By \cite[Lemma 2.7]{munoz2026freeboundaryregularitywellposedness}, $\partial_x V$ is bounded uniformly below on $[T^*/2,\infty)\times [0,\Lambda_{T^*+1}+1]$. As a consequence of \cite[Theorem 1.6]{munoz2026freeboundaryregularitywellposedness}, $V$ solves the heat equation away from the boundary. Since $V$ is also integrable, standard interior estimates for solutions to the heat equation establish that $\partial_xV$ can also be uniformly bounded below on $[T^*/2,\infty)\times [\Lambda_{T^*+1}+1,\infty)$ (see \cite[Theorem 9]{evanspde}). The bound $\liminf_{t\uparrow T^*}\bar \zeta_s^t\geq \frac{1}{2}\partial_x\tilde V(T^*-,s-T^*)$ then follows by Fatou's lemma.

%By \cite[Theorem 1.6]{munoz2026freeboundaryregularitywellposedness}, $\partial_xV$ solves the heat equation away from the boundary and by \cite[Lemma 2.7]{munoz2026freeboundaryregularitywellposedness} is bounded uniformly below. The lower bound follows by Fatou's lemma.
% Further, for $s-T^*>0$, as $t$ goes to zero $(s-T^*+B_{T^*-t}+\Lambda_{T^*-}-\Lambda_{t})$ is much larger than both $\sup_{l< T^*-t}(B_l+\Lambda_{l+t}-\Lambda_t)$ and $\Lambda_{T^*-},$ with very high probability. 

We define a set $A$ via
$$A:=\left\{s\in (T^*,\Delta \Lambda_{T^*}+T^*)\,:\,\int_0^{s-T^*}\tilde V(T^*-,x)\textrm{d}x=(s-T^*)\right\}.$$
By the assumption \hyperlink{B2}{(B2)}, for any $s\in A$,  $\partial_x\tilde V(T^*-,s-T^*)>0$. Hence, by the bound \eqref{lowerbound}, $\bar \zeta_s^t$ is strictly positive for all sufficiently large $t$. By the interior analyticity of $\tilde V$ stated in \cite[Proposition 3.2]{5}, and since $\tilde V(T^*-,x)>1$ for $x$ near zero, by \cite[Theorem 1]{Herrero1996SingularityFI}, the set $A$ is finite. Hence, for all sufficiently large $t$, the minimum of $\bar \zeta_s^t$ over all $s\in A$ is strictly positive. Furthermore, by Corollary \ref{blowupcor}, $t$ can also be chosen sufficiently large so that $\inf_{t\leq s\leq T^*}L_{s}^t\geq 1$. Since $\bar \zeta_s^t$ is continuous in $s$, for any $t$, there exists $\delta_t>0$ such that $\inf_{\{s\geq t\,:\,d(s,A\cup \{T^*\})<\delta_t\}\cup \{t\leq s\leq T^*\}}\bar \zeta_s^t>0$.

To extend the bound to $s\in (T^*,\Delta \Lambda_{T^*}+T^*) \cap A^c $, we first note that for any $h>0$, any fixed $t$, and for the corresponding $\delta_t>0$, $\int_0^{s-T^*}\tilde V(T^*-,x)\textrm{d}x-(s-T^*)$ can be uniformly bounded below for all $s\leq T^*+\Delta \Lambda_{T^*}-h$ which satisfies $d(s,A\cup\{T^*\})\geq \delta_t$. This holds since \\$\int_0^{s-T^*}\tilde V(T^*-,x)\textrm{d}x-(s-T^*)$ is continuous and is positive away from the set \\$A\cup\{T^*,T^*+\Delta \Lambda_{T^*}\}$.

By definition, \begin{align*}\varepsilon \zeta_s^{t,\varepsilon}&=\varepsilon \bar \zeta_s^{t,\varepsilon}+\left(\int_0^{s-T^*-\varepsilon}\tilde V(T^*-,x)\textrm{d}x-(s-T^*-\varepsilon)\right)\mathbbm{1}_{\{s\geq T^*+\varepsilon\}}.\end{align*} The additional term added to $\bar \zeta_s^{t,\varepsilon}$ is non-negative up to time $T^*+\varepsilon+\Delta \Lambda_{T^*}$ due to the physical jump condition. By the uniform convergence of $\bar \zeta_s^{t,\varepsilon}$ to $\bar \zeta_s^t$, and by the lower bound on $\bar \zeta_s^t$ given in the preceding paragraphs, we have therefore established that for any fixed $h>0$ and all $t<T^*$ sufficiently close to $T^*$, and for all sufficiently small $\varepsilon>0$, $\zeta_s^{t,\varepsilon}$ is bounded below by a constant $\tilde C_{t,h}$ for $s\in [t,T^*+\varepsilon+\Delta\Lambda_{T^*}-h]$. The constant $\tilde C_{t,h}$ is positive and depends only on $h>0$ and $t$. 

We need to extend this lower bound past time $T^*+\Delta \Lambda_{T^*}-h$ for a fixed $h>0$, so that the value of $h$ instead depends upon $\varepsilon$. By the physical jump condition, there exists $\gamma>0$ such that $\tilde V(T^*-,\Delta \Lambda_t-x)<1$ for all $0<x\leq \gamma$ and
such that $\int_0^y\tilde V(T^*-,x)\textrm{d}x-y>0$ for all $\Delta \Lambda_{T^*}>y\geq \Delta \Lambda_{T^*}-\gamma$. From the arguments of the preceding paragraph, we can then fix $t<T^*$ sufficiently large and find $\tilde C_{t,\gamma}$ so that $\varepsilon \zeta_s^{t,\varepsilon}\geq \tilde C_{t,\gamma}\varepsilon>0$ up to the time $T^*+\Delta \Lambda_{T^*}-\gamma+\varepsilon$. We set $\tilde C_t=\tilde C_{t,\gamma}$ for this choice of $\gamma$.

For the value of $t$ previously fixed, $\bar \zeta_s^{t}$ is uniformly bounded below. This holds since $\tilde V(t,.)$ is in $ W^{2,1}$ by Lemma \ref{convu}. Therefore, for all sufficiently small $\varepsilon>0$, we bound $\bar \zeta_s^{t,\varepsilon}\geq - K_t$ where $K_t$ is a constant independent of $\varepsilon$. Taking $s\geq T^*+\Delta \Lambda_{T^*}-\gamma+\varepsilon$, 
\begin{align}\varepsilon\zeta_s^{t,\varepsilon}\geq -K_t\varepsilon +\left(\int_0^{s-T^*-\varepsilon}\tilde V(T^*-,x)\textrm{d}x-(s-T^*-\varepsilon)\right).\label{refer}\end{align}

Since $\int_0^{\Delta \Lambda_{T^*}}\tilde V(T^*-,x)\textrm{d}x-\Delta\Lambda_{T^*}=0$, and by the definition of the function $I$, the right-hand side of \eqref{refer} is exactly equal to \begin{align*}&-K_t\varepsilon-\int^{\Delta \Lambda_{T^*}}_{s-T^*-\varepsilon}\tilde V(T^*-,x)\textrm{d}x+(\Delta \Lambda_{T^*}-s+T^*+\varepsilon)\\&\qquad\qquad=-K_t\varepsilon+I^{-1}(\Delta\Lambda_{T^*}+T^*+\varepsilon-s).\end{align*}
 This is greater than $\tilde C_t\varepsilon$ until $s-T^*-\varepsilon-\Delta \Lambda_{T^*}=-I((\tilde C_t+K_t)\varepsilon).$ Furthermore, since $I(\varepsilon^{1/2})\leq \gamma$ for all sufficiently small $\varepsilon$, the bound in \eqref{refer} also implies that
$$\varepsilon\zeta_{T^*+\varepsilon+\Delta \Lambda_{T^*}-I(x\varepsilon)}^{t,\varepsilon}\geq x\varepsilon-K_t\varepsilon \textrm{ for all }x\leq \varepsilon^{-1/2}.$$
\end{proof}

\section{Comparison functions and global stability}
\label{newsection}
The goal of this section is to construct the sets of functions which satisfy the properties \hyperlink{1}{(1)}-\hyperlink{5}{(5)} in order to prove Theorem \ref{maintheorem}. The main result of this section is the following proposition.
\begin{proposition}\label{propprop2}
    Suppose that the conditions of Theorem \ref{maintheorem} hold. 
    Then, for all $T\geq 0$, there exist sets of c\'adl\'ag functions $(F^{\varepsilon})_{\varepsilon>0}$ and $(F^{-\varepsilon})_{\varepsilon>0}$ which satisfy the conditions \hyperlink{1}{(1)}-\hyperlink{5}{(5)} for $a=0$ and $b=T$.
\end{proposition}

\subsection{Construction across a single jump discontinuity}
\label{newsectionnew}
We begin by combining the results of Sections \ref{regularafter} and \ref{regularbefore} in order to construct functions which satisfy the conditions \hyperlink{1}{(1)}-\hyperlink{5}{(5)} when a single jump discontinuity occurs. We introduce a further condition on the solution density under which stronger estimates than $L^1$ bounds may be established.
\begin{itemize}
\item[\hypertarget{B3}{(B3)}] At the jump time $T^*$, $V(T^*,\Lambda_{T^*})<1.$
\end{itemize}

We begin with the construction of a lower comparison function. 
\begin{proposition}
\label{remup}
    Suppose that conditions \hyperlink{B1}{(B1)} and \hyperlink{B2}{(B2)} both hold. Then, there exist constants $S$ and $\bar S$ with $S<T^*<\bar S$ and a set of c\'adl\'ag functions $(F^{-\varepsilon})_{\varepsilon>0}$ which satisfy the hypotheses \hyperlink{1}{(1)},\hyperlink{2}{(2)}, \hyperlink{3}{(3)} and \hyperlink{5}{(5)} on $(F^{-\varepsilon})_{\varepsilon>0}$ for $a=S$ and $b=\bar S$. These functions are such that $F^{\pm\epsilon}_s=\Lambda_s$ for all $s<S$. If the condition \hyperlink{B3}{(B3)} also holds, then there further exists $\tilde C>0$ such that $F^{-\varepsilon}_s\geq \Lambda_{s-\tilde C\varepsilon}-\tilde C\varepsilon$ for all $s\leq \bar S$ and all $\varepsilon>0$.
\end{proposition}
%Change layout of this prop
The conditions \hyperlink{B1}{(B1)} and \hyperlink{B2}{(B2)} are used in the proof to apply the results of Section \ref{regularbefore}. No additional conditions are needed to apply the results of Section \ref{regularafter} since the conditions in that section were chosen to correspond to post-blow-up data.
\begin{proof} 
    We set $\alpha=1$ to reduce notation. The proof for arbitrary $\alpha>0$ follows from identical arguments. We fix $\delta>0$. We construct functions with suitable properties using a parameter $\gamma$ rather than the parameter $\varepsilon$. This is done to avoid confusion with the use of the $\varepsilon$ parameter in Section \ref{regularafter}.
\bigskip\\
\underline{Step 1:} Construction up to the time of blow-up.
\bigskip\\
    For an arbitrary $0<t<T^*$ and $\gamma>0$, we define a function $f^{\gamma,t}$ by $f_s^{\gamma,t}=\Lambda_s$ on $[0,t)$ and $f_{s}^{\gamma,t}=\Lambda_{s-\gamma}$ for $s\geq t$. By the first part of Proposition \ref{lowerprop}, we can choose $\hat t<T^*$ and constants $\tilde K,$ $\tilde C$ such that \begin{align}\inf_{\hat t\leq s\leq T^*+\gamma+\Delta \Lambda_{T^*}-I(\tilde K\gamma)}\zeta_s^{\hat t,\gamma}>\tilde C,\label{eqtnbd22}\end{align} for all sufficiently small $\gamma>0$. By the second part of Proposition \ref{lowerprop}, 
    \begin{align}\label{equationbd}\zeta_{T^*+\gamma+\Delta \Lambda_{T^*}-I(\tilde K\gamma+\gamma x)}^{\hat t,\gamma}\geq x,\end{align} for all $x\leq \gamma^{1/2}$ and sufficiently small $\gamma>0$.

    We set $S=\hat t$ and define a function $\tilde f_s^\gamma$ on $[0,T^*+\tilde C^{-1}\gamma]$ via $\tilde f^\gamma_s=f^{\tilde C^{-1}\gamma,\hat t}_s$ on $[0,T^*+\tilde C^{-1}\gamma)$ and $\tilde f^\gamma_{T^*+\tilde C^{-1}\gamma}=\Lambda_{T^*}-I(\gamma \tilde C^{-1}( z+\tilde K))$. The value of $z>0$ will be chosen later. By the definition of $\zeta^{\hat t,\gamma}$, and by the lower bounds \eqref{equationbd} and \eqref{eqtnbd22}, $\tilde f^\gamma$ satisfies:
\begin{align}
&\Gamma(\tilde f^\gamma)_s\geq \tilde f^\gamma_s+\gamma, \quad \forall S\leq s\leq T^*+\tilde C^{-1}\gamma,\label{otherlowerbd}\\
    &\Gamma(\tilde f^\gamma_{\cdot\wedge (T^*+\tilde C^{-1}\gamma)-}+x\mathbbm{1}_{\{\cdot\geq T^*+\tilde C^{-1}\gamma\}})_{T^*+\tilde C^{-1}\gamma}\geq  x+\gamma+\tilde f^\gamma_{T^*+\tilde C^{-1}\gamma-}\,\,, \quad \forall x\leq \Delta \tilde f^\gamma_{T^*+\tilde C^{-1}\gamma}.\nonumber
\end{align}
The functions $\tilde f^\gamma$ therefore satisfy the desired properties up to the time $T^*+\tilde C^{-1}\gamma$.\bigskip\\
\underline{Step 2:} Construction past the blow-up time.\bigskip\\

To extend $\tilde f^\gamma$ past the time $T^*+\tilde C^{-1}\gamma$, we derive a lower bound for a sub-probability density $H$ which is defined via
    \begin{align*}
        &H(t,x)\textrm{d}x:=\mathbb{P}\left(X_0+B_{t}\in \textrm{d}x,\inf_{s\leq t}(X_0+B_s-\tilde f_{s\wedge (T^*+\tilde C^{-1}\gamma)-}^\gamma)>0\right).
    \end{align*}
    The density $H$ has the following property: for any c\'adl\'ag function $y$ with $y_0\leq 0$,
    \begin{align}
        &\Gamma\left(\tilde f^\gamma_{\cdot\wedge (T^*+\tilde C^{-1}\gamma)}+y_{(\cdot-T^*-\tilde C^{-1}\gamma)_+}\right)_{s+T^*+\tilde C^{-1}\gamma}-\Gamma(\tilde f^\gamma)_{T^*+\tilde C^{-1}\gamma}\label{extrabit}\\
        &\qquad =\int_0^\infty \mathbb{P}\left(\inf_{l\leq s}(x+B_l-y_l)\leq 0\right)H\left(T^*+\tilde C^{-1}\gamma,x+\tilde f_{T^*+\tilde C^{-1}\gamma}^\gamma\right)\textrm{d}x.\nonumber
    \end{align}

    We claim that there exists a function $n(x)\in L^1(\mathbb{R}^+)\cap L^\infty(\mathbb{R}^+)$ such that for all sufficiently small $\gamma>0$ and all $x\geq \Lambda_{T^*}-\Delta \Lambda_{T^*}/2$,
    \begin{align}
        H(T^*+\tilde C^{-1}\gamma,x)\geq V(T^*-,x)-n(x-\Delta \Lambda_{T^*}/2+\Lambda_{T^*})\gamma. \label{lowerbdeqeq}
    \end{align}

    Since $\tilde f^\gamma_t\leq \Lambda_{t\wedge T^*-}$ up to the time $T^*+\tilde C^{-1}\gamma$, $H(T^*-,x)\geq V(T^*-,x)$. We can thus lower bound $H(T^*+\tilde C^{-1}\gamma,x)$ by the value of $\tilde H(T^*+\tilde C^{-1}\gamma,x)$, where $\tilde H$ is the solution to 
    \begin{align*}
        \tilde H(T^*,x)&=V(T^*-,x),\\
        \partial_s\tilde H(s,x)&=\frac{1}{2}\partial_{xx}\tilde H(s,x), \quad x>\Lambda_{T^*-},\\
        \tilde H(s,\Lambda_{T^*-})&=0.
    \end{align*}
        
    By \cite[Theorem 1.6]{munoz2026freeboundaryregularitywellposedness}, $V((t \wedge T^*)-,x)\in \mathcal{C}^\infty(\{(t,x):t\leq T^*,x\geq \Lambda_{T^*}-3\Delta \Lambda_{T^*}/4\})$ is a classical solution to the heat equation on $[0,T^*]\times [\Lambda_{T^*}-2\Delta \Lambda_{T^*}/3]$. Thus, by standard interior estimates for the heat equation, e.g. \cite[Theorem 9]{evanspde}, the derivatives of $V(T^*-,.)$ on $[\Lambda_{T^*}-2\Delta \Lambda_{T^*}/3,\infty)$ can be bounded. Since $\Lambda_{T^*}-\Delta \Lambda_{T^*}/2$ is bounded away from $(\Lambda_{T^*}-2\Delta \Lambda_{T^*}/3 )\vee \Lambda_{T^*-}$, and since the density evolves via the heat equation with killing at $\Lambda_{T^*-}$, the existence of a function $n$ which satisfies the lower bound given in \eqref{lowerbdeqeq} is standard.

    Combining the bound in \eqref{lowerbdeqeq} with that in \eqref{extrabit}, we determine that there exists a constant $\hat C>0$ such that for all $\gamma$ sufficiently small,
      \begin{align}
        &\Gamma\left(\tilde f^\gamma_{\cdot\wedge (T^*+\tilde C^{-1}\gamma)}+y_{(\cdot-T^*-\tilde C^{-1}\gamma)_+}\right)_{s+T^*+\tilde C^{-1}\gamma}-\Gamma(\tilde f^\gamma)_{T^*+\tilde C^{-1}\gamma}\label{extrabit2}\\
        &\qquad \geq \int_0^\infty \mathbb{P}\left(\inf_{l\leq s}(x+B_l-y_l)\leq 0\right)V\left(T^*-,x+\tilde f^\gamma_{T^*+\tilde C^{-1}\gamma}\right) \textrm{d}x-\hat C\gamma.\nonumber
    \end{align}
We set $z$ in the definition of $\tilde f_{T^*+\tilde C^{-1}\gamma}^\gamma$ to be equal to $\tilde C (\hat C+1)$. By \eqref{equationbd} and the definitions of $\zeta$ and $\tilde f^\gamma$, for this choice of $z$,
    $$\Gamma(\tilde f^\gamma)_{T^*+\tilde C^{-1}\gamma}\geq \tilde f^\gamma_{T^*+\tilde C^{-1}\gamma}+\gamma+\hat C\gamma.$$   Furthermore, we take $y_t^\gamma$ to be the solution to the McKean-Vlasov equation \eqref{mv} with initial data \\$g^\gamma(x)=V\left(T^*-,x+\tilde f^\gamma_{T^*+\tilde C^{-1}\gamma}\right)\mathbbm{1}_{\{x\geq 0\}}$. From \eqref{extrabit2}, and from the lower bound on $\Gamma(\tilde f^\gamma)_{T^*+\tilde C^{-1}\gamma}$, we compute that for $s>0$, 
     \begin{align}
        \Gamma\left(\tilde f^\gamma_{\cdot\wedge (T^*+\tilde C^{-1}\gamma)}+y^\gamma_{(\cdot-T^*-\tilde C^{-1}\gamma)_+}\right)_{s+T^*+\tilde C^{-1}\gamma}&\geq \Gamma(\tilde f^\gamma)_{T^*+\tilde C^{-1}\gamma}
       +y^\gamma_{s}-\hat C\gamma\label{lowerboundonGammaoff^},\\
       &\geq \tilde f^\gamma_{T^*+\tilde C^{-1}\gamma}+y_s^\gamma+\gamma.\nonumber
    \end{align}
 This implies that the function $\tilde f^\gamma_{s\wedge (T^*+\tilde C^{-1}\gamma)}+y^\gamma_{(s-T^*-\tilde C^{-1}\gamma)_+}$ is a good candidate for $F^{-\gamma}_s$. We investigate this further by studying $y_t^\gamma$. 

We study the solution to the McKean-Vlasov equation \eqref{mv} with initial density $g^\gamma$, when this data is perturbed. In a similar manner to Section \ref{regularafter}, we denote the solution to the McKean-Vlasov equation \eqref{mv} with initial data $g^{\gamma}(x\pm\varepsilon)\mathbbm{1}_{\{x\geq \mp \varepsilon\}}$ by $\Lambda^{\pm\varepsilon,\gamma}$. Since the value of the function $I$ describes the mass deficit at the position $x$, for all sufficiently small $\gamma>0$, \begin{align}
   \Lambda^{\gamma\tilde C^{-1}\tilde K+\gamma+\hat C\gamma ,\gamma}_s=\Lambda_{s+T^*}-\Lambda_{T^*}+I(\tilde K\gamma \tilde C^{-1}+\gamma+\hat C \gamma)-\gamma(\tilde C^{-1}\tilde K+1+\hat C).\label{defnofF}\end{align} To bound $\Lambda_{s}-\tilde f^\gamma_{s \wedge (T^*+\tilde C^{-1}\gamma)}-y^\gamma_{(s-T^*-\tilde C^{-1}\gamma)_+}$, it is therefore sufficient to bound $\Lambda^{\varepsilon,\gamma}_s-y^\gamma_s$.
    
    By the physical jump condition, and since $V(T^*-,x+\tilde f^\gamma_{T^*+\tilde C^{-1}\gamma})\in C^\infty(\mathbb{R}^+)$, we can find $x^*>0$ such that, \begin{align}V\left(T^*-,x+\tilde f^\gamma_{T^*+\tilde C^{-1}\gamma}\right)\leq 1, \textrm{ }\forall  x\in[0,x^*],\label{necessarybound}\end{align} uniformly over all sufficiently small $\gamma>0$.
    As noted in Remark \ref{remarkonbds}, to determine the existence of $\tilde T>0$  such that for all sufficiently small $\varepsilon>0$, $\Lambda^{\pm\varepsilon,\gamma}$ is smooth on $(0,\tilde T]$ requires only that $g^\gamma(x)\leq 1$ for $x\leq x^*$ and  $\Lambda_{\tilde T}^{\varepsilon,\gamma}\leq x^*/2.$ This bound holds for all $\varepsilon\leq \gamma^{1/2}$, and all sufficiently small $\gamma>0$, because $$\Lambda_s^{\varepsilon+\gamma (\tilde C^{-1}\tilde K+\hat C+1),\gamma}=\Lambda_{s,T^*}^{\varepsilon}+I(\gamma (\tilde C^{-1}\tilde K+\hat C+1))-\gamma (\tilde C^{-1}\tilde K+\hat C+1),$$
    where $\Lambda_{s,T^*}^\epsilon$ denotes the free boundary when the initial data $g(x)=\tilde V(T^*,x)$ is perturbed downwards by $\epsilon$, similar to Section \ref{regularafter}.
    The right-hand side can be uniformly bounded by $x^*/2$ over all sufficiently small $\gamma>0$, sufficiently small $s$ and all $\varepsilon\leq \gamma^{1/2}$, since $\Lambda^\varepsilon_{s,T^*}$ converges uniformly to $\Lambda_{T^*+s}-\Lambda_{T^*}$ on a small time interval, by the arguments of \cite[Theorem 1.2]{bakerperturb}.
    As noted in Remark \ref{remarkonbds}, this bound is also sufficient to show that for any $\beta\in (0,\tilde T)$, there exists a constant $D_{\beta}$ such that for all sufficiently small $\gamma>0$ and $\varepsilon\leq \gamma^{1/2}$, $(\Lambda^{\pm\varepsilon,\gamma})'_{s}\leq D_\beta$ for all $s\in [\beta,\tilde T]$. The bound $D_\beta$ depends only on $x^*$ and the choice of $\tilde T$, as is also noted in Remark \ref{remarkonbds}.

    We can therefore repeat the workings in the rest of the proof of Proposition \ref{propadop} to determine that there exist constants $\bar C$ and $C_\delta$ such that for all $\gamma>0$ sufficiently small and all $\varepsilon\leq \gamma^{1/2}$,
    \begin{align*}
        &\int_0^{\tilde T}(\Lambda^{\varepsilon,\gamma}_s-y_s^\gamma)\textrm{d}s\leq \bar C\varepsilon,\\
        &\sup_{\delta \wedge \tilde T\leq s\leq \tilde T}|\Lambda^{\varepsilon,\gamma}_s-y_s^\gamma|\leq C_\delta \varepsilon.
    \end{align*}

    We set $\varepsilon=\gamma+\tilde C^{-1}\tilde K\gamma+\hat C\gamma$ so that $\Lambda^{\varepsilon,\gamma}_s=\Lambda_{s+T^*}-\tilde f^\gamma_{T^*+\tilde C^{-1}\gamma}- (\tilde C^{-1}\tilde K+\hat C+1)\gamma$. Increasing the value of the constants $\bar C$ and $ C_\delta$, by equation \eqref{defnofF}, for all sufficiently small $\gamma>0$,
    \begin{align*}
        &\int_0^{\tilde T}(\Lambda_{s+T^*}-\tilde f_{ T^*+\tilde C^{-1}\gamma}^{\gamma}+y_s^\gamma)\textrm{d}s\leq \bar C\gamma,\\
        &\sup_{\delta \wedge \tilde T\leq s\leq \tilde T}|\Lambda_{s+T^*}-\tilde f_{ T^*+\tilde C^{-1}\gamma}^{\gamma}+y_s^\gamma|\leq C_\delta\gamma.
    \end{align*}
    We then set $\bar S=T^*+\tilde T$ and define $f^\gamma_s=\tilde f^\gamma_{s\wedge (T^*+\tilde C^{-1}\gamma)}+y^\gamma_{(s-T^*-\tilde C^{-1}\gamma)_+}$. Since $f^\gamma_s=f_s$ for $s\leq S$, and since $f^\gamma_s\geq f_{s-\tilde C^{-1}\gamma}$ up to time $T^*+\tilde C^{-1}$, it is simple to bound $\sup_{S\leq s\leq T^*-\delta}(\Lambda_s-f^\gamma_s)\leq \tilde C^{-1}\sup_{S\leq s\leq T^*-\delta }\Lambda_s'\gamma$ and $\int_0^{T^*+\tilde C^{-1}\gamma}(\Lambda_s-f^\gamma_s)\textrm{d}s\leq 2\tilde C^{-1}\gamma$. We can then increase the constants $\bar C$ and $C_\delta$, so that, for all $\gamma$ sufficiently small,
    \begin{align*}
        &\int_0^{T}(\Lambda_{s}- f^\gamma_s)\textrm{d}s\leq \bar C\gamma,\\
        &\sup_{s\leq T\,:\, d(s,T^*)>\delta}|\Lambda_{s}-f_{s}^{\gamma}|\leq C_\delta\gamma.
    \end{align*}

    Setting $F^{-\varepsilon}=f^\varepsilon$, we observe that the set $(F^{-\varepsilon})_{\varepsilon>0}$ satisfies the
    hypotheses \hyperlink{1}{(1)}, \hyperlink{2}{(2)} and \hyperlink{3}{(3)} for $a=S$ and $b=\bar S$. From the bounds of \eqref{otherlowerbd} and \eqref{lowerboundonGammaoff^}, the hypothesis \hyperlink{5}{(5)} is also satisfied.
\bigskip\\
\underline{Step 3}: Additional bounds when condition \hyperlink{B3}{(B3)} holds.
\bigskip\\
    When the condition \hyperlink{B3}{(B3)} also holds, by the continuity of $V(T^*-,.)$, and by the physical jump condition, there exists $C'>0$ such that $I(\gamma)\leq C'\gamma.$ We upper bound
    \begin{align}
    \Lambda^{\varepsilon,\gamma}_t-y^\gamma_t&=\mathbb{E}\left(\int_{\sup_{s\leq t}(B_s+y_s^\gamma)}^{\sup_{s\leq t}(B_s+\Lambda_s^{\varepsilon,\gamma})+\epsilon}g^\gamma(x)\textrm{d}x\right)\label{bdedgamma}\\
    &\leq \left(\sup_{s\leq t}(\Lambda_s^{\varepsilon,\gamma}-y^\gamma_s)+\epsilon\right)\mathbb{E}\left(\sup_{x\leq \sup_{s\leq t}+\Lambda_t^{\varepsilon,\gamma}}g^\gamma(x)\right).\nonumber
    \end{align}
    By the condition \hyperlink{B3}{(B3)}, we can decrease $\tilde T$ and find $\theta>0$ such that for all $\gamma$ sufficiently small and $\varepsilon\leq \gamma^{1/2}$,
    $$\mathbb{E}\left(\sup_{x\leq \sup_{s\leq t}+\Lambda_t^{\varepsilon,\gamma}}g^\gamma(x)\right)\leq 1-\theta.$$
    Rearranging the equation \eqref{bdedgamma}, using the bound on $g^\gamma$, and recalling that $\varepsilon=\gamma+\tilde C^{-1}\tilde K\gamma+\hat C\gamma$ so that $\Lambda^{\varepsilon,\gamma}_t+\tilde f^\gamma_{T^*+\tilde C^{-1}\gamma}=\Lambda_{t+T^*}+(\tilde C^{-1}\tilde K+\hat C+1)\gamma$, we observe the existence of a constant $ C'$ such that $$\sup_{s\leq \tilde T}|\Lambda_{s+T^*}-\tilde f_{ T^*+\tilde C^{-1}\gamma}^{\gamma}-y_s^\gamma|\leq C'\gamma.$$ Therefore, by the definition of $f^\gamma$, 
    $\Lambda_s\leq f^\gamma_{s+\tilde C^{-1}\gamma}+C'\gamma$ for all $s\leq \bar S$. Increasing both $C'$ and $\tilde C^{-1}$ to a constant $\bar C$, we observe that the final property of the current proposition holds when taking $F^{-\varepsilon}=f^{\varepsilon}$.
\end{proof}
\begin{remark}
\label{remup2}
    If we were to remove the condition \hyperlink{B2}{(B2)} in our construction of $F^{-\varepsilon}$ then the construction of $F^{-\varepsilon}$ may fail at the time $T^*$. At this time, for property \hyperlink{5}{(5)} to hold, we may have to take $F^{-\varepsilon}_{T^*+\varepsilon}=\Lambda_{T^*-}+y$ for some $y<\Delta \Lambda_{T^*}$ with $\int_0^y\tilde V(T^*-,x)\textrm{d}x=y$. In order to construct $F^{-\varepsilon}$ as in the proof of Proposition \ref{remup}, we would therefore require Proposition \ref{propadop} to be extended to initial data for which a blow-up discontinuity in $\Lambda$ occurs immediately. It is unclear whether the arguments in Section \ref{regularaftersub} can be extended in this direction.
\end{remark}

The construction in Proposition \ref{remup} relies on Proposition \ref{propadop} and Proposition \ref{lowerprop}. The result of Proposition \ref{lowerprop} can be replaced with that of Proposition \ref{blowupcor3} and the construction mirrored to create an upper bounding function which satisfies inequalities in the other direction.
 \begin{proposition}
 \label{remup3}
    Suppose that condition \hyperlink{B1}{(B1)} holds. Then, there exist $S$ and $\bar S$ such that $S<T^*<\bar S$, and a set of c\'adl\'ag functions $(F^{\varepsilon})_{\varepsilon>0}$ which satisfy the hypotheses \hyperlink{1}{(1)}, \hyperlink{2}{(2)}, \hyperlink{3}{(3)} and \hyperlink{4}{(4)} on $(F^\varepsilon)_{\varepsilon>0}$ for $a=S$ and $b=\bar S$. If condition \hyperlink{B3}{(B3)} also holds, there exists $\tilde C$ such that $F^\varepsilon$ can be further chosen so that $F^\varepsilon_s \leq \Lambda_{s+\varepsilon}+\varepsilon$ for all $s\leq \bar S$ and $\varepsilon>0$.
 \end{proposition}

\begin{proof}
    The arguments are almost identical to those of Proposition \ref{remup}; hence we only sketch the proof. Again, we use a parameter $\gamma$ rather than $\varepsilon$ to avoid confusion with notation in Section \ref{regularafter}. For the same choice of $S$ as given in Proposition \ref{remup}, we define functions  $F^{\gamma}_s=\Lambda_s$ on $[0,S)$ and $F^{\gamma}_s=\Lambda_{s+\tilde C^{-1}\gamma}$ on $[S,T^*-\tilde C^{-1}\gamma)$. Since identical bounds may be applied for $ L_s^{t,\varepsilon}$ as were applied for $\tilde L_s^{t,\varepsilon}$,  
     $F^\gamma$ defined in this way satisfies the hypotheses on $[S,T^*-\tilde C^{-1}\gamma)$. At the time $T^*-\tilde C^{-1}\gamma$, we consider the future evolution of the system when the data at this time is perturbed downwards by some $\varepsilon>0$. The future behaviour is given by $\Lambda^{\varepsilon,\gamma}$ defined in a similar manner to the proof of Proposition \ref{remup}. The effect of the perturbation can be controlled through analogous arguments to those used in the proof of Proposition \ref{remup}, since  the result of Proposition \ref{propadop} applies for upwards and downwards perturbations of initial data. Choosing $\varepsilon=h\gamma$ for sufficiently large $h$ and setting $F^\gamma_{s+T^*-\tilde C^{-1}\gamma}=\Lambda_{T^*}+\Lambda^{\varepsilon,\gamma}_s$, we can observe that the set of functions $(F^\gamma)_{\gamma>0}$ satisfy the conditions of the current proposition.
\end{proof}

\subsection{Global construction of comparison functions}
We extend the results of Section \ref{newsectionnew} across an arbitrary time interval. We first introduce a set of conditions which enforce that the conditions \hyperlink{B1}{(B1)}, \hyperlink{B2}{(B2)} and \hyperlink{B3}{(B3)} hold near a blow-up. These are given by the following:
\begin{itemize}
    \item[\hypertarget{C1}{(C1)}] $g$ is bounded, with $\limsup_{x\downarrow 0}g(x)<1$.
     \item[\hypertarget{C2}{(C2)}] For any $T^*$ which is a blow-up time of $\Lambda'$ and for all $0<y<\Delta \Lambda_{T^*}$ such that $\int_0^y\tilde V(T^*-,x)\textrm{d}x=y$, $\partial_x\tilde V(T^*-,y)>0.$
     \item[\hypertarget{C3}{(C3)}] For any $T^*$ which is a blow-up time of $\Lambda'$, $V(T^*,\Lambda_{T^*})<1$.
    %\item \hypertarget{C2}{(C2)} At any blow-up time of $\Lambda$, $V(T^*,\Lambda_{T^*})<1$.
\end{itemize}
The conditions \hyperlink{C1}{(C1)} and \hyperlink{C2}{(C2)} are exactly the conditions of Theorem \ref{maintheorem}.

The first condition \hyperlink{C1}{(C1)} was used in \cite[Corollary 3.2]{laplace} to determine the uniqueness of solutions to the McKean-Vlasov equation \eqref{mv}. By the arguments of Lemma \ref{bdsmooth}, it also enforces that $\Lambda$ must be smooth on $(0,\bar S)$ for some small $\bar S>0$. By a simple extension of \cite[Theorem 1.3]{munoz2026freeboundaryregularitywellposedness}, given as Proposition \ref{finiteblow} in Appendix \ref{finiteblowappen}, blow-ups cannot accumulate except at time $0$. Therefore, the condition \hyperlink{C1}{(C1)} implies that there are finitely many blow-ups on any finite time interval. This is a key condition as it allows us to iterate the bounds of the previous sections over multiple blow-ups. 
 
By the arguments of \cite[Theorem 2]{Herrero1996SingularityFI}, the condition \hyperlink{C3}{(C3)} forces blow-ups to be jump discontinuities. This condition therefore implies that the conditions \hyperlink{B1}{(B1)} and \hyperlink{B3}{(B3)} hold when we consider the system \eqref{mv} with initial data given by $\tilde V(t,x)$, for a time $t$ near a blow-up. We can therefore obtain additional control, through the final conclusion of Proposition \ref{remup}.

Finally, the condition \hyperlink{C2}{(C2)} implies that the condition \hyperlink{B2}{(B2)} holds at any jump discontinuity. The condition \hyperlink{C2}{(C2)} is satisfied by any unimodal initial data.
%Inspecting the physical jump condition, and setting $U(t,x)=\int_{\Lambda_t}^xV(t,y)\textrm{d}y-(x-\Lambda_t)$, the condition \hyperlink{C2}{(C2)} can only fail when there exists a blow-up time $T^*$ and $0<x^*<\Delta\Lambda_{T^*}$ such that $$0=U(T^*-,x^*)=\partial_xU(T^*-,x^*)=\partial_{xx}U(T^*-,x^*)=\partial_{xxx}U(T^*-,x^*).$$ We expect such behaviour to be highly atypical. 

Together, these conditions enforce the conditions used in Section \ref{newsectionnew}. We can therefore extend the construction across an arbitrary time interval.
\begin{proposition}
\label{propprop}
Suppose that conditions \hyperlink{C1}{(C1)}, \hyperlink{C2}{(C2)} and \hyperlink{C3}{(C3)} hold. Fix arbitrary $T\geq 0$. Then, there exist sets of c\'adl\'ag functions $(F^\varepsilon)_{\varepsilon>0}$ and $(F^{-\varepsilon})_{\varepsilon>0}$ which satisfy the hypotheses \hyperlink{1}{(1)}-\hyperlink{5}{(5)} for $a=0$ and $b=T$. Furthermore, there exists $C_T>0$ such that
$$\max(D_{L,T}(\Lambda_{},F^\varepsilon_{}),D_{L,T}(\Lambda_{},F^{-\varepsilon}_{}))\leq  C_T\varepsilon,$$
for all sufficiently small $\varepsilon>0$.
\end{proposition} 
\begin{proof}
    We focus on the construction of functions $F^{-\varepsilon}$ which satisfy the hypotheses. The construction of $ F^\varepsilon$ follows through analogous arguments, replacing the lower bounds given in Proposition \ref{remup} by upper bounds given in Proposition \ref{remup3}.

     First, by \cite[Theorem 1.3]{munoz2026freeboundaryregularitywellposedness}, there are finitely many such jump discontinuities on $[0,T]$. Let $\tilde J$ denote the set of jump discontinuities of $\Lambda$ on $[0,T]$. This set is finite, and we label the points in this set as $(T_i)_{i\leq k}$, where $k$ is the number of jumps. Since the set is finite, there exist $\beta>0$ and functions $f^{i,h\varepsilon}$ defined on $[0,T_i+\beta]$ which satisfy the conclusions of Proposition \ref{remup} with $S=T_i-\beta$ and $\bar S=T_i+\beta$, and with constants which are uniform over $i\leq k$.

Recall from \cite[Theorem 1.6]{munoz2026freeboundaryregularitywellposedness} that $(V,\Lambda)$ forms a classical solution to the supercooled Stefan problem on the time intervals $[T_i+\beta/2,T_{i+1}-\beta/2]$ for each $i\leq k$ and also on $[\beta/2,T_1]$ and $[T_{k}+\beta/2,T]$. Therefore, there exist constants $k_\beta<1$, $ s_\beta\in (0,\beta]$ and $m_\beta>0$ such that for any $\vartheta$ which satisfies $d(\vartheta, J)\geq \beta$, any $\varepsilon<1$, and any $y\leq m_\beta/\varepsilon,$
\begin{align}&\mathbb{E}\left(\sup_{\{x\leq \sup_{l\leq s_\beta}(B_l+\Lambda_{\vartheta+l}-\Lambda_\vartheta+y\varepsilon)\}}(\tilde V(\vartheta,x)+m_\beta (y+1)\varepsilon)\right)\leq k_\beta.\label{bd}\end{align}
Since also $\limsup_{x\downarrow 0}g(x)<1$, this result holds for $\vartheta$ suitably near zero. By decreasing the value of $s_\beta$, this result then holds for all $\vartheta$ which satisfies $d(\vartheta, \tilde J)\geq \beta$. 
%We can also observe that there exists $D_\beta>0$ such that $\Lambda'_\vartheta\leq D_\beta$ for all $\vartheta\geq s_\beta$ with $d(\vartheta, J)\geq \beta$, which follows from \cite[Theorem 1.6]{munoz2026freeboundaryregularitywellposedness}.

We can now construct $F^{-\varepsilon}$ iteratively.
Suppose that we have constructed $F^{-\varepsilon}$ which satisfies the hypotheses \hyperlink{1}{(1)}-\hyperlink{5}{(5)} on $F^{-\varepsilon}$, for $a=0$ and $b=\rho$, and with constants $C_{0,\rho}$ and $ C_{\delta,0,\rho}$. Suppose also that $F^{-\varepsilon}_s\geq \Lambda_{s-\varepsilon \tilde C_{\rho}}-\tilde C_{\rho}\varepsilon$ up to the time $\rho$. By the definition of $D_{L,\rho}$, this is equivalent to $D_{L,\rho}(\Lambda_{},F^{-\varepsilon}_{})\leq \tilde C_{\rho}\varepsilon$. 

Assuming this inductive hypothesis, we will construct functions $F^{-\varepsilon}$ on a larger time interval, increasing the constants. The inductive hypothesis can be assumed at time $\rho=0$ by setting $F^{-\epsilon}_0=-\epsilon$.
\bigskip\\
\underline{Step 1}: Continuation of the construction away from a blow-up.
\bigskip\\
Suppose first that $d(\rho,\tilde J)>\beta$. In this case, we set $F^{-\varepsilon}_s=F^{-\varepsilon}_{\rho-}-h\varepsilon+(\Lambda_s-\Lambda_{\rho})$ for $s\in [\rho,\rho+s_\beta]$. The value of $h$ will be chosen appropriately later.
We compute
\begin{align}
    \Gamma(F^{-\varepsilon})_s-F^{-\varepsilon}_s &=\Gamma(F^{-\varepsilon})_{\rho-}- F_{\rho-}^{-\varepsilon}+h\varepsilon+(\Gamma(F^{-\varepsilon})_s-\Gamma(F^{-\varepsilon})_{\rho-})-(\Lambda_{s}-\Lambda_{\rho})\label{alwerthing},\\
    &\geq (h+1)\varepsilon+(\Gamma(F^{-\varepsilon})_s-\Gamma(F^{-\varepsilon})_{\rho-})-\Lambda_s+\Lambda_{\rho-}.\nonumber
\end{align}

Since $F^{-\varepsilon}\leq \Lambda$ up to the time $\rho,$ in the same manner as the proof of Proposition \ref{remup}, we bound 
$\Gamma(F^{-\varepsilon})_s-\Gamma(F^{-\varepsilon})_{\rho-}$ below by 
\begin{align*}
    &\int_0^\infty \mathbb{P}\left(\sup_{l\leq (s-\rho)}(B_l+F^{-\varepsilon}_{\rho-}+\Lambda_{\rho+l}-\Lambda_{\rho}-\varepsilon h)\geq x\right)V(\rho,x)\textrm{d}x\\
    &\quad=\int_0^\infty \mathbb{P}\left(\sup_{l\leq (s-\rho)}(B_l+\Lambda_{\rho+l}-\Lambda_{\rho}-h\varepsilon-(\Lambda_\rho-F_{\rho-}^{-\varepsilon}))\geq x\right)\tilde V(\rho,x)\textrm{d}x,\\
    &\quad\geq \Lambda_{s}-\Lambda_{\rho}-(\varepsilon h+(\Lambda_\rho-F_{\rho-}^{-\varepsilon}))\mathbb{E}\left(\sup_{\{x\leq \sup_{l\leq (s-\rho)}B_l+(\Lambda_{s}-\Lambda_\rho)+(\varepsilon h+(\Lambda_\rho- F_{\rho-}^{-\varepsilon}))\}}\tilde V(\rho,x)\right).
\end{align*}

Applying the bound \eqref{bd}, the final expression is further lower bounded by $\Lambda_{s}-\Lambda_{\rho}-(\varepsilon h +(\Lambda_{\rho}-F^{-\varepsilon}_{\rho-}))k_\beta $ for all $\rho\leq s\leq \rho+s_\beta$ and all $h\varepsilon +(\Lambda_{\rho}-F^{-\varepsilon}_{\rho-})\leq m_\beta$. By the hypothesis \hyperlink{3}{(3)}, which is satisfied by $F^{-\varepsilon}$ for $a=0$ and $b=\rho$, $(\Lambda_{\rho}-F^{-\varepsilon}_{\rho-})\leq  C_{s_\beta,0,\rho} \varepsilon$. Therefore, for all sufficiently small $\varepsilon>0$, 
$\Gamma(F^{-\varepsilon})_s-\Gamma(F^{-\varepsilon})_{\rho-}\geq \Lambda_{s}-\Lambda_\rho-k_\beta h\varepsilon-  k_\beta C_{s_\beta,0,\rho }\varepsilon.$ Substituting this bound into \eqref{alwerthing}, we observe that for $s\leq s_\beta$,
%What is D_\beta and \tilde C_{\delta,0,\rho}?
\begin{align*}
    \Gamma(F^{-\varepsilon})_{s+\rho}- F_{s+\rho}^{-\varepsilon}\geq (1-k_\beta)h\varepsilon- C_{s_\beta,0,\rho}\varepsilon.
\end{align*}
This is greater than $\varepsilon$ when $h=(1-k_\beta)^{-1}( C_{\delta,0,\rho}+1).$ Choosing $h$ in this way, $F^{-\varepsilon}$ satisfies the hypotheses \hyperlink{1}{(1)}-\hyperlink{5}{(5)} for $a=0$ and $b=\rho+s_{\beta}$ and with constants $C_{0,\rho+s_\beta}=\tilde C_{0,\rho}+(1-k_\beta)^{-1}( C_{s_\beta,0,\rho}+1)$ and $ C_{\delta,0,\rho+s_\beta}= C_{\delta,0,\rho}+(1-k_\beta)^{-1}( C_{s_\beta,0,\rho}+1)$. Furthermore, $F^{-\varepsilon}_s\geq \Lambda_{s-\varepsilon \tilde C_{\rho+s_\beta}}-\tilde C_{\rho+s_\beta}\varepsilon$ when setting $\tilde  C_{\rho+s_\beta}=\tilde C_{\rho}+(1-k_\beta)^{-1}( C_{s_\beta,0,\rho}+1)$.
\bigskip \\
\underline{Step 2}: Continuation of the construction over a blow-up.
\bigskip \\
Suppose instead that $\rho\in [T_i-\beta,T_i+\beta]$ for some $\beta>0$. We can consider $\rho=T_i-\beta$ since we have constructed functions $F^{-\varepsilon}$ which satisfy the hypotheses for $a=0$ and $b=\rho\geq T_i-\beta$. In this case, we set $F^{-\varepsilon}_s=F_{\rho-}^{-\varepsilon}+f^{i,h\varepsilon}_s-f^{i,h\varepsilon}_{\rho-}=F_{\rho-}^{-\varepsilon}+f_s^{i,h\varepsilon}-\Lambda_{\rho}$ for $s\in [\rho,T_i+\beta]$.

We compute:
\begin{align}
    \Gamma(F^{-\varepsilon})_s-F^{-\varepsilon}_{s}&=\Gamma(F^{-\varepsilon}_{\cdot }+(\Lambda_\rho-F^{-\varepsilon}_{\rho-})\mathbbm{1}_{\{\cdot\geq \rho\}})_s-\Gamma(F^{-\varepsilon}_{\cdot \wedge \rho-}+(\Lambda_\rho-F^{-\varepsilon}_{\rho-})\mathbbm{1}_{\{\cdot\geq \rho\}})_\rho\nonumber\\
    &\qquad +\Gamma(F^{-\varepsilon})_s-\Gamma(F^{-\varepsilon}_{\cdot }+(\Lambda_\rho-F^{-\varepsilon}_{\rho-})\mathbbm{1}_{\{\cdot\geq \rho\}})_s\label{bdingupup}\\
    &\qquad +\Gamma(F^{-\varepsilon}_{\cdot \wedge \rho-}+(\Lambda_\rho-F^{-\varepsilon}_{\rho-})\mathbbm{1}_{\{\cdot\geq \rho\}})_\rho-F_s^{-\varepsilon}.\nonumber
\end{align}

Since $F^{-\varepsilon}_s\leq \Lambda_s$ for $s\leq \rho$, we can bound 
\begin{align*}&\Gamma(F^{-\varepsilon}_{\cdot }+(\Lambda_\rho-F^{-\varepsilon}_\rho)\mathbbm{1}_{\{\cdot\geq \rho\}})_s-\Gamma(F^{-\varepsilon}_{\cdot \wedge \rho-}+(\Lambda_\rho-F^{-\varepsilon}_\rho)\mathbbm{1}_{\{\cdot\geq \rho\}})_\rho\\
&\qquad\geq \int_0^\infty\mathbb{P}\left(\sup_{l\leq (s-\rho)}(B_l+(f^{i,h\varepsilon}_l-f_{\rho-}^{\varepsilon,i})\geq x\right)\tilde V(\rho,x)\textrm{d}x,\\
&\qquad=\Gamma(f^{i,h\varepsilon})_s-\Gamma(f^{i,h\varepsilon})_{\rho},\\
&\qquad=\Gamma(f^{i,h\varepsilon})_s-\Lambda_{\rho}.\end{align*}
By Proposition \ref{remup}, we can lower bound this by $\varepsilon h+f^{i,h\varepsilon}_s-\Lambda_{\rho}$.
As in \cite[Lemma 2.1]{5}, we also bound
\begin{align*}
    &\Gamma(F^{-\varepsilon}_{\cdot }+(\Lambda_\rho-F^{-\varepsilon}_\rho)\mathbbm{1}_{\{\cdot\geq \rho\}})_s-\Gamma(F^{-\varepsilon})_s\leq ||g||_\infty (\Lambda_\rho-F_\rho^{-\varepsilon}).
\end{align*}
Substituting these bounds into \eqref{bdingupup}, we determine that 
\begin{align*}
    &\Gamma(F^{-\varepsilon})_s-F^{-\varepsilon}_s\\
    &\qquad\geq\varepsilon h+f^{i,h\varepsilon}_s-\Lambda_{\rho}-||g||_\infty (\Lambda_\rho-F_{\rho-}^{-\varepsilon})-F_s^{-\varepsilon} +\Gamma(F^{-\varepsilon}_{\cdot \wedge \rho-}+(\Lambda_\rho-F^{-\varepsilon}_{\rho-})\mathbbm{1}_{\{\cdot\geq \rho\}})_\rho,\\
    &\qquad\geq \varepsilon h+f^{i,h\varepsilon}_s-\Lambda_{\rho}-||g||_\infty (\Lambda_\rho-F_{\rho-}^{-\varepsilon})-F_s^{-\varepsilon} +\Gamma(F^{-\varepsilon})_{\rho-},\\
    &\qquad\geq \varepsilon h+(f^{i,h\varepsilon}_s-\Lambda_\rho+F^{-\varepsilon}_{\rho-})-F_s^{-\varepsilon}-||g||_\infty (\Lambda_\rho-F_{\rho-}^{-\varepsilon})+\Gamma(F^{-\varepsilon})_{\rho-}-F_{\rho-}^{-\varepsilon},\\
    &\qquad\geq \varepsilon( h+1)-||g||_\infty(\Lambda_\rho-F^{-\varepsilon}_\rho).
\end{align*}
The final line follows by the definition of $F_s^{-\varepsilon}$ and since $\Gamma(F^{-\varepsilon})_{\rho-}\geq F^{-\varepsilon}_{\rho-}+\varepsilon.$
These arguments can be repeated at a jump time $t^*$ of $F^{-\varepsilon}$ in the interval $[T_i-\beta,T_i+\beta]$, to give that
\begin{align*}
    &\inf_{x\leq \Delta F_{t^*-}^{-\varepsilon}}\Gamma(F^{-\varepsilon}_{t^*-}+x\mathbbm{1}_{\{\cdot\geq t^*\}})_{t^*}-F^{-\varepsilon}_{t^*-}-x \geq \varepsilon( h+1)-||g||_\infty(\Lambda_\rho-F^{-\varepsilon}_\rho).
\end{align*}

Choosing $h\geq ||g||_\infty C_{s_\beta,0,\rho}$, we observe that $F^{-\varepsilon}$ satisfies the hypotheses \hyperlink{1}{(1)}-\hyperlink{5}{(5)} on $(F^{-\varepsilon})_{\varepsilon>0}$ when $a=0$ and $b=T_i+\beta$. The constant $C_{0,T_i+\beta}$ depends only on the constants $C_{0,\rho}, $ $C_{s_\beta,0,\rho}$, and on the constant given by hypothesis \hyperlink{2}{(2)} in Proposition \ref{remup}, which applies to the function $f^{i,h\varepsilon}$. The constant $C_{\delta,0,T_i+\beta}$ depends only on $C_{0,\rho}, $ $C_{s_\beta,0,\rho}$, $C_{\delta,0,\rho}$, and on the constant given by hypothesis \hyperlink{3}{(3)} in Proposition \ref{remup}, which applies to the function $f^{i,h\varepsilon}$. Furthermore, $F^{-\varepsilon}_{s}\geq \Lambda_{s-\tilde C_{T_i+\beta}\varepsilon}-\tilde C_{T_i+\beta}\varepsilon$, where $\tilde C_{T_i+\beta}$ depends only on $\tilde C_{T_i-\beta}$ and on the constants in the conclusion of Proposition \ref{remup} which apply to $f^{i,h\varepsilon}$. 

We have therefore shown that if we assume that the functions $F^{-\varepsilon}$ are constructed on $[0,\rho]$, we can construct them further on $[0,\rho+l]$, where $l$ is at least as large as $s_\beta$. We therefore require only finitely many iterations to perform this construction over the entire interval. This means that the constants $C_{0,b}$, $C_{\delta, 0,b}$ and $\tilde C_{b}$ are finite when taking $b=T$.
%In our construction, $C_{0,T}$ and $\tilde C_T$ depended on $C_{\delta,0,T}$ for the arbitrary $\beta\wedge s_\beta>\delta>0$ which we consider. However, this holds in particular for $\delta=\beta \wedge s_\beta$. Thus, these can be chosen to depend only on $\beta$, not on $\delta$.
%THis statement is unclear. 

To construct functions $F^{\varepsilon}$, we may repeat these arguments, replacing the functions constructed in Proposition \ref{remup} with those constructed in Proposition \ref{remup3} and adding $h\varepsilon$ to $F^\varepsilon_{\rho -}+(\Lambda_s-\Lambda_{\rho})$ rather than subtracting $h\varepsilon$. We can assume the inductive hypothesis at zero by setting $F^{-\epsilon}_0=\epsilon$. By analogous arguments, functions constructed in this manner satisfy the required hypotheses.
\end{proof}
If we remove the condition \hyperlink{C3}{(C3)}, then continuous blow-ups can occur. At such times, the results of Section \ref{regularbefore} cannot be applied. Instead, applying the results of Section \ref{ctsblowup}, we obtain the result of Proposition \ref{propprop2}.

\begin{proof}[Proof of Proposition \ref{propprop2}.]

By the condition \hyperlink{C1}{(C1)}, there is some $\bar S>0$ such that $\Lambda$ has no blow-ups on $(0,\bar S)$. By Proposition \ref{finiteblow}, there are then only finitely many blow-up times of $\Lambda$ on the interval $[0,T]$. We take $\beta>0$ to be less than a quarter of the distance between the two closest points in the set $J\cup\{0,T\}.$

In the proof of Proposition \ref{propprop}, the condition \hyperlink{C3}{(C3)} was used so that the final conclusions of Propositions \ref{remup} and \ref{remup3} apply to the functions $f^{i,\varepsilon h}$. Removing the condition \hyperlink{C3}{(C3)}, the other conclusions of Propositions \ref{remup} and \ref{remup3} still apply. Therefore, if suitable functions are constructed up to a time $\rho$ which is at least $\beta$ distance from any blow-up time at which the free boundary is continuous, the iterative step in the proof of Proposition \ref{propprop} may be repeated.

We therefore need only show how to continue the construction when $\rho$ is within distance $2\beta$ of a blow-up time at which the free boundary remains continuous. We will show how to continue the construction of $F^{-\varepsilon}$. The construction of $F^\varepsilon$ follows analogously.

 Consider an arbitrary $t\leq T$ and suppose that we have constructed a suitable function $F^{-\varepsilon}$ up to the time $t$. Suppose further that no jump discontinuity of $\Lambda$ occurs on $[t,t+2\beta]$, so that we only consider blow-ups where the free boundary remains continuous. We may decrease $t$ by some $x\leq \beta$ so that $t-x$ and $t-x+\beta$ are at least $\beta$ from a blow-up time, Abusing notation, we relabel $t-x$ by $t$.

To construct $F^{-\varepsilon}_s$ for $s\in [t,t+2\beta]$, we consider the solution to the McKean-Vlasov equation \eqref{mv} when the density is perturbed at the time $t$. As in the proof of Proposition \ref{remup}, we define a density $H(t,x)$ by
 \begin{align*}
        &H(t,x)\textrm{d}x:=\mathbb{P}\left(X_0+B_{t}\in \textrm{d}x,\inf_{s<t}(X_0+B_s-F_s^{-\varepsilon})>0\right).
    \end{align*}
This is defined so that for a c\'adl\'ag function $y$,
     \begin{align}
        &\Gamma\left(F^\varepsilon_{\cdot \wedge t-}+y_{(\cdot-t)_+}\right)_{s+t}-\Gamma(F^\varepsilon)_{t-}\label{extrabit3}\\
        &\qquad=\int_0^\infty \mathbb{P}\left(\inf_{l\leq s}(x+B_l-y_l)\leq 0\right)H\left(t,x+F^\varepsilon_{ t-}\right)\textrm{d}x.\nonumber
    \end{align}
Also, $H$ is bounded below by $V(t,x)$ since $F^{-\varepsilon}_s\leq \Lambda_s$ for $s<t$. Furthermore, by the assumption that $F^{-\varepsilon}$ satisfies the given properties of the current proposition on $[0,t]$, and since $t$ is at least distance $\beta$ from a blow-up time, there exists a constant $\tilde C$ such that $|F^{-\varepsilon}_{t-}-\Lambda_t|\leq \tilde C\varepsilon$.

We now define $y^{h,t}$ to be the solution to the McKean-Vlasov equation \eqref{mv} with initial data $\tilde V(t,x-h)$ and set $F^{-\varepsilon}_{t+s}=F^{-\varepsilon}_{t-}+y^{\varepsilon+\Lambda_t-F^{-\varepsilon}_{t-},t}_s-\varepsilon$ for $s\leq 2\beta$. By the result of Proposition \ref{propadopcontversion}, there exists $\hat C$, $\hat C_\delta$ such that $$\int_0^{2\beta }(\Lambda_{s+t}-F^{-\varepsilon}_{s+t})\textrm{d}s\leq \hat C(\varepsilon+\Lambda_t-F^{-\varepsilon}_{t-})\leq\hat C(\tilde C+1)\varepsilon,$$ and such that $$\sup_{\{s\leq 2\beta\,:\, d(s,J)>{\delta\wedge \beta}\}}|y^{h\varepsilon,t}_s-(\Lambda_{s+t}-\Lambda_t)|\leq \hat C_\delta(\varepsilon+\Lambda_t-F^{-\varepsilon}_{t-})\leq\hat C_\delta(\tilde C+1)\varepsilon.$$
Therefore, hypotheses \hyperlink{1}{(1)}-\hyperlink{3}{(3)} are satisfied by $F^{-\varepsilon}$ for $a=0$ and $b=t+\beta$.

By the definition of a solution to the McKean-Vlasov equation \eqref{mv}, for all $s\geq 0$,
\begin{align}\int_0^\infty \mathbb{P}\left(\inf_{l\leq s}(x+B_l-(y_l^{\varepsilon+\Lambda_t-F^{-\varepsilon}_{t-},t}-\varepsilon ))\leq 0\right)V\left(t,x+F_{t}^{-\varepsilon}\right)\textrm{d}x=y_s^{\varepsilon+\Lambda_t-F^{-\varepsilon}_{t-} , t},\label{eq1here}\end{align}
and for all $z\leq \Delta y_s^{\varepsilon+\Lambda_t-F^{-\varepsilon}_{t-},t}$,
\begin{align}\int_0^\infty \mathbb{P}\bigg(\inf_{l< s}&(x+B_l-(y_l^{\varepsilon+\Lambda_t-F^{-\varepsilon}_{t-},t}-\varepsilon ))\leq 0\textrm{ or } (x+B_s-y^{\epsilon+\Lambda_t-F_{t-}^{-\epsilon,t}}_{s-}+\epsilon)\leq z\bigg)\nonumber\\
&\qquad\qquad\qquad\qquad\qquad\qquad\times V\left(t,x+F_{t-}^{-\varepsilon}\right)\textrm{d}x\label{eq2here}\\
&\qquad\qquad\geq y_{s-}^{\varepsilon+\Lambda_t-F^{-\varepsilon}_{t-},t}+z.\nonumber\end{align}
Since $\Gamma(F^{-\varepsilon})_{t-}\geq F^{-\varepsilon}_{t-}+\varepsilon$, and by the result of \eqref{extrabit3}, applying the result of \eqref{eq1here} we observe that for $s\leq 2\beta$,
$$\Gamma(F^{-\varepsilon})_{s+t}\geq y_s^{\varepsilon+\Lambda_t-F^{-\varepsilon}_{t-} \varepsilon, t}+\Gamma(F^{-\varepsilon})_{t-}\geq F^{-\varepsilon}_{s}+\varepsilon.$$
Furthermore, by applying instead \eqref{eq2here}, at any time $\hat s\geq 0$ at which $F^{-\varepsilon}_{s+t}$ jumps upwards and any $z\leq \Delta F^{-\varepsilon}_{\hat s},$
$$\Gamma(F^{-\varepsilon}_{\cdot\wedge (t+\hat s)-}+z\mathbbm{1}_{\{\cdot\geq \hat s+t\}})_{s+t}\geq F^{-\varepsilon}_{s-}+\varepsilon+z.$$
Therefore, the functions $F^{-\varepsilon}$ constructed in this manner also satisfy the hypotheses \hyperlink{5}{(5)} for $a=0$ and $b=t+2\beta$.

We have thus shown that functions $F^{-\varepsilon}$ can be constructed which satisfy the hypotheses \hyperlink{1}{(1)}-\hyperlink{5}{(5)} on $F^{-\varepsilon}$, for $a=0$ and $b=t+2\beta$. The time $t+2\beta$ is at least $\beta$ greater than the previous time for which the solution was constructed. This argument can therefore be iterated over the finitely many blow-ups to establish the result of the current proposition for $b=T$. 

The argument for $F^{\varepsilon}$ is analogous. We extend $F^\epsilon$ past a time $t$ by considering the behaviour of the solution to the McKean-Vlasov equation \eqref{mv} with initial data $\tilde V(t,x+h)$, rather than $\tilde V(t,x-h)$ as was considered for $F^{-\epsilon}$, then applying Proposition~\ref{ctsblowup} again.
\end{proof}
\subsection{Global stability of physical solutions}

Applying Proposition \ref{propprop2}, we can establish the result of Theorem \ref{maintheorem}. Recall that $\Lambda^{g'}$ is the solution to the McKean-Vlasov equation \eqref{mv} with initial data $g'$.
\begin{theorem}
    \label{maintheoremintext}
    Suppose that conditions \hyperlink{C1}{(C1)} and \hyperlink{C2}{(C2)} hold. Then, for all $T\geq 0$ and $\delta>0$, there exist constants $\tilde C_T$ and $C_{\delta,T}$ such that for any $G'\in \mathcal{M}^C_+(\mathbb{R}^+)$ with density $g'$, and any solution $\Lambda^{g'}$ to the McKean-Vlasov equation \eqref{mv} with initial data $g'$,
    \begin{align*}\int_0^T|\Lambda_s-\Lambda^{g'}_s|\textrm{d}s&\leq \tilde C_Td_L(g,g'),\\
    \sup_{\{s\leq T\,:\, d(s,J)>\delta\}}|\Lambda_s-\Lambda_s^{g'}|&\leq C_{\delta,T} d_L(g,g'). \end{align*}
    If also condition \hyperlink{C3}{(C3)} holds, there exists a constant $ C_T$ such that for any $G'\in \mathcal{M}^C_+(\mathbb{R}^+)$ with density $g'$, and any solution $\Lambda^{g'}$ to the McKean-Vlasov equation \eqref{mv} with initial data $g'$,
    $$D_{L,T}(\Lambda,\Lambda^{g'})\leq C_Td_L(g,g').$$
\end{theorem}
\begin{proof}
    We write $\Gamma^g$ for the operator $\Gamma$ defined with the initial data $g$. By the definition of the L\'evy-Prokhorov distance, and since $g$ and $g'$ are bounded above by $C$, for any function $f$, 
    \begin{align*}
    |\Gamma^{g'}(f)_t-\Gamma^g(f)_t|&=\left|\mathbb{E}\left(\int_0^{\sup_{s\leq t}(B_s+f_s)}(g'-g)(x)\textrm{d}x\right)\right|\leq (C+1)d_{L}(g,g').
    \end{align*}

    From Proposition \ref{propprop2} and the above bound, there exist constants $\tilde C_T$ and $C_{\delta,T}$ such that for all sufficiently small values of $d_{L}(g,g')$, we can find functions $\tilde F\leq \Lambda\leq F$ which satisfy the bounds 
    \begin{align*}&\int_0^T|F_s-\tilde F_s|\textrm{d}s\leq \tilde C_Td_L(g,g'),\quad \sup_{\{s\leq T\,:\, d(s,J)>\delta\}}|F_s-\tilde F_s|\leq C_{\delta,T} d_L(g,g'),
    \\&\inf_{t\leq T}(F_t-\Gamma^{g'}(F)_t)>0 \textrm{ and }\inf_{t\leq T}\inf_{x\leq \Delta \tilde F_{t}}(\Gamma^{g'}(\tilde F_{\cdot \wedge t-}+x\mathbbm{1}_{\{\cdot\geq t\}})_{t}-\tilde  F_{\cdot \wedge t-}-x)>0.\end{align*}
    By Proposition \ref{monotonicity}, the final three conditions on the functions $\tilde F$ and $F$ imply that $\tilde F_t\leq \Lambda^{g'}\leq F_t$ for all $t\leq T$. Therefore, $|\Lambda^{g'}-\Lambda_t|\leq |F_t-\tilde F_t|.$ Substituting this into the first and second bounds on $\tilde F$ and $F$, we conclude that $\Lambda^{g'}$ satisfies the conclusion of the first part of Theorem \ref{maintheorem}. This holds for all $d_{L}(g,g')$ sufficiently small, hence holds for all $g'$ by increasing the constants.

    The second part follows by applying the result of Proposition \ref{propprop} to improve the bounds upon the functions $F$ and $\tilde F$. This result can be used since condition \hyperlink{C3}{(C3)} is assumed.
\end{proof}
\section{Convergence rates of numerical approximations}
In this section, we apply the results of Propositions \ref{propprop} and \ref{propprop2} in order to control the convergence rate of two approximations to the supercooled Stefan problem. The results given in this section follow by noting that the numerical schemes are perturbations of the supercooled Stefan problem \eqref{pde}, then applying our previous stability results.

\subsection{Interacting particle approximation}
\label{particle}
 We first investigate a particle approximation to the supercooled Stefan problem, which is studied in \cite{blore2025particlesystemssupercooledstefan}. This is described by the following set of equations:
\begin{align}
 &X_t^{i,N} = X_{0-}^{i,N}+B_t^{i,N}-\Lambda^N_{t},\nonumber \\
&{} \tau_{i}^N=\inf \left\{t \geq 0: X_t^{i,N}\leq 0\right\},
\label{aligned:Particlealphanocentre} \nonumber\\
&\Lambda^N_t  =\frac{1}{N}\sum_{i=1}^{I^N} \mathbbm{1}_{\left\{ \tau_{i}^N\leq t\right\}}{}_{,}\\
&\Delta \Lambda^N_t=\frac{1}{N}\inf\left\{k\in\mathbb{N}:\rho^N_{t-}\left(\left[0,\frac{k}{N}\right]\right)\leq \frac{k}{N}\right\}_{,}\nonumber\\
&\rho^N_{t-}=\frac{1}{N}\sum_{i=1}^\infty \delta_{X_{t-}^{i,N}}\mathbbm{1}_{\{t\leq \tau_{i}^N\}}\nonumber.
\end{align}
The initial points $(X_0^{i,N})_{i\leq I^N}$ are the points of a Poisson point process of intensity $Ng$, while the collection $(B^{i,N})_{i \in \mathbb{N}}$ consists of independent Brownian motions, which are independent of the collection $(X_0^{i,N})_{i\leq I^N}$. In \cite{blore2025particlesystemssupercooledstefan}, it is shown that when $\Lambda'$ remains bounded, $\Lambda^N$ converges to $\Lambda$ with deviations of size $N^{-1/2}$. Our stability results allow us to extend this bound to allow for blow-ups in $\Lambda'$.

We apply the results of Proposition \ref{propprop} and Proposition \ref{propprop2} to control the deviation between the particle approximation and the limit free boundary.
%Ordering is incorrect here.
\begin{theorem}
\label{mainlobster}
Suppose that conditions \hyperlink{C1}{(C1)} and \hyperlink{C2}{(C2)} hold, and let $T\geq 0$. Then, there exists $C_T>0$ such that for all $x>0$ and for sufficiently large $N$,
$$\mathbb{P}\left(\sqrt{N}\int_0^T|\Lambda^N_s-\Lambda_s|ds>x\right)\leq 4e^{-C_T\frac{x^2}{1+x/\sqrt{N}}}.$$
 Furthermore, for any $\delta>0$, there exists $C_{T,\delta}>0$ such that for any $x>0$, for $N$ sufficiently large,
     $$\mathbb{P}\left(\sqrt{N}\sup_{\{s\leq T\,:\,d(s,J)>\delta\}}|\Lambda^N_s-\Lambda_s|>x\right)\leq 4e^{-C_{T,\delta}\frac{x^2}{1+x/\sqrt{N}}}.$$
If condition \hyperlink{C3}{(C3)} also holds, then there exists $\tilde C_T>0$ such that for any $x>0$, for sufficiently large $N$, $$\mathbb{P}(\sqrt{N}D_{L,T}(\Lambda_{},\Lambda^N_{})>x)\leq 4e^{-C_T\frac{x^2}{1+x/\sqrt{N}}}.$$
\end{theorem}
\begin{proof}[Proof of Theorem \ref{mainlobster}]

We prove the final part of the theorem. The first two results follow by analogous arguments, replacing the functions given by Proposition \ref{propprop} with the functions given by Proposition \ref{propprop2}. 

Fix $x>0$. By the result of Proposition \ref{propprop}, for all sufficiently large $N$, there exists $C_T'>0$ and a c\'adl\'ag function $F^{x/\sqrt{N}}$ such that $D_{L,T}(\Lambda_{},F^{\frac{x}{\sqrt{N}}}_{})\leq C_T'\frac{x}{\sqrt{N}}$ and for all $t\leq T$, $$\Gamma(F^{\frac{x}{\sqrt{N}}})_t\leq F^{\frac{x}{\sqrt{N}}}_t-\frac{x}{\sqrt{N}}.$$

By arguing analogously to \cite[Section 4.1]{blore2025particlesystemssupercooledstefan}, replacing the function $\Lambda+C/\sqrt{N}$ used therein by $F^{\frac{x}{\sqrt{N}}}$, we can determine that there exists $C_T$ such that for all sufficiently large $N$, $$\mathbb{P}\left(\Lambda^N_t\leq F_t^{\frac{x}{\sqrt{N}}} \quad \forall t\leq T\right)\geq 1- 2e^{-C_T\frac{x^2}{1+x/\sqrt{N}}}.$$

Using the second part of Proposition \ref{propprop} and arguing as in the upper bound, we can also show that for all $N$ sufficiently large, there exist c\'adl\'ag functions $F^{-x/\sqrt{N}}$ such that $D_{L,T}( \Lambda_{},F^{-\frac{x}{\sqrt{N}}}_{})\leq C_T'\frac{x}{\sqrt{N}}$ and such that for all $x>0$, and for sufficiently large $N$, $$\mathbb{P}\left(\Lambda^N_t\geq F_t^{-\frac{x}{\sqrt{N}}} \quad \forall t\leq T\right)\geq 1- 2e^{-C_T\frac{x^2}{1+x/\sqrt{N}}}.$$

By the definition of $D_{L,T}$, there then exist constants $C_T,\tilde C_T>0$ such that for all $x>0$, and for sufficiently large $N$,
\begin{align*}\mathbb{P}(\sqrt{N}D_{L,T}(\Lambda_{},\Lambda^N_{})>x) &\leq \mathbb{P}(\exists t\leq T:\Lambda^N_t\leq F^{-\frac{x}{C_T'\sqrt{N}}}_t \textrm{ or }\Lambda_t^N\geq F^{\frac{x}{C_T'\sqrt{N}}}_t ) \\&\leq 4e^{-C_T\frac{x^2}{1+x/\sqrt{N}}}.
\end{align*}
\end{proof}

\subsection{Time-discretisation scheme}
\label{numericsec}
The second approximation scheme we study is a time-stepping approximation introduced in \cite{crs}. In this approximation, the Brownian motion in \eqref{mv} is replaced by a piecewise approximation, with a time step $h$. The approximation $\Lambda^h$ is the unique solution to the following McKean-Vlasov equation:
\begin{align}
    X_t^h &=X_{0-}+B_{h\lfloor t/h\rfloor }-\Lambda_t^h,\nonumber\\
    \tau^h &=\inf\{t\geq0:X^h_t\leq 0\},\label{mvh}\\
    \Lambda_t^h &=\alpha\mathbb{P}(\tau^h\leq t),\nonumber\\
    \Delta\Lambda_t^h&=\inf\{x>0:\alpha \mathbb{P}(X_{t-}^h+\Delta B_{h\lfloor t/h\rfloor }\in (-\infty, x],\tau^h\geq t)<x\}.\nonumber
\end{align}
It was shown in \cite[Theorem 3.15]{crs} that when no blow-up in $\Lambda'$ occurs, $\Lambda^h$ differs from $\Lambda$ by at most  $C_T\sqrt{h}(1+|\log(h)|)$. Again, we extend this bound to allow for blow-up.
\begin{theorem}
\label{numeric}
Suppose that conditions \hyperlink{C1}{(C1)} and \hyperlink{C2}{(C2)} hold, and let $T\geq 0$. Then, there exists $C_T$ such that 
$$\int_0^T|\Lambda^h_s-\Lambda_s|ds\leq C_T\sqrt{h}(1+|\log(h)|).$$
Furthermore, for any $\delta>0$, there exists $C_{T,\delta}>0$ such that $$\sup_{\{s\leq T\,: \,d(s,J)>\delta\}}|\Lambda^h_s-\Lambda_s|\leq C_{T,\delta}\sqrt{h}(1+|\log(h)|).$$

If condition \hyperlink{C3}{(C3)} also holds, there exists $\tilde C_T$ such that  $$D_{L,T}(\Lambda_{},\Lambda^h_{})\leq C_T\sqrt{h}(1+|\log(h)|).$$
\end{theorem}
In order to prove this theorem, we first define an operator $\Gamma_h$ for which $\Lambda^h$ is the minimal fixed point. We define this operator differently to the operator defined \cite{crs}, in order to more conveniently apply the results of Section \ref{newsection}.

We define $\Gamma_h:\tilde D^{\alpha}\rightarrow \tilde D^{\alpha}$ via
\begin{align*}
    &X^h_t(f)=X_{0-}+B_{h\lfloor t/h\rfloor }-f_t,\\
    &\tau_h(f)=\inf\{t:X_t^h(f)\leq 0\},\\
    &\Gamma_h(f)_t:=\alpha \mathbb{P}(\tau_h(f)\leq t).
\end{align*}
The random variables $X_{0-}$ and $B$ are identical to those used in the definition of the operator $\Gamma$.
 This operator is monotone and when viewed as acting on the subspace of non-decreasing functions possesses a minimal fixed point in this space, by Tarski's theorem. Any solution $\Lambda^h$ to \eqref{mvh} must in fact be this minimal fixed point. Indeed, any solution to \eqref{mvh} must be a fixed point of $\Gamma_h$. Furthermore, $\Lambda^h$ is clearly non-decreasing, and by the physical jump condition can only move at times $ih$ for $i\in\mathbb{N}$ and must jump by the minimal possible amount at such time. By considering each time step, it is then clear that any physical solution agrees with the minimal solution at all $ih$ for $i\in \mathbb{N}$. 

It is simple to observe that $\Lambda^h\leq \Lambda$ by applying $\Gamma_h$ to $\Lambda_{h\lfloor t/h\rfloor}$. Thus, we will only need to establish a lower bound on $\Lambda^h.$ We begin by an equivalent result to Proposition \ref{monotonicity}.
\begin{lemma}
\label{controllemma2}
    Let $f$ be a c\'adl\'ag function. Suppose that there exists $\eta>0$ such that
    $\Gamma_h(f)_t\geq f_t+\eta$ for all $t\leq T$ and that at any time $t$ at whixh $f$ jumps upwards, $\Gamma_h(f_{\cdot\wedge t-}+x1_{\cdot\geq t})_t\geq f_{t-}+x$ for all $x\leq \Delta f_t$. Then, $\Lambda^h_s\geq f_s$ for all $s\leq T$. 
\end{lemma}
This follows by analogous arguments to those in the proof of Proposition \ref{monotonicity}.

To apply the results of Section \ref{newsection}, we show that $\Gamma_h$ is close to $\Gamma$.
 \begin{lemma}
 \label{bdlemmma}
    Suppose that $X_{0-}$ has a bounded density. Then, there exists $C_T>0$ such that
     $$\sup_{l\in \tilde D^\alpha}\sup_{t\leq T}|\Gamma_{h}(l)_t-\Gamma(l)_{t }|\leq C_T\sqrt{h}(1+|\log(h)|).$$
 \end{lemma}

\begin{proof}
For all $t\leq T$, we compute
    \begin{align*}
        |\Gamma(f)_t-\Gamma_h(f)_t|&=\left|\mathbb{E}\left(\int_{\sup_{s\leq t}(B_{h\lfloor s/h\rfloor }+f_s)}^{\sup_{s\leq t}(B_{s}+f_s )}g(x)\textrm{d}x\right)\right|,\\
        &\leq ||g||_\infty\mathbb{E}\left(\sup_{i \in \mathbb{N}, i\leq (T/h+1)}\sup_{s\leq h}|B_{s+ih}-B_{ih}|\right),\\
        &\leq C_T\sqrt{h}(1+|\log(h)|).
    \end{align*}
\end{proof}

We can now apply the results from Section \ref{newsection} to prove Theorem \ref{numeric}.
\begin{proof}[Proof of Theorem \ref{numeric}]
We prove the final part of the theorem. The first two parts follow by  replacing the functions constructed in Proposition \ref{propprop} in the following argument with those constructed in Proposition \ref{propprop2}.

    By Proposition \ref{propprop}, there exists $C_T'>0$ such that for all sufficiently small $\varepsilon>0$, there exists a function $F^\varepsilon$ which satisfies $D_{L,T}(\Lambda_{},F^{-\varepsilon}_{})\leq C_T'\varepsilon$, $\Gamma(F^{-\varepsilon})_{t}\geq F^{-\varepsilon}_{t}+\varepsilon$ for all $t\leq T$ and
    $\Gamma(F^{-\varepsilon}_{\cdot-}+x\mathbbm{1}_{\{\cdot\geq t\}})_t\geq F_{t-}^{-\varepsilon}+x+\varepsilon$ for all $x\leq \Delta F^{-\varepsilon}_t$ at any time $t$ at which $F^{-\varepsilon}$ jumps upwards. By Lemma \ref{bdlemmma}, taking $\varepsilon= -2C_T\sqrt{h}\log(h)$, $F^{-\varepsilon}$ satisfies the conditions of Lemma \ref{controllemma2}. Therefore, $F^{-\varepsilon}\leq \Lambda^h\leq \Lambda$. Since $D_{L,T}(F^{-\varepsilon}_{},\Lambda)\leq 2C_TC_T'(1+|\log(h)|)\sqrt{h}$, the result of the current theorem for all sufficiently small $h$ follows by the definition of $D_{L,T}$. The result extends to all $h$ by increasing the value of the constants.
\end{proof}
\section*{Funding}

This publication is based on work supported by the EPSRC Centre for Doctoral
Training in Mathematics of Random Systems: Analysis, Modelling and Simulation (EP/S023925/1).
For the purpose of open access, the authors have applied a CC BY public
copyright licence to any author accepted manuscript arising from this
submission.

\bibliography{bible}
\bibliographystyle{siam}
\appendix
\section{Monotonicity property}
\label{monotonicityproofsec}
\begin{proof}[Proof of Proposition \ref{monotonicity}]
\underline{Step 1}:
\bigskip\\
%Remove non-decreasing
Suppose that %$f$ is non-decreasing and 
$\inf_{t\leq T}(f_t-\Gamma(f)_t)=\varepsilon>0$. Set $t^*=\inf\{s\leq T:f_s<\Lambda_s\}$, with the convention that this is infinity when the set is empty.
    
    We first suppose that $t^*\leq T$ and $f_{t^*}<\Lambda_{t^*}$. We then also suppose that $f_{t^*}\geq f_{t^*-}$. In this case, $\Lambda_{t^*}$ must jump upwards to a value greater than $f_{t^*}$ Since $\Gamma$ is a monotone operator and since $f_t\geq \Lambda_t$ for $t<t^*$, 
    \begin{align*}\Gamma(f)_{t^*}&\geq \Gamma(\Lambda_{\cdot\wedge t^*-}+(f_{t^*}-\Lambda_{t^*-})\mathbbm{1}_{\{\cdot\geq t^*\}})_{t^*}\\
    &=\Lambda_{t^*-}+\int_0^{f_{t^*}-\Lambda_{t^*-}}\tilde V(t^*-,y)\textrm{d}y,\\
    &\geq f_{t^*}.\end{align*}
The final inequality follows by the physical jump condition on $\Lambda$. This contradicts the condition that $$\inf_{t\leq T}(f_t-\Gamma(f)_t)=\varepsilon>0.$$

    Suppose instead that $f_{t^*}<\Lambda_{t^*}$ and also that $f_{t^*}<f_{t^*-}$. Then, at the time $t^*$,
    $f_{t^*}\geq \Gamma(f)_{t^*}+\varepsilon=\Gamma(f)_{t^*-}+\varepsilon\geq \Lambda_{t^*-}+\varepsilon$, since $f_t\geq \Lambda_t$ for $t<t^*$, and since $\Gamma$ is a monotone operator. Furthermore, since $\Lambda_{t^*-}+\epsilon\leq f_{t^*}$ and $\Lambda_{t}\leq f_{t}$ for $t<t^*$, $$\Gamma(\Lambda_{.\wedge t^*-}+(f_{t^*}-\Lambda_{t^*-})\mathbbm{1}_{\{\cdot\geq t^*\}})_{t^*}\leq \Gamma(f)_{t^*}\leq f_{t^*}-\varepsilon.$$ However, since we assumed that $\Lambda_{t^*}\geq f_{t^*}$, by the physical jump condition, 
    \begin{align*}
        \Gamma(\Lambda_{.\wedge t^*-}+(f_{t^*}-\Lambda_{t^*-})\mathbbm{1}_{\{\cdot\geq t^*\}})_{t^*}
        &=\Lambda_{t^*-}+\int_0^{f_{t^*}-\Lambda_{t^*-}}\tilde V(t^*-,y)\textrm{d}y,\geq f_{t^*}.
    \end{align*}
    This is not possible.

Suppose instead that $t^*<T$ and $\Lambda_{t^*}=f_{t^*}$. For any $s>0$ sufficiently small, by the right continuity of $\Lambda$,
$$\Lambda_{t^*+s}\leq \Lambda_{t^*}+\varepsilon/2=\Gamma(\Lambda)_{t^*}+\varepsilon/2.$$
Since $\Lambda_t\leq f_t$ for $t\leq t^*$, and since $\Gamma$ is a monotone operator,
$\Lambda_{t^*+s}\leq \Gamma(f)_{t^*}+\varepsilon/2.$ 
Since $\Gamma(f)_{\cdot}$ is non-decreasing, $\Gamma(f)_{t^*}\leq \Gamma(f)_{t^*+s}\leq f_{t+s}-\epsilon$. Therefore, $\Lambda_{t^*+s}\leq f_{t^*+s}-\epsilon/2$ for all sufficiently small $s$, contradicting the definition of $t^*$.

Since neither possibility for $t^*\leq T$ can occur, $f_t\geq \Lambda_t$ for all $t\leq T$.
\bigskip\\
\underline{Step 2:}
\bigskip\\
 Suppose instead that $$\inf_{t\leq T}\inf_{x\leq \Delta f_t}(\Gamma(f_{\cdot \wedge t-}+x\mathbbm{1}_{\{\cdot\geq t\}})_t-f_{t-}-x)=\varepsilon>0.$$ Set $t^*=\inf\{s\leq T:f_s>\Lambda_s\}$, with the convention that this is infinity when the set is empty. 

 Suppose that $t^*\leq T$ is such that $f_{t^*}>\Lambda_{t^*}$. Since $\Gamma$ is a monotone operator, since $f_t\leq \Lambda_t$ for $t<t^*$, and by the assumption on $\Gamma(f_{\cdot \wedge t-}+x\mathbbm{1}_{\{\cdot\geq t\}})_t-f_{t-}-x$,
 \begin{align*}
    \Lambda_{t^*}+\varepsilon\leq \Gamma(f_{\cdot\wedge t^*-}+(\Lambda_{t^*}-f_{t^*-})\mathbbm{1}_{\{\cdot\geq t^*\}})_{t^*}\leq \Gamma(\Lambda)_{t^*}=\Lambda_{t^*}.
 \end{align*}
 This is clearly not possible. 
 
 Suppose instead that $t^*<T$ and $f_{t^*}=\Lambda_{t^*}$. Then, for all sufficiently small $s>0$, since $f$ is right continuous,
 $$f_{t^*+s}\leq f_{t^*}+\varepsilon/2\leq \Gamma(f)_{t^*}-\varepsilon/2.$$
    Since $\Gamma$ is monotone and since $f_t\leq \Lambda_t$ for $t\leq t^*$, this implies that
    $$f_{t^*+s}\leq \Lambda_{t^*}-\varepsilon/2\leq \Lambda_{t^*+s}-\varepsilon/2,$$
    for all sufficiently small $s>0$, contradicting the definition of $t^*$. 

Since neither of the above possibilities can occur, $\Lambda_t\geq f_t$ for all $t\leq T$.
    \end{proof}

\begin{remark}
    In \cite{Dembo_2019}, a discrete version of this problem is studied. In \cite[Proposition 2.1]{Dembo_2019} it is claimed that for the discrete problem, if $f$ is increasing and $\inf_{t\leq T}(\Gamma(f)_t-f_t)>0$, then $f_t\leq \Lambda_t$ for all $t\leq T$. This is untrue, and the extra condition given in Proposition \ref{monotonicity} is necessary in our setting and in the discrete setting. Indeed, consider $g(x)=4\mathbbm{1}_{[1,2]}(x)$. Setting $f_t=2$ yields that $\Gamma(f)_t=4\geq f_t$ for all time. However, any solution to the McKean-Vlasov equation \eqref{mv} must be continuous at the time zero, hence is not lower bounded by $f$. An equivalent discrete construction disproves the lower bound stated in \cite[Proposition 2.1]{Dembo_2019}.
\end{remark}
\section{Proofs deferred from Section \ref{regularaftersub}}
\label{appendixpostblowup}
\begin{proof}[Proof of Lemma \ref{smooth}]
    We write $$V^a(t,x)\textrm{d}x:=\mathbb{P}(X_t^a+\Lambda^a_t\in \textrm{d}x,\tau^a>t)$$
    where $a$ can take the value $\varepsilon$ or $-\varepsilon$. We use $\rho_t(y,x)$ to denote the Brownian motion transition function and $\Phi$ to denote the standard Gaussian CDF.
    By the conditions \hyperlink{A1}{(A1)} and \hyperlink{A2}{(A2)}, it is possible to choose $x^*$ and $\tilde C,C>0$ such that \begin{align*}V^a(t,y)&\leq \int_0^\infty \rho_t(x,y+a)\left((1-\tilde Cx^d)\mathbbm{1}_{x\leq x^*}+C\mathbbm{1}_{\{x> x^*\}}\right) \textrm{d}x\\
    &\leq \int_0^\infty \rho_t(x,y+a)\left(\mathbbm{1}_{x\leq x^*}+C\mathbbm{1}_{\{x> x^*\}}\right) \textrm{d}x\\
    &\leq \Phi\left(\frac{y+|a|}{\sqrt{t}}\right)+(C-1)_+ \Phi\left(\frac{y+|a|-x^*}{\sqrt{t}}\right).\end{align*} The first inequality follows by ignoring the effect of killing at the boundary, as in \cite{2}.

    A time $T_1$ may be chosen so that $\Lambda_t\leq x^*/6$. From the upper bound on $V^a$, a time $T_2\leq T_1$ and $\hat a>0$ may also be chosen so that for all $0<t\leq T_2$ and $|a|\leq \hat a$, $\sup_{y\leq x^*/2} V^a(t,y)<1$. From \cite[Theorem 1.2]{bakerperturb}, $\Lambda^a$ converges in the M1 topology to $\Lambda$. Thus, there exists $\hat a$ so that for all $|a|\leq \hat a$, $\Lambda_{T_2}^a\leq 2\Lambda_{T_2}\leq x^*/2$. Therefore, for $t\leq T_2$ and all sufficiently small $|a|$, $V^a(t,\Lambda_t^a)$ is strictly less than one. From the remark after Theorem 1.6 in \cite{munoz2026freeboundaryregularitywellposedness}, we observe that $\Lambda_t^a\in \mathcal{C^\infty}((0,T_2/2])$. We take $S$ in the result of this lemma to be $T_2/2$.

    Inspection of this proof reveals that the required bounds are that $V^a(t,x)\leq 1$ for $x\leq x^*$, and that $\Lambda_{T_2}^a\leq x^*/2$. Therefore this result extends to any setting in which these bounds still hold.
\end{proof}
\begin{proof}[Proof of Lemma \ref{bdsmooth}]
    Let $S$ be as in Lemma \ref{smooth} and $\hat a$ be as computed in the proof of Lemma \ref{smooth}. From the same upper bound on the density as in the proof of Lemma \ref{smooth}, and the same bound on $\Lambda^a$, it is possible to choose $0<B<1$ and $C,H\geq 0$ such that $V^a(t,\Lambda_t^a+x)\leq (B+Hx)\wedge C$ for all $\delta/2\leq t\leq S$ and over $|a|\leq \hat a$. Since $(B+Hx)\wedge C$ is continuous and strictly less than one near zero, there exists some $\tilde T>0$ such that a smooth solution to the supercooled Stefan problem with initial data $(B+Hx)\wedge C$ exists on $(0,\tilde T)$. This holds by analogous arguments to the proof of \cite[Proposition A.1]{blore2026particlesystemssupercooledstefan}. First, \cite[Theorem 1.6]{munoz2026freeboundaryregularitywellposedness} can be applied to determine that a classical solution exists on a small time interval for any initial data $(B+Hx)\wedge C\mathbbm{1}_{\{x\leq n\}}$. Then, using the machinery of \cite[Section 4]{https://doi.org/10.1002/mma.1670050107}, we can determine that the derivative of these solutions can be uniformly bounded over a positive time interval, hence establish the same for the limit process. We denote the solution to \eqref{pde} with initial data  $(B+Hx)\wedge C$ by $\hat V(s,x)$ and free boundary $\hat \Lambda_s$. It holds that $\hat \Lambda_s'$ is bounded by some constant $\hat C$ on $[\tilde T/10, \tilde T/2]$.
    
    Fix an arbitrary $a$ with $|a|\leq \hat a$ and an arbitrary $t\in [\delta/2,T]$. We shall show that $( \Lambda^a)'_{t+s}\leq \hat \Lambda_s'$ for all $0<s<\tilde T$. In particular, this will mean that $(\Lambda^a)'_{s}$ will be bounded by $\hat C$ on $[t+\tilde T/10,t+\tilde T/2].$ This argument can be repeated for all $t\in [\delta/2,S]$, yielding a bound on $(\Lambda^a)'_t$ for all $t \in[\delta,T]$. Since $a$ was arbitrary, this proves the upper bound given in this lemma. Furthermore, the constants $B,H,C$ depend only on the upper bound on the density computed in the proof of Lemma \ref{smooth}, hence depend only on the value of $x^*$, the choice of $S$, and the upper bound $C=||g||_\infty$. Thus $\hat C$ depends only on $x^*$, $\delta$, $S$ and $C$. 

    To show the claimed bound, we first note that $\hat V(t,x)$ is monotone increasing in $x$ for all $t\in[0,\tilde T)$. This follows by applying the maximum principle to $\partial_x\hat V$. Further, recall from Lemma \ref{smooth} that $\Lambda^a$ is smooth on $[\delta/2,S]$, hence has a finite supremum over this interval. From analogous arguments to \cite[Lemma 5.4]{munoz2026freeboundaryregularitywellposedness}, it then holds that there is some small $\hat s$ such that  $\hat \Lambda_s'\geq \sup_{l\in[\delta /2,T]}(\Lambda^a)'_l$ for all $s\leq \hat s$. 

    Let $\tau$ be the first time that $\hat \Lambda'_s=(\Lambda^a)'_{t+s}$. To prove the claim, we will show that $\tau\geq \tilde T\wedge (S-t)$. Up to the time $\tau\wedge \tilde T\wedge (S-t)$, $W^a(s,x)=\hat V(s,x+\hat \Lambda_s)-V^a(t+s,x+\Lambda_{t+s}^a)$ solves the following PDE:
    \begin{align*}\partial_sW^a(s,x)&=\frac{1}{2}\partial_{xx}W^a(s,x)+(\Lambda^a)'_{t+s}\partial_xW^a(s,x)+(\hat \Lambda'_s-( \Lambda^a)'_{t+s})\partial_x\hat V(s,x+\hat \Lambda_s),\\
    &\geq \frac{1}{2}\partial_{xx}W^a(s,x)+(\Lambda^a)'_{t+s}\partial_xW(s,x),\quad x>0,\\
    W(s,0)&=0,\\
    W(0,x)&=(B+Hx)\wedge C-V^a(t,x)>0,\\
    \partial_xW(s,0)&=2(\hat \Lambda'_s-(\Lambda^a)'_{t+s}).
    \end{align*}

    The first inequality follows due to the monotonicity of $\hat V$. This means that up to the time $\tau$, $W^a(s,x)$ is greater than the solution to the following PDE: \begin{align*}\partial_sW(s,x)&=\frac{1}{2}\partial_{xx}W(s,x)+(\Lambda^a)'_{t+s}\partial_xW(s,x),\quad x>0,\\W(s,0)&=0.\end{align*} The solution is given by
    $$W(s,x)=\int_0^\infty \mathbb{P}\left(y+B_s-\Lambda_{s+t}^a+\Lambda_t^a\in \textrm{d}x,\inf_{l\leq s}y+B_s-\Lambda_{l+t}^a+\Lambda_t^a>0\right)W(0,y)dy.$$
   It follows that there is a strictly positive lower bound on $\partial_xW^a(\tau,0)$. This contradicts the definition of $\tau$. Therefore, no such $\tau<\tilde T$ can exist. This proves the claim.
\end{proof}

\begin{proof}[Proof of Lemma \ref{usesIto}]
We condition on the value of $\tau$. The proof follows from applying It\^o's formula, the optional stopping theorem, and Fubini's theorem, in same way as will be done in the proof of Lemma \ref{usesItoplus}.
\end{proof}
\begin{proof}[Proof of Corollary \ref{usesitocor}]
    The first bound follows by rearranging equation \eqref{quadraticbound} to obtain,
    $$\Lambda_t-\Lambda_t^{-\varepsilon}\leq \frac{\Lambda_t}{\tilde C-(\Lambda_t-\Lambda_t^{-\varepsilon})/2}\varepsilon.$$ By \cite[Theorem 1.2]{bakerperturb} and since $\Lambda_t$ is continuous on $[0,S]$, $\sup_{t\leq S}(\Lambda_t-\Lambda_t^{-\varepsilon})\rightarrow 0$ as $\varepsilon\downarrow 0$. Therefore the right-hand side of the above inequality is less than $2\varepsilon/\tilde C$, for sufficiently small $\varepsilon>0$, and all $t\leq S$.

    The second bound follows by using that $\Lambda_t\leq 1$ and rearranging \eqref{l1bound} to obtain,
    \begin{align*}\int_0^t(\Lambda_s-\Lambda_s^{-\varepsilon})\textrm{d}s&\leq \mathbb{E}((X_t^{-\varepsilon})^2|\tau\leq t,\tau^{-\varepsilon}>t)(\Lambda_t-\Lambda^{-\varepsilon}_t)+2\varepsilon.\end{align*}
    We upper bound $\Lambda_t-\Lambda_t^{-\varepsilon}$ by $2\varepsilon/\tilde C$ by the first part of this corollary. The result then follows if there exists a constant $\tilde C_S$ such that
    $\mathbb{E}((X_t^{-\varepsilon})^2|\tau\leq t,\tau^{-\varepsilon}>t)\leq \tilde C_S$ for all sufficiently small $\varepsilon>0$. 
    
     We define
    $$Z^\varepsilon_{l}:=\{\inf_{s\leq t-l}\left(\varepsilon+\Lambda_{l}-\Lambda_{l}^{-\varepsilon}+(B_{s+l}-B_{l})-(\Lambda^{-\varepsilon}_{s+l}-\Lambda_l^{-\varepsilon})\right)>0\},$$
    and upper bound 
    \begin{align*}
    \mathbb{E}((X_t^{-\varepsilon})^2|\tau\leq t,\tau^{-\varepsilon}>t)
    &=\frac{\int_0^t\mathbb{E}((\varepsilon+(B_t-B_l)+\Lambda_l-\Lambda_{t}^{-\varepsilon})^2_+\mathbbm{1}_{Z_l^\varepsilon})\textrm{d}\Lambda_l}{\int_0^t\mathbb{P}(Z_l^\varepsilon)\textrm{d}\Lambda_l},\\
    &\leq \frac{\int_0^t\mathbb{E}((1+\varepsilon+B_{t}-B_l)^2_+\mathbbm{1}_{Z_l^\varepsilon})\textrm{d}\Lambda_l}{\int_0^t\mathbb{P}(Z_l^\varepsilon)\textrm{d}\Lambda_l}.
    \end{align*}
    The result of this lemma then follows if we show that there exists $C_S$ such that
    $$\sup_{t\leq S}\sup_{l\leq t}\mathbb{E}((1+\varepsilon+B_{t+l}-B_l)^2_+|Z_l^\varepsilon)\leq C_S.$$

    We can increase the value of the conditional expectation by conditioning the Brownian motion to remain above a higher boundary than that specified by the set $Z_l^\varepsilon.$ Since $\sup_{0\leq s,t,\leq S}|\Lambda_t^{-\varepsilon}-\Lambda_s^{-\varepsilon}|\leq 1$, we therefore upper bound $\mathbb{E}((1+\varepsilon+B_{t+l}-B_l)_+^2|Z_l^\varepsilon)$, by conditioning instead on the event
    $$\{\inf_{\delta<s\leq t}\left(B_{s+l}-B_{l}\right)>1,\inf_{s\leq \delta}(B_{s+l}-B_l)>-\varepsilon/2\},$$
    for any $\delta>0$ such that $\varepsilon\geq 2(\Lambda^{-\varepsilon}_{(l+\delta)\wedge T}-\Lambda^{-\varepsilon}_{l})$. Such a bound holds for all $\delta$ sufficiently small, since $\Lambda^{-\varepsilon}$ is uniformly continuous on $[0,S]$. 
    
    Sending $\delta\downarrow 0$ and using the strong Markov property of the Brownian motion,
    \begin{align*}&\mathbb{E}((1+\varepsilon+B_{t}-B_l)_+^2|Z_l^\varepsilon)\\
    &\qquad \leq \limsup_{\delta\downarrow 0}\mathbb{E}((1+\varepsilon+B_{t}-B_l)_+^2|\inf_{\delta<s\leq t}\left(B_{s+l}-B_{l}\right)>1,\inf_{s\leq \delta}(B_{s+l}-B_l)>-\varepsilon/2),\\
    &\qquad \leq \mathbb{E}((2+\varepsilon+B_{t-l})^2|\inf_{s\leq S}B_s>0),\\
    &\qquad \leq \mathbb{E}((2+\varepsilon+B_{t-l})^2|\inf_{s>0}B_s>0).
    &\end{align*}
    The final expression can be uniformly bounded over $l\leq t\leq S$ by using that the Brownian motion conditioned on staying positive is a three-dimensional Bessel process, hence has a second moment that is uniformly bounded over a finite time interval.

\end{proof}
\begin{proof}[Proof of Lemma \ref{lemlem}]

From Lemma \ref{bdsmooth}, on the interval $[\delta/2,T]$, there exists $C_\delta$ such that $(\Lambda^{-\varepsilon})'_s\leq C_\delta$ for all sufficiently small $\varepsilon>0$. Fix $t\in [\delta, S]. $ We shall consider the behaviour of $\Lambda_s-\Lambda^{-\epsilon}_s$ for $s\in [\delta/2,t]$. 

Consider an arbitrary $t>\gamma>0$. We define an auxiliary process  $(\tilde \Lambda^{-\varepsilon}_{t-\gamma,s})_{s>0}$. This is defined as the solution to the McKean-Vlasov equation \eqref{mv} with initial data $V(t-\gamma,x-\varepsilon+\Lambda_{t-\gamma}^{-\varepsilon})$. We claim that this density is smaller than $\tilde V^{-\varepsilon}(t-\gamma,x)$ everywhere, hence $\Lambda^{-\varepsilon}_{t-\gamma+s}-\Lambda^{-\varepsilon}_{t-\gamma}$ is greater than $\tilde \Lambda^{-\varepsilon}_{t-\gamma,s}$. The claimed bound on the density follows as $\Lambda^{-\varepsilon}$ is less than $\Lambda$, therefore,
\begin{align*}V^{-\varepsilon}(t-\gamma,x)&=\mathbb{P}(X_0+\varepsilon+B_{t-\gamma}\in \textrm{d}x,\inf_{s\leq t-\gamma}(X_0+\varepsilon+B_{s}-\Lambda_s^{-\varepsilon})>0)\\
&\geq \mathbb{P}(X_0+\varepsilon+B_{t-\gamma}\in \textrm{d}x,\inf_{s\leq t-\gamma}(X_0+B_s-\Lambda_s)>0)\\
&=V(t-\gamma,x-\varepsilon).\end{align*}

The lower bound $\tilde \Lambda^{-\varepsilon}_{t-\gamma,s}$ satisfies:  $$\tilde \Lambda^{-\varepsilon}_{t-\gamma,s}=\mathbb{E}\left(\int_0^{\sup_{l\leq s}(B_l+\tilde \Lambda^{-\varepsilon}_{t-\gamma,l}-(\varepsilon+\Lambda_{t-\gamma}-\Lambda^{-\varepsilon}_{t-\gamma}))_+}\tilde V(t-\gamma,x)\textrm{d}x\right).$$
Therefore,
\begin{align}
\Lambda_{t-\gamma+s}-\Lambda_{t-\gamma}-(\tilde \Lambda^{-\varepsilon}_{t-\gamma,s})&=\mathbb{E}\left(\int_{\sup_{l\leq a}(B_l+\tilde \Lambda^{-\varepsilon}_{t-\gamma,s}-(\varepsilon-\Lambda_{t-\gamma}+\Lambda^{-\varepsilon}_{t-\gamma}))+}^{\sup_{l\leq a}(B_l+\Lambda_{t-\gamma+s}-\Lambda_{t-\gamma})}\tilde V(t-\gamma,x)\textrm{d}x\right)\label{eqgammalambda}\\&\leq \mathbb{E}\left(\sup_{x\leq \sup_{l\leq \gamma}(B_l+\Lambda_{t}-\Lambda^{}_{t-\gamma})}\tilde V(t-\gamma,x)\right)\nonumber\\
&\quad \quad\quad  \times \left((\varepsilon+(\Lambda_{t-\gamma}-\Lambda^{-\varepsilon}_{t-\gamma}))+\sup_{l\leq s}(\Lambda_{l+t-\gamma}-\Lambda_{t-\gamma}-\tilde \Lambda^{-\varepsilon}_{t-\gamma,s})\right).\nonumber 
\end{align}
Since $\Lambda$ is smooth on $[\delta/3,S]$, it is possible to choose $\beta<\delta/2$, dependent only on $\delta$ and $S$, such that 
$$\sup_{s\in [\delta/2,S]}\mathbb{E}\left(\sup_{x\leq \sup_{s\leq \beta}B_s+C_{\delta/2,S}\beta}\tilde V(s,x)\right)\leq 1/2.$$ 
For such a choice of $\beta$, and for any $\gamma \leq \beta$, substituting this bound into \eqref{eqgammalambda}, and arguing analogously to \cite[Theorem 2.2]{5}, we may determine that $\sup_{t-\gamma \leq s\leq t}(\Lambda_s-\Lambda_s^{-\varepsilon})\leq 2(\varepsilon+\Lambda_{t-\gamma}-\Lambda_{t-\gamma}^{-\varepsilon})$ Therefore, for all $\gamma\leq \beta$, $$\epsilon +\Lambda_t-\Lambda_{t}^{-\epsilon}\leq 3 (\epsilon+ \Lambda_{t-\gamma}-\Lambda_{t-\gamma}^{-\epsilon}).$$

By the strong Markov property of Brownian motion, we determine that for $s\geq t-\beta$, 
\begin{align*}
    &\mathbb{E}(X_t^{-\epsilon}\mathbbm{1}_{\tau^{-\epsilon}\geq t}|\tau=s)\geq \mathbb{E}((\epsilon+\Lambda_s+B_{t-s}-\Lambda_t^{-\epsilon})\mathbbm{1}_{\{\inf_{l\leq t-s}\epsilon+\Lambda_s-\Lambda_s^{-\epsilon}+B_{l}-(\Lambda_{s+l}^{-\epsilon}-\Lambda_s^{-\epsilon})\geq 0\}}).\end{align*}
Using that $(\Lambda^{-\epsilon})'\leq C_\delta$ and the previously computed bound on $\epsilon+ \Lambda_{t-\gamma}-\Lambda_{t-\gamma}^{-\epsilon}$, this is further lower bounded by
    \begin{align*}&\mathbb{E}\left(\left(\frac{1}{3}(\epsilon+\Lambda_t-\Lambda_t^{-\epsilon})+B_{t-s}-C_\delta(t-s)\right) \mathbbm{1}_{\{\inf_{l\leq t-s}(\frac{1}{3}(\epsilon+\Lambda_t-\Lambda_t^{-\epsilon})+B_{l}-C_\delta l)\geq 0\}}\right).\end{align*}
    By the optional stopping theorem, this is equal to $$
\frac{1}{3}(\epsilon+\Lambda_t-\Lambda_t^{-\epsilon})-C_\delta\int_0^{t-s}\mathbb{P}\left(\inf_{l\leq r}\left(\frac{1}{3}(\epsilon+\Lambda_t-\Lambda_t^{-\epsilon})+B_{l}-C_\delta l)\right)>0\right)\textrm{d}l,$$
which is further lower bounded by $\frac{1}{3}(\epsilon+\Lambda_t-\Lambda_t^{-\epsilon})\left(1-C_\delta\sqrt{\beta}\right).$ Therefore, further decreasing $\beta$, 
$\mathbb{E}(X_t^{-\epsilon}\mathbbm{1}_{\tau^{-\epsilon}\geq t}|\tau=s)\geq \frac{1}{4}(\epsilon+\Lambda_t-\Lambda_t^{-\epsilon})$ for all $s\geq t-\beta$. This may be rearranged to obtain,
$$\mathbb{E}(X_t^{-\epsilon}|\tau^{-\epsilon}> t,\tau\leq t)\geq \frac{(\epsilon+\Lambda_t-\Lambda_t^{-\epsilon})}{4(\Lambda_t-\Lambda_t^{-\epsilon})}(\Lambda_t-\Lambda_{t-\beta}).$$

We compute that for $t-\beta\geq \delta$, there is a constant $C(\beta)$ such that
\begin{align*}\Lambda_t-\Lambda_{t-\beta}&\geq \int_0^\infty\mathbb{P}\left(x\leq \sup_{s\leq \beta }B_s\right)\tilde V(t-\beta,x)\textrm{d}x\\
&\geq C(\beta) \inf_{\delta \leq t\leq T}\mathbb{P}(X_{0-}+B_t\leq 1+2\alpha,\tau>t),\\
&\geq C(\beta) \mathbb{P}(\{\forall \delta\leq s\leq T, \,\alpha \leq X_{0-}+B_s\leq 1+2\alpha\} \cap  \{\tau>\delta\}).
\end{align*}
This lower bound is positive, since $\mathbb{P}(\tau>\delta)>0$ and the interval $[\alpha,1+2\alpha]$ is of positive size. Therefore we identify that there is a constant $\tilde C(\delta)$ such that,
$$\mathbb{E}(X_t^{-\epsilon}|\tau^{-\epsilon}> t,\tau\leq t)\geq \frac{\tilde C(\delta)(\epsilon+\Lambda_t-\Lambda_t^{-\epsilon})}{4(\Lambda_t-\Lambda_t^{-\epsilon})}\geq \tilde C(\delta)/4.$$
This proves the result of the current lemma.

A lower bound on the size of increments can also be determined for $\Lambda_t^\epsilon$:
\begin{align*}\Lambda^\epsilon_t-\Lambda^\epsilon_{t-\beta}&\geq \int_0^\infty \mathbb{P}\left(x\leq \sup_{s\leq \beta }B_s\right)\tilde V^\epsilon(t-\beta,x)\textrm{d}x\\
&\geq C_\beta \inf_{\delta \leq t\leq T}\mathbb{P}(X_{0-}+B_t\leq 1+2\alpha,\tau^\epsilon>t),\\
&\geq C_\beta \mathbb{P}(\{\forall \delta\leq s\leq T, \,2\alpha \leq X_{0-}+B_s\leq 1+2\alpha\} \cap  \{\tau^{\epsilon}>\delta\}).
\end{align*}
This is increasing in $\epsilon$, and is positive since $\mathbb{P}(\tau^\epsilon\leq \delta)<1$ and the interval $[2\alpha,1+2\alpha]$ is of positive size. The proof can therefore be repeated for $\mathbb{E}(X_t|\tau>t,\tau^\epsilon\leq t)$.
\end{proof}
\begin{remark}
    The regularity required on $\Lambda$ in this proof is only on the interval $[t-\beta,t]$, rather than on the full interval $[\delta/3,S]$, hence this result extends when only local estimates hold.
\end{remark}
\begin{proof}[Proof of Lemma \ref{bdbdbdbd}]
The first part follows from the first equation in Lemma \ref{usesItoplus} and since $A_t^\varepsilon$ is negative by the physical jump condition.
The second part follows from the second equation in Lemma \ref{usesItoplus} and the lower bound on $$\sum_{s\leq t}\mathbb{E}(((X_{s-}^\varepsilon)^2+2X^\varepsilon_{s-}(\varepsilon+\Lambda_{s-}^\varepsilon-\Lambda_s)-(\Delta \Lambda_s^\varepsilon)^2/3-\Delta \Lambda_s^\varepsilon(\varepsilon+\Lambda_{s-}^\varepsilon-\Lambda_s)\mathbbm{1}_{\{\tau^\varepsilon=s\}})$$
given directly below Lemma \ref{usesItoplus}.
\end{proof}
\section{Proofs deferred from Section \ref{ctsblowup}}
\label{appendixctsblowop}
\begin{proof}[Proof of Lemma \ref{usesItoplus}]
Conditioning on $\tau^\varepsilon=s$, the random variable $X_t$ consists of a bounded term plus a Brownian term, hence has finite moments. We can then apply It\^o's formula and the optional stopping theorem to simplify expressions. 
 
First,
\begin{align*}
\mathbb{E}(X_t\mathbbm{1}_{\{\tau^\varepsilon\leq t,\tau^>t\}})&=\int_0^t\mathbb{E}(X_t\mathbbm{1}_{\{\tau>t\}}|\tau^\varepsilon=s)\textrm{d}\Lambda^\varepsilon_s,\\
&=\int_0^t\left(\mathbb{E}(X_{\tau^\varepsilon}|\tau^\varepsilon=s)+\mathbb{E}\left(\int_s^t\mathbbm{1}_{\{\tau>l\}}d(B_{l}-\Lambda_{l})|\tau^\varepsilon=s\right)\right)\textrm{d}\Lambda^\varepsilon_s.\end{align*}
The second equality follows by applying It\^o's formula and since  $X_{\tau}=0.$ Applying the strong Markov property of Brownian motion and the optional stopping theorem, $\mathbb{E}(X_t\mathbbm{1}_{\{\tau^\varepsilon\leq t,\tau>t\}})$ is therefore equal to 
\begin{align*}
\int_0^t\mathbb{E}(X_{\tau^\varepsilon}|\tau^\varepsilon=s)\textrm{d}\Lambda_s^\varepsilon-\int_0^t\int_s^t\mathbb{P}(\tau>l|\tau^\varepsilon=s)\textrm{d}\Lambda_{l}\textrm{d}\Lambda^\varepsilon_s.
\end{align*}
By Fubini's theorem, and since $X_{\tau^\varepsilon}=\varepsilon+\Lambda^\varepsilon_{\tau^\varepsilon}-\Lambda_{\tau^\varepsilon}$ at any time $\tau^\varepsilon$ at which $\Lambda^\varepsilon$ is continuous, this is further equal to 
\begin{align*}
&\varepsilon\Lambda^\varepsilon_t+\int_0^t(\Lambda^\varepsilon_{s-}-\Lambda_s)\textrm{d}\Lambda_s^{\varepsilon}-\int_0^t(\Lambda_l^\varepsilon-\Lambda_l)\textrm{d}\Lambda_{l}+\sum_{s\leq t}\mathbb{E}(X_s-\varepsilon-(\Lambda_{s-}^\varepsilon-\Lambda_{s-})|\tau^\varepsilon=s)\Delta \Lambda^\varepsilon_s\\
&\qquad=\varepsilon\Lambda_t^\varepsilon+\frac{(\Lambda_t^\varepsilon-\Lambda_t)^2}{2}+\sum_{s\leq t}\left(\mathbb{E}(X_{s-}^\varepsilon\mathbbm{1}_{\{\tau^\varepsilon=s\}})-\frac{(\Delta\Lambda_s^{\varepsilon})^2}{2}\right)
\end{align*}

The final equality follows by using integration by parts and $X_s=X_{s-}^\varepsilon+\varepsilon+\Lambda_{s-}^\varepsilon-\Lambda_s$ at a time at which $\Lambda^\varepsilon$ jumps.

To determine the second part of the lemma, we perform analogous calculations with 
$\mathbb{E}((X_t)^2\mathbbm{1}_{\{\tau^\varepsilon\leq t,\tau>t\}})$. First,
\begin{align*}
    &E((X_t)^2\mathbbm{1}_{\{\tau^\varepsilon\leq t,\tau>t\}})\\
    &=\int_0^tE((X_t)^2\mathbbm{1}_{\{\tau>t\}}|\tau^\varepsilon=s)\textrm{d}\Lambda^\varepsilon_s,\\
    &=\int_0^t\left(\mathbb{E}((X_{\tau^\varepsilon})^2|\tau^\varepsilon=s)-2\mathbb{E}\left(\int_s^tX_l\mathbbm{1}_{\{\tau>l\}}\textrm{d}\Lambda_l|\tau^\varepsilon=s\right)+\int_s^t\mathbb{P}(\tau>l|\tau^\varepsilon=s)dl\right)\textrm{d}\Lambda^\varepsilon_s.
    \end{align*}
The second equality follows by application of It\^o's formula, the strong Markov property, the optional stopping theorem, and that $ X_{\tau}=0$. Using Fubini's theorem and the result of the first part of the lemma, we then rewrite this as 
\begin{align*}
&\int_0^t\mathbb{E}(X_{\tau^\varepsilon}^2|\tau^\varepsilon=s)\textrm{d}\Lambda_s^\varepsilon-2\int_0^t\mathbb{E}(X_l\mathbbm{1}_{\{\tau>l,\tau^\varepsilon\leq l\}})\textrm{d}\Lambda_l+\int_0^t\mathbb{P}(\tau^\varepsilon\leq l,\tau>l)dl\\
&\quad=\int_0^t\mathbb{E}(X_{\tau^\varepsilon}^2|\tau^\varepsilon=s)\textrm{d}\Lambda_s^\varepsilon-2\varepsilon\int_0^t\Lambda^\varepsilon_l\textrm{d}\Lambda_l-\int_0^t((\Lambda_l^\varepsilon-\Lambda_l)^2+2A_l^\varepsilon)\textrm{d}\Lambda_l+\int_0^t(\Lambda_l^\varepsilon-\Lambda_l)dl.
\end{align*}
Replacing $X_{\tau^\varepsilon}$ as in the proof of the first part of the lemma, $\mathbb{E}((X_t)^2\mathbbm{1}_{\{\tau^\varepsilon\leq t,\tau>t\}})$ can be rewritten as 
\begin{align*}
&\varepsilon^2\Lambda_t^\varepsilon+2\varepsilon\left(\int_0^t(\Lambda_{l^-}^\varepsilon -\Lambda_l)\textrm{d}\Lambda_l^\varepsilon-\int_0^t\Lambda_l^\varepsilon \textrm{d}\Lambda_l\right) +\int_0^t(\Lambda_{l^-}^\varepsilon-\Lambda_l)^2d(\Lambda^\varepsilon-\Lambda)_l+\int_0^t(\Lambda_l^\varepsilon-\Lambda_l)dl\\
    &\quad-2\int_0^tA_l^\varepsilon \textrm{d}\Lambda_l+\sum_{s\leq t}\mathbb{E}((X_{s-}^\varepsilon)^2+2X_{s-}^\varepsilon(\varepsilon+\Lambda_{s-}^\varepsilon-\Lambda_s)|\tau^\varepsilon=s)\Delta \Lambda_s^\varepsilon\\
    &=\varepsilon^2\Lambda_t^\varepsilon-2\varepsilon\Lambda_t\Lambda_t^\varepsilon+\varepsilon(\Lambda_t^\varepsilon)^2+\frac{(\Lambda_t^\varepsilon-\Lambda_t)^3}{3}+\int_0^t(\Lambda_l^\varepsilon-\Lambda_l)dl-2\int_0^tA_l^\varepsilon \textrm{d}\Lambda_l\\
    &\quad +\sum_{s\leq t}\mathbb{E}(((X_{s-}^\varepsilon)^2+2X^\varepsilon_{s-}(\varepsilon+\Lambda_{s-}^\varepsilon-\Lambda_s)-(\Delta \Lambda_s^\varepsilon)^2/3-\Delta \Lambda_s^\varepsilon(\Lambda_{s-}^\varepsilon-\Lambda_s+\varepsilon)\mathbbm{1}_{\{\tau^\varepsilon=s\}}).
\end{align*}
\end{proof}
\begin{proof}[Proof of Lemma \ref{muchshorternow}]
Recall that $\alpha=1$ was assumed.
We define $W_t=X_{0-}+B_t$ and define a function $q:\mathbb{R}^+\times \mathbb{R}^+\rightarrow \mathbb{R}$ via: $$q(t,x):=\mathbb{P}(W_{t\wedge \tau^{-\varepsilon}}\leq x-\varepsilon)-x.$$ By definition, for $x>0$, $q(t,x+\Lambda_{t-}^{-\varepsilon})=\int_{0}^{x}\tilde V^{-\varepsilon}(t-,y)\textrm{d}y-x$. Therefore, by the physical jump condition, $\Delta \Lambda_{t}^{-\varepsilon}=0$, if $\inf\{x> 0:q(t,x+\Lambda_{t-}^{-\varepsilon})<0\}$ is zero, .

Suppose that $\Lambda^{-\varepsilon}$ possesses a jump discontinuity in the interval $[0,S]$. By \cite[Theorem 1.3]{munoz2026freeboundaryregularitywellposedness} and Lemma \ref{smooth}, there are finitely many such jump discontinuities in the interval. Let $t^*$ be the first such jump time. Then $\inf\{x> 0:q(t^*,x+\Lambda_{t^*-}^{-\varepsilon})<0\}=0$, and thus no such jump discontinuity can occur. 

First, by definition, for $t\leq S$, $q(t,\Lambda_{t-}^{-\varepsilon})=0$. Furthermore, for all $t\leq S$, the event $\{W_{t\wedge \tau^{-\varepsilon}}\leq \Lambda_{t}\}$ is contained in the event $\{\tau\leq t\}$. This follows since on this event either $\tau^{-\varepsilon}\leq t$, or $W_t\leq \Lambda_t$. Hence, $q(t,\Lambda_t+\varepsilon)\leq -\varepsilon$. By \cite[Theorem 1.6]{munoz2026freeboundaryregularitywellposedness}, $q\in \mathcal{C}^\infty(\{(t,x)\in\mathbb{R}^+\times \mathbb{R}^+\,:\,0<t<t^*,\,\Lambda_{t-}^{-\varepsilon}<x<\Lambda_t+\varepsilon)\}$. Furthermore, since $\Lambda_t$ and $\Lambda_t^{-\varepsilon}$ are continuous up to time $t^*$, $q\in \mathcal{C}(\{(t,x)\in\mathbb{R}^+\times \mathbb{R}^+:0\leq t\leq t^*,\Lambda_{t-}^{-\varepsilon}\leq x\leq \Lambda_t+\varepsilon\}).$ 
    
    By the definition of $q$ in terms of $V^{-\varepsilon}$, so that $q$ solves the heat equation distributionally, and from the preceding results, we observe that $q$ solves the following PDE for $t<t^*$:
    \begin{align*}
        \partial_tq(t,x)&=\frac{1}{2}\partial_{xx}q(t,x), \quad \Lambda_{t-}^{-\varepsilon}<x<\Lambda_t+\varepsilon,\\
        q(t,\Lambda_{t-}^{-\varepsilon})&=0, \\
        q(t,\Lambda_t+\varepsilon)&\leq -\varepsilon,\\
        q(0,x)&=-x,\quad 0\leq x\leq \varepsilon.
    \end{align*}
    By the maximum principle, $q(t^*,x+\Lambda_{t^*-}^{-\varepsilon})$ is thus non-positive for $0\leq x\leq \Lambda_{t^*}-\Lambda_{t^*-}^{-\varepsilon}+\varepsilon.$ Furthermore, $q(t^*,.)$ is locally analytic in the interior $\Lambda_{t^*-}^{-\varepsilon}<x<\Lambda_{t^*}+\varepsilon$. Therefore, $q$ cannot vanish on any neighbourhood of $(\Lambda_{t^*-}^{-\varepsilon},\Lambda_{t^*}+\varepsilon)$. This proves the claim that  $\inf\{x> 0:q(t^*,x+\Lambda_{t^*-}^{-\varepsilon})<0\}=0$.
\end{proof}
\section{Proofs deferred from Section \ref{regularbefore}}
\label{regularbeforeappen}
\begin{proof}[Proof of Lemma \ref{l3}]
Consider a fixed $t<s<T^*$. We rewrite $L^{t,\varepsilon}$ as
    \begin{align*}
        L^{t,\varepsilon}_s=\frac{\Lambda_{s+\varepsilon}-\Lambda_s-\left(\Gamma\left(\Lambda_{\cdot+\varepsilon \mathbbm{1}_{\{\cdot\geq t\}}}\right)_s-\Lambda_s\right)}{\varepsilon}.
    \end{align*}
Certainly, $\frac{\Lambda_{s+\varepsilon}-\Lambda_s}{\varepsilon}$ converges to $\Lambda'_s$. Therefore, by Lemma \ref{lem1}, it is clear that\\ $\frac{\Gamma\left(\Lambda_{\cdot+\varepsilon \mathbbm{{1}_{\{\cdot\geq t\}}}}\right)_s-\Lambda_s}{\varepsilon}$ converges. We need only check that the limit is equal to \begin{align}\int_{t}^s\partial_y\mathbb{P}\left(\sup_{h\leq s-l}\left(\frac{B_h+\Lambda_{h+l}-\Lambda_l}{\Lambda'_l}\right)\leq y\right)\Big|_{y=0}\textrm{d}\Lambda_l.\label{intgreat}\end{align}

We write $\tilde \tau^\varepsilon_x=\inf\{l:x+B_l-\Lambda_{l+\varepsilon\mathbbm{1}_{\{l\geq t\}}}\leq 0\}$ and write $\tilde \tau_x$ for $\tilde \tau^0_x$. We then compute
\begin{align}
    &\frac{\Gamma\left(\Lambda_{\cdot+\varepsilon \mathbbm{{1}_{\{\cdot\geq t\}}}}\right)_s-\Lambda_s}{\varepsilon}\nonumber\\
    &\qquad=\frac{1}{\varepsilon}\int_0^\infty \mathbb{P}\left(\tilde \tau_x>s,t\leq \tilde \tau_x^\varepsilon\leq s\right)g(x)\textrm{d}x,\nonumber\\
    &\qquad=\frac{1}{\varepsilon}\int_0^\infty \int_t^s\mathbb{P}\left(\tilde \tau_x>s|\tilde \tau_x^\varepsilon=l\right)\mathbb{P}(\tilde \tau^\varepsilon_x\in dl)g(x)\textrm{d}x \nonumber \\
    &\qquad\qquad+\frac{1}{\varepsilon}\int_0^\infty\mathbb{P}\left(\tilde \tau_x>s|\tilde \tau_x^\varepsilon=t\right)\mathbb{P}(\tilde \tau_x^\varepsilon=t)g(x)\textrm{d}x,\nonumber\\
    &\qquad=\frac{1}{\varepsilon}\int_0^\infty\int_{t}^s\mathbb{P}\left(\sup_{h\leq s-l}(B_h+\Lambda_{h+l}-\Lambda_l)\leq \Lambda_{l+\varepsilon}-\Lambda_{l}\right)\mathbb{P}(\tilde \tau^\varepsilon_x\in dl)g(x)\textrm{d}x\nonumber\\&\qquad\qquad+\frac{1}{\varepsilon}\int_0^\infty\mathbb{P}\left(\tilde \tau_x>s|\tilde \tau_x^\varepsilon=t\right)\mathbb{P}(\tilde \tau_x^\varepsilon=t)g(x)\textrm{d}x,\nonumber\\
    &\qquad=\int_t^s\frac{1}{\varepsilon}\mathbb{P}\left(\sup_{h\leq s-l}(B_h+\Lambda_{h+l}-\Lambda_l)\leq \Lambda_{l+\varepsilon}-\Lambda_{l}\right)d(\Gamma(\Lambda_{\cdot+\varepsilon\mathbbm{1}_{\{\cdot\geq t\}}}))^c_l\label{eqLdist}\\&\qquad\qquad+\frac{1}{\varepsilon}\int_0^\infty\mathbb{P}\left(\tilde \tau_x>s|\tilde \tau_x^\varepsilon=t\right)\mathbb{P}(\tilde \tau_x^\varepsilon=t)g(x)\textrm{d}x.\nonumber
\end{align}
The final term in the final equality is non-negative and bounded above by \begin{align}\frac{1}{\varepsilon}\int_0^{\Lambda_{t+\varepsilon}-\Lambda_t}\tilde V(t,x)\textrm{d}x.\label{2.3}\end{align} This converges to zero since $V(t,0)=0$ for $t<T^*.$

To determine the limit of the first term in the final equality of \eqref{eqLdist}, we first note that if we view $((\Gamma(\Lambda_{\cdot+\varepsilon\mathbbm{1}_{\{\cdot\geq t\}}}))^c_l-\Lambda_t)_{l\in [t,s]}$ as a cumulative distribution function for a sub-probability measure, then this converges weakly to $\Lambda$. We then fix an arbitrary $\beta>0$. Since $\beta>0$ and since $\Lambda$ is smooth on $[t,s-\beta]$, $\frac{1}{\varepsilon}\mathbb{P}\left(\sup_{h\leq s-l}(B_h+\Lambda_{h+l}-\Lambda_l)\leq \Lambda_{l+\varepsilon}-\Lambda_l\right)$ converges uniformly over $l\in [t,s-\beta]$, to the bounded continuous function \\$\partial_y\mathbb{P}\left(\sup_{h\leq s-l}(B_h+\Lambda_{l+h}-\Lambda_l)\leq y\right)\Big|_{y=0}\Lambda'_l.$ Therefore, 
\begin{align}\label{2.4}
    &\lim_{\varepsilon\downarrow 0}\int_t^{s-\beta}\frac{1}{\varepsilon}\mathbb{P}\left(\sup_{h\leq s-l}(B_h+\Lambda_{h+l}-\Lambda_l)\leq \Lambda_{l+\varepsilon}-\Lambda_{l}\right)d(\Gamma(\Lambda_{\cdot+\varepsilon\mathbbm{1}_{\{\cdot\geq t\}}}))^c_l\\&\qquad=\int_t^{s-\beta}\partial_y\mathbb{P}\left(\sup_{h\leq s-l}(B_h+\Lambda_{l+h}-\Lambda_l)\leq y\right)\Big|_{y=0}\Lambda'_l\textrm{d}\Lambda_l
\end{align}

We also note that $(\Gamma(\Lambda_{\cdot+\epsilon\mathbbm{1}_{\{\cdot\geq t\}}})^c)_l'$ is bounded for $l$ bounded away from $t$. First, since $\Lambda'$ is bounded over $[t,s]$, $(\Gamma(\Lambda_{\cdot+\epsilon\mathbbm{1}_{\{\cdot\geq t\}}})^c)_l'$ exists. Since $\Lambda'$ is smooth on $[t,s]$, there further exists a constant $\tilde C>0$ such that $(\Gamma(\Lambda_{\cdot+\epsilon\mathbbm{1}_{\{\cdot\geq t\}}})^c)_l'$ is bounded above by $\tilde C/\sqrt{l-t}$. The constant $\tilde C$ is dependent only on the regularity of $\Lambda'$ and $\tilde V(t,.)$, and is independent of $\varepsilon$. 

Using this, we bound:
\begin{align*}&\frac{1}{\varepsilon}\int_{s-\beta}^s\mathbb{P}(\sup_{h\leq s-l}(B_h+\Lambda_{h+l}-\Lambda_l)<\sup_{t\leq h\leq s}\Lambda'_h\varepsilon)d(\Gamma(\Lambda_{\cdot+\varepsilon\mathbbm{1}_{\{\cdot\geq t\}}}))^c_l\\
&\leq \frac{\tilde C}{\varepsilon}\int_{s-\beta}^s\mathbb{P}(\sup_{h\leq s-l}B_h<\sup_{t\leq h\leq s}\Lambda'_h\varepsilon)dl.\end{align*}  This follows by setting the drift term to zero, and bounding the derivative of \\$(\Gamma(\Lambda_{\cdot+\epsilon\mathbbm{1}_{\{\cdot\geq t\}}})^c)_l.$ This can be directly computed as $$\frac{1}{\varepsilon}\int_0^\beta 2\textrm{erf}\left(\frac{\sup_{t\leq l\leq s}\Lambda'_l\varepsilon}{\sqrt{2h}}\right)dh\leq \sqrt{2\beta}+\textrm{erf}\left(\frac{\tilde C\varepsilon}{\sqrt{2\beta}}\right)\beta\varepsilon^{-1}+\varepsilon\textrm{ erf}\left(\frac{\varepsilon}{\sqrt{2\beta}}\right)+2\varepsilon,$$ where $\tilde C$ is a positive constant which depends on $\Lambda'$. Taking the limsup over $\varepsilon\downarrow 0$, we obtain that 
\begin{align}\limsup_{\varepsilon \downarrow 0}\int_{s-\beta}^s\frac{1}{\varepsilon}\mathbb{P}\left(\sup_{h\leq s-l}B_h+\Lambda_{h+l}-\Lambda_l<\sup_{t\leq l\leq s}\Lambda'_l\varepsilon\right)d(\Gamma(\Lambda_{\cdot+\varepsilon\mathbbm{1}_{\{\cdot\geq t\}}}))^c_l \leq \tilde C\sqrt{\beta}.\label{2.5}\end{align}

Combining equations \eqref{eqLdist}, \eqref{2.3}, \eqref{2.4} and \eqref{2.5}, 
\begin{equation}\lim_{\varepsilon\downarrow 0} \frac{\Gamma\left(\Lambda_{\cdot+\varepsilon \mathbbm{{1}_{\{\cdot\geq t\}}}}\right)_s-\Lambda_s}{\varepsilon}=\int_{t}^{s-\beta}\partial_y\mathbb{P}\left(\sup_{h\leq s-l}\left(\frac{B_l+\Lambda_{h+l}-\Lambda_l}{\Lambda'_l}\right)\leq y\right)\Big|_{y=0}\textrm{d}\Lambda_l+H_\beta,\label{labelthis}\end{equation} where 
$|H_\beta|\leq C\sqrt{\beta}$ is the limit of 
$$\frac{1}{\varepsilon}\int_{s-\beta}^s\mathbb{P}(\sup_{h\leq s-l}(B_h+\Lambda_{h+l}-\Lambda_l)<\sup_{t\leq h\leq s}\Lambda'_h\varepsilon)d(\Gamma(\Lambda_{\cdot+\varepsilon\mathbbm{1}_{\{\cdot\geq t\}}}))^c_l.$$ Sending $\beta \downarrow 0$, and applying the monotone convergence theorem to the first integral term in \eqref{labelthis}, we obtain
$$\lim_{\varepsilon\downarrow 0}\frac{\Gamma\left(\Lambda_{\cdot+\varepsilon {\mathbbm{1}_{\{\cdot\geq t\}}}}\right)_s-\Lambda_s}{\varepsilon}=\int_{t}^{s}\partial_y\mathbb{P}\left(\sup_{h\leq s-l}\left(\frac{B_l+\Lambda_{h+l}-\Lambda_l}{\Lambda'_l}\right)\leq y\right)\Big|_{y=0}\textrm{d}\Lambda_l.$$
As noted before equation \eqref{intgreat}, this is sufficient to prove the result of the lemma.
\end{proof}
\begin{proof}[Proof of Lemma \ref{important}]
    Since $-\frac{1}{2} \partial_{xx}\tilde V(s,x)$ integrates to $\Lambda'_s$, we can write $\Lambda'_s-L_s^t=\int h(s,x)\textrm{d}x$ where $h(s,x)=-\frac{1}{2} \partial_{xx}\tilde V(s,x)-u(s,x)$ and $u$ is as given in Lemma \ref{lem1}. To prove the lemma, it is sufficient to identify that $h$ can be represented in the required manner.
    
    The process $h(s,x)$ is the solution to the following PDE:
    \begin{align*}
    \partial_s h(s,x)&=\frac{1}{2}\partial_{xx}h(s,x)+\Lambda'_s\partial_xh(s,x),\quad x>0,\\
    0&=h(t,x),\\
    h(s,0)&=2(\Lambda'_s)^2.
\end{align*}
The boundary data at $(t,0)$ is not smooth, hence we first mollify this system. We consider a mollification of $h$, called $h^\delta$, given by replacing $u(s,x)$ in the definition of $h$ by \begin{align*}u^\delta(s,y)=\int_0^\infty \mathbb{P}\left(x+B_{s-t}-\Lambda_s+\Lambda_t\in dy,\inf_{l\leq ( s-t )\wedge( T^*-t)}(x+B_l-\Lambda_{(l+t) -}+\Lambda_t)> 0\right)&\\\times\left(\frac{x}{\delta}\mathbbm{1}_{x\leq x^*_\delta}+u(t,x)\mathbbm{1}_{x>x^*_\delta}\right)&\textrm{d}x.\end{align*}
For each $\delta>0$, $x^*_\delta$ is the smallest $x$ at which $u(t,x)=x/\delta$. This is given by $\delta 2(\Lambda'_t)^2$ to first order in $\delta$.

By the result of Lemma \ref{convu}, $u(t,x)=-\frac{1}{2}\partial_{xx}\tilde V(t,x)$ is smooth and in $W^{l,p}(\mathbb{R}^+)$ for all $l\in \mathbb{N}$ and $p\in\mathbb{N}\cup \{\infty\}$. Since also $\Lambda\in \mathcal{C}^\infty((0,T]\backslash\{T^*\})$, we observe that for any fixed $s\in [t,T^*)$, $\int_0^\infty u^\delta(s,x)\textrm{d}x\rightarrow L_s^t$ and further that $u^\delta(s,.) $ converges in $L^1$ to $u(s,.)$.
To prove the result of the current lemma, it is thus sufficient to check that $ h^\delta (s,x)$ converges to $\mathbb{E}((2(\Lambda'_{s-\tau_x^s})^2))\mathbbm{1}_{\{\tau_x^s\leq s- t\}})$ for almost every $x$.

For all sufficiently small $\delta$, since $\tilde V$ is smooth, $h^\delta(t,.)$ is continuous and solves
\begin{align*}
    \partial_s h^\delta(s,x)&=\frac{1}{2}\partial_{xx}h^\delta(s,x)+\Lambda'_s\partial_xh^\delta(s,x),\quad x>0,\\
    h^\delta(t,x)&=(-\frac{1}{2} \partial_{xx}\tilde V(t,x) -x/\delta )\mathbbm{1}_{\{x<x^*_\delta\}},\\
    h(s,0)&=2(\Lambda'_s)^2.
\end{align*}
This PDE satisfies the assumptions of \cite[Theorem 4.2]{yongzhou}. Therefore, $$h^\delta (s,x)=\mathbb{E}((2(\Lambda'_{s-\tau_x^s})^2)\mathbbm{1}_{\{\tau_x^s\leq s- t\}})+\mathbb{E}(h^\delta(t,x+B_{s-t}+\Lambda_s-\Lambda_t)\mathbbm{1}_{\tau_x^s>s-t}).$$ Sending $\delta \downarrow 0$ and applying the dominated convergence theorem to the second term on the right-hand side, this converges to $\mathbb{E}((2(\Lambda'_{s-\tau_x^s})^2))\mathbbm{1}_{\{\tau_x^s\leq s- t\}})$, for any $t<s<T^*$ and $x>0$. Integrating over $x$ yields the result for $L_s^t$.
\end{proof}

\section{No accumulation of continuous blow-ups}
\label{finiteblowappen}

In \cite[Theorem 1.3]{munoz2026freeboundaryregularitywellposedness}, it is shown that blow-up discontinuities do not accumulate. This result extends to all blow-ups through simple arguments. The only lemma that must be extended in order to show this is \cite[Lemma 4.7]{munoz2026freeboundaryregularitywellposedness}.

\begin{lemma}
\label{lempreceding}
    Let $\Lambda$ be a global solution to the McKean-Vlasov equation \eqref{mv}. Let $0<t_0<t_\infty<\infty$ and assume there is a continuous curve $\gamma:[t_0,t_\infty]\rightarrow \mathbb{R^+}$ such that
    $$V(t,\gamma(t))>0,\quad  \partial_xV(t,\gamma(t))<0, \quad t\in [t_0,t_\infty],\quad \gamma(t_\infty)>\Lambda_{t_\infty-}.$$

    Suppose that $t^*$ is a blow-up time and assume that it is not the largest such time in $[t_0,t_\infty]$. Then, there exist continuous curves $\gamma_1,\gamma_2:[t_0,t^*]\rightarrow \mathbb{R^+}$ such that
    $$\gamma_1(t)<\gamma_2(t)<\gamma(t), \quad t\in [t_0,t^*],\quad \Lambda_{t^*-}<\gamma_1(t^*),$$
     and
     $$V(t,\gamma_1(t)),V(t,\gamma_2(t))>0,\quad \partial_xV(t,\gamma_1(t))<0<\partial_xV(t,\gamma_2(t)),\quad t\in [t_0,t^*).$$
\end{lemma}

\begin{proof}
    If $t^*$ is a jump time, this is just the result of \cite[Lemma 4.7]{munoz2026freeboundaryregularitywellposedness}. Suppose instead that $t^*$ is a blow-up time at which $\Lambda$ remains continuous. By  \cite[Theorem 1]{Herrero1996SingularityFI}, $V(t^*,\Lambda_{t^*})=1$ and there exist $d\in\mathbb{N}$ and a positive constant $C_d$ such that $$\lim_{x\downarrow 0}\frac{(1-V(t^*,\Lambda_{t^*}+x))}{x^d}=C_d.$$ By \cite[Lemma 2.2]{munoz2026freeboundaryregularitywellposedness}, $V(t^*,x)$ is smooth on $(\Lambda_{t^*},\infty)$. Combining this with the behaviour as $x\downarrow 0$, for any $\varepsilon>0$ there must exist $x<\varepsilon$ with $\partial_{x}V(t^*,x+\Lambda_{t^*})<0.$ 
    
    We claim that there is some $x_2\in (\Lambda_{t^*},\gamma(t^*)$) with $\partial_xV(t^*,x_2)>0$. This claim follows by identical arguments to those in \cite[Lemma 4.7]{munoz2026freeboundaryregularitywellposedness}. Further, we can choose $x_1\in (\Lambda_{t^*},x_2)$ with $\partial_xV(t^*,x_1)<0$, from the argument given in the preceding paragraph. The result of the current lemma then follows through identical arguments to those in \cite[Lemma 4.7]{munoz2026freeboundaryregularitywellposedness}, using the above choices of $x_1$ and $x_2$.
\end{proof}

\begin{proposition}
\label{finiteblow}
    No accumulation points of blow-ups exist in $(0,\infty)$. In particular, if $\limsup_{x\downarrow 0}g(x)<1$, then blow-up times cannot accumulate.
\end{proposition}
This follows by the argument of \cite[Theorem 1.3]{munoz2026freeboundaryregularitywellposedness}, replacing the result of Lemma 4.7 therein with the result of Lemma \ref{lempreceding}.

\end{document}